\documentclass[12pt]{amsart}
\usepackage{ amsmath, amsthm, amsfonts, amssymb, color}
\usepackage{mathrsfs}
\usepackage{amsfonts, amsmath}
\usepackage{amsmath,amstext,amsthm,amssymb,amsxtra}
\usepackage{txfonts} 
\usepackage{amscd}
\usepackage[colorlinks,citecolor=blue,pagebackref,hypertexnames=false]{hyperref}
\allowdisplaybreaks
\usepackage{pgf,tikz}
\usepackage{multirow}
\usepackage{diagbox}
\usepackage{tikz}
\usepackage{cite}
\usetikzlibrary{decorations.pathreplacing}

\begin{document}
	\baselineskip16.6pt
	\hfuzz=6pt
	\widowpenalty=10000
	\newtheorem{theorem}{Theorem}[section]
	\newtheorem{proposition}[theorem]{Proposition}
	\newtheorem{corollary}[theorem]{Corollary}
	\newtheorem{lemma}[theorem]{Lemma}
	\newtheorem{remark}[theorem]{Remark}
	\numberwithin{equation}{section}
	\renewcommand{\theequation}{\thesection.\arabic{equation}}
	
	\title[Sharpness and attainment of model bounds]
	{Sharpness and Attainment of Model Bounds
		in Hessian-Weighted Holomorphic Spaces}
	
	\author[X. Wang]{Xiaofeng Wang}
	\address[Xiaofeng Wang]{School of Mathematics and Information Science, Guangzhou University, Guangzhou, China}
	\curraddr{}
	\email{wxf@gzhu.edu.cn}
	
	\author[Z. Zeng]{Zhicheng Zeng}
	\address[Zhicheng Zeng, corresponding author]{School of Mathematics and Information Science, Guangzhou University, Guangzhou, China}
	\curraddr{}
	\email{zengzc@gzhu.edu.cn}
	
	\date{}
	\subjclass[2020]{Primary 30H20; Secondary 31A05, 53C21}
	\keywords{Weighted Bergman and Fock spaces,
		sharp product inequalities, contractive embeddings,
		mass concentration, Green function,
		isoperimetric inequality}

	\begin{abstract}
		We establish product, contractive embedding, and mass concentration
		inequalities for Hessian-weighted holomorphic spaces on the unit
		disk and the complex plane. Under local scale assumptions, the
		curvature bound \(K_\psi\le -\kappa\le 0\) gives Gaussian model
		bounds for \(\kappa=0\) and hyperbolic model bounds for \(\kappa>0\).
		
		All three families of model bounds are sharp for every admissible
		choice of parameters if and only if, for some fixed integrability
		exponent \(p>0\), the weighted spaces are nontrivial along a sequence
		of weight parameters decreasing to \(\kappa/4\). Equivalently, for
		every \(\varepsilon>0\), the Green integral of \(-K_\psi-\kappa\)
		is bounded by \(\varepsilon\) times the Green integral of Hessian
		area plus a constant independent of the test domain. Sharpness
		in any one family along such a sequence of input weight parameters
		already implies simultaneous sharpness.
		
		We construct extremizing sequences at common centers for different
		exponents and weight parameters. A model bound is attained by
		nonzero inputs for some admissible parameters if and only if
		\(K_\psi\equiv-\kappa\). In that case, we classify all extremizers
		and all sets attaining the concentration bound.
		
		In the hyperbolic case, we give equivalent criteria for sharpness
		in terms of harmonic lower bounds and sublevel area growth after
		harmonic correction. For radial potentials, we express the
		nontriviality threshold in terms of Hessian density growth,
		sublevel area growth, and the geometry of geodesic disks.
	\end{abstract}
	
	\maketitle
	
	\section{Introduction and main results}
	\label{sec:intro}
	
	Sharp product inequalities, contractive embeddings, and mass
	concentration inequalities describe how holomorphicity controls
	products, norm comparisons, and concentration on sets of prescribed
	measure. They have been used to compute exact norms of
	composition operators~\cite{Dai}, derive Wehrl entropy
	bounds~\cite{Kulikov2022}, and quantify energy localization in
	time-frequency and wavelet analysis~\cite{NicolaTilli,RamosTilli}.
	In classical Fock spaces and standard weighted Bergman spaces,
	these inequalities have explicit optimal constants and
	coherent-state extremizers.
	We study sharpness and attainment of these inequalities for
	Hessian-weighted holomorphic spaces on the unit disk and the
	complex plane.
	
	Sharp product inequalities in Gaussian Fock spaces go back to
	Saitoh~\cite{Saitoh1980} and were developed by
	Burbea~\cite{Burbea83,Burbea87} for several classical spaces of
	holomorphic functions. Dai~\cite{Dai} extended these product
	inequalities beyond the Hilbert space setting to arbitrary positive
	integrability exponents in Fock spaces and standard weighted Bergman
	spaces on the polydisk. Sharp contractive embeddings in the Fock
	setting were established by Carlen~\cite{Carlen1991} using a
	logarithmic Sobolev inequality.
	
	On the unit disk, Kulikov~\cite{Kulikov2022} proved contractive
	embeddings from Hardy to weighted Bergman spaces and between weighted
	Bergman spaces. The former resolves the contractivity conjecture
	discussed by Brevig, Ortega-Cerd\`a, Seip, and
	Zhao~\cite{BrevigEtAl2018}. His approach uses extremal principles
	for monotone functionals on Hardy spaces and convex functionals on
	Bergman spaces. Kalaj~\cite{KalajBall2024} extended Kulikov's
	contractivity results to certain classes of functions that are
	log-subharmonic with respect to the hyperbolic Laplacian on the
	real unit ball, and proved related contractions for Fock type spaces of
	log-subharmonic functions in~\cite{KalajFock2024}.
	Llinares~\cite{Llinares2024} proved a Dirichlet-to-Hardy contractive
	inequality. Brevig, Kulikov, Seip, and
	Zlotnikov~\cite{BrevigEtAl2025} extended these contractive
	inequalities to the Dirichlet range and characterized the equality
	cases.
	
	Mass concentration provides a local counterpart to these norm
	inequalities. Nicola and Tilli~\cite{NicolaTilli} proved the sharp
	concentration inequality in the Gaussian Fock setting, and Ramos
	and Tilli~\cite{RamosTilli} established its hyperbolic counterpart
	for a family of Cauchy wavelets. Frank~\cite{Frank2023} established
	sharp inequalities for convex functionals of coherent-state
	densities, characterized the optimizers, and deduced concentration
	estimates by majorization. Kulikov, Nicola, Ortega-Cerd\`a, and
	Tilli~\cite{KulikovEtAl} derived bounds for
	convex functionals and for mass concentration from isoperimetric
	inequalities on Riemannian manifolds.
	
	These developments establish sharp inequalities in classical
	holomorphic spaces and provide a general isoperimetric method
	for deriving comparison bounds. For a prescribed Hessian weight,
	one must additionally determine whether the resulting model
	bounds are optimal in the associated global holomorphic spaces.
	The isoperimetric comparison provides upper bounds but does
	not by itself guarantee the existence of global holomorphic
	extremizing sequences in a prescribed weighted space.
	
	Our main result, Theorem~\ref{thm:overview},
	characterizes when all three families of model
	bounds are sharp for every admissible choice of parameters.
	The essential implication is that nontriviality at one fixed
	integrability exponent along a sequence of weight parameters
	decreasing to the model threshold from above suffices for
	simultaneous sharpness throughout the admissible parameter range.
	We prove that this qualitative existence condition is equivalent
	to a uniform Green condition on the excess negative curvature,
	and use this geometric control to construct global holomorphic
	extremizing sequences with the required full weighted norm limits.
	Sharpness of any one family throughout its admissible parameter
	range already implies sharpness of the other two.
	To the best of our knowledge, this is the first characterization
	of simultaneous sharpness for the class of Hessian weights
	considered here in terms of near-critical holomorphic
	nontriviality and an intrinsic Green condition.
	
	Theorem~\ref{thm:attainment} gives a separate rigidity criterion
	for attainment: a model bound is attained by nonzero inputs
	for some admissible choice of parameters if and only if
	\(K_\psi\equiv-\kappa\).
	Together with Theorem~\ref{thm:overview}, this shows that all
	three families can be simultaneously sharp without admitting
	nonzero extremizers, in contrast to the classical Gaussian
	Fock and standard weighted Bergman models, where the sharp
	bounds are attained by coherent states.
	
	The sharpness construction must satisfy three requirements:
	approximation of the model profile in recentered coordinates,
	global weighted integrability, and convergence of the full
	weighted norms. Local approximation alone does not exclude
	additional mass outside the coordinate neighborhoods.
	The Green condition allows us to construct global holomorphic
	extremizing sequences with the required norm limits. For the
	product inequality, we localize both factors at the same centers
	even when their weight parameters differ.

	\subsection{Setting and model bounds}
	
	Let \(X\) be either the unit disk \(\mathbb D\) or the complex plane
	\(\mathbb C\). Put \(R_X=1\) on the disk and \(R_X=\infty\) on the
	plane. Write \(D(z,R)\) for the open Euclidean disk centered at
	\(z\) with radius \(R>0\). Let \(dA=dx\,dy\), and use
	\(\partial_z=(\partial_x-i\partial_y)/2\) and
	\(\Delta=4\partial_z\partial_{\bar z}\). For a real potential, set
	\begin{equation}
		\label{eq:standing}
		\psi\in C^4(X),\qquad
		\lambda_\psi=\psi_{z\bar z}>0,\qquad
		ds_\psi^2=\lambda_\psi|dz|^2,\qquad
		d\nu_\psi=\lambda_\psi\,dA.
	\end{equation}
	The local scale and Gaussian curvature are
	\begin{equation}
		\label{eq:curvature}
		\rho_\psi=\lambda_\psi^{-1/2},\qquad
		K_\psi=-\frac{\Delta\log\lambda_\psi}{2\lambda_\psi}.
	\end{equation}
	We impose the local scale assumptions
	\begin{equation}
		\label{eq:L}
		\sup_X|\nabla\rho_\psi|<\infty,\qquad
		\sup_{z\in\mathbb D}\frac{\rho_\psi(z)}{1-|z|}<\infty
		\quad\text{if }X=\mathbb D.
	\end{equation}
	Unless otherwise stated, the standing assumptions are
	\eqref{eq:standing}, \eqref{eq:L}, and
	\(K_\psi\le-\kappa\) for a fixed \(\kappa\ge0\).
	On the plane we take \(\kappa=0\).
	Indeed, if \(\kappa>0\), the Ahlfors--Schwarz lemma~\cite{Ahlfors}
	applied on \(D(0,R)\) would give
	\(\lambda_\psi(0)\le4/(\kappa R^2)\) for every \(R>0\),
	contradicting \(\lambda_\psi(0)>0\).
	Write \(r=\kappa/4\).
	
	Let \(H(X)\) denote the space of holomorphic functions on \(X\).
	For \(p,a>0\), define
	\begin{equation}
		\label{eq:norms}
		A_a^p(\psi)=
		\left\{f\in H(X):
		\|f\|_{A_a^p(\psi)}^p
		:=\int_X|f|^pe^{-a\psi}\,d\nu_\psi<\infty\right\}.
	\end{equation}
	The domain is understood from \(\psi\). On the disk these are weighted
	Bergman spaces, while on the plane they are weighted Fock spaces.
	The norms here are taken with respect to the Hessian area
	\(d\nu_\psi=\lambda_\psi\,dA\).
	For \(p<1\), the norm notation denotes a quasi-norm.
	For background on weighted Bergman spaces on the disk and the unit
	ball, see
	\cite{BDK,HLS,HuWangZeng2026,SchusterVarolin2014,FanWangZeng2026}.
	For related weighted Fock spaces, see
	\cite{MMO2003,MarzoOrtega2009,SchusterVarolin2012,
		SeipYoussfi2013,ZengHuWang2025}.
	See also the references cited in these works.
	
	Write \(\Delta_{ds_\psi^2}=\lambda_\psi^{-1}\Delta\) for the
	Laplace--Beltrami operator of \(ds_\psi^2\).
	For \(0\ne f\in A_a^p(\psi)\), set \(u=|f|^pe^{-a\psi}\).
	Away from the zeros of \(f\), we have
	\[
	\Delta\log u=-4a\lambda_\psi,
	\qquad
	\Delta_{ds_\psi^2}\log u=-4a.
	\]
	Green's formula and the isoperimetric inequality for \(ds_\psi^2\)
	give a differential inequality for the decreasing rearrangement of
	\(u\) with respect to \(d\nu_\psi\). The resulting cumulative
	comparison yields concentration and bounds the power integrals
	used in the contractive embedding. Combined with the
	Hardy--Littlewood inequality, it also yields the product bound.
	
	For \(a>r\), define the model concentration function by
	\begin{equation}
		\label{eq:theta}
		\Theta_{a,r}(S)=
		\begin{cases}
			1-e^{-aS/\pi},&r=0,\\[2pt]
			1-(1+rS/\pi)^{1-a/r},&r>0,
		\end{cases}
		\qquad S\ge0.
	\end{equation}
	For \(r=0\), the Gaussian reference potential is \(\psi(z)=|z|^2\)
	on \(\mathbb C\).
	For \(\kappa>0\), the hyperbolic reference potential and density are
	\begin{equation}
		\label{eq:hypermodel}
		\psi_\kappa(z)=-\frac1r\log(1-|z|^2),\qquad
		\lambda_\kappa(z)=\frac1{r(1-|z|^2)^2}.
	\end{equation}
	The Gaussian comparison applies on both \(X=\mathbb C\) and
	\(X=\mathbb D\).
	
	\begin{theorem}
		\label{thm:upper}
		Under the standing assumptions, let \(p,q>0\) and \(a,b>r\).
		For \(f\in A_a^p(\psi)\) and \(g\in A_b^q(\psi)\),
		\begin{equation}
			\label{eq:product}
			\begin{aligned}
				\int_X|f|^p|g|^qe^{-(a+b)\psi}\,d\nu_\psi
				\le
				\frac{(a-r)(b-r)}{\pi(a+b-r)}
				\|f\|_{A_a^p(\psi)}^p
				\|g\|_{A_b^q(\psi)}^q.
			\end{aligned}
		\end{equation}
		For every \(t>1\),
		\begin{equation}
			\label{eq:contractive}
			\left(\frac{ta-r}{\pi}\right)^{1/(tp)}
			\|f\|_{A_{ta}^{tp}(\psi)}
			\le
			\left(\frac{a-r}{\pi}\right)^{1/p}
			\|f\|_{A_a^p(\psi)}.
		\end{equation}
		For every measurable \(E\subset X\) with
		\(\nu_\psi(E)=S\in(0,\infty)\),
		\begin{equation}
			\label{eq:concentration}
			\int_E|f|^pe^{-a\psi}\,d\nu_\psi
			\le\Theta_{a,r}(S)\|f\|_{A_a^p(\psi)}^p.
		\end{equation}
		If \(K_\psi<-\kappa\) everywhere, these inequalities are
		strict for nonzero inputs.
	\end{theorem}
	
	The parameter \(r\) is the model integrability threshold.
	For \(a>r\), the constant function in either reference model
	has weighted mass \(\pi/(a-r)\); the corresponding integral
	diverges for \(a\le r\).
	The threshold for nontriviality of a general weighted space
	can be larger.
	
	An inequality in Theorem~\ref{thm:upper} is sharp if the supremum
	of the quotient of its left-hand side by its right-hand side
	over nonzero admissible inputs is one.
	For concentration, the supremum also ranges over all measurable
	sets of the prescribed Hessian area.
	We set the corresponding supremum to zero if an input space is trivial.
	
	The model bounds can exceed the best constants even when the
	uniform curvature bound is optimal.
	For example, on \(\mathbb D\),
	\(\psi(z)=-\log(1-|z|^2)+|z|^2\)
	satisfies the local scale assumptions and
	\(\sup_{\mathbb D}K_\psi=-1\).
	For every \(p>0\), the space \(A_a^p(\psi)\) is nontrivial
	if and only if \(a>1\).
	Since \(K_\psi\le-1\), Theorem~\ref{thm:upper} gives the
	three comparison bounds with \(\kappa=1\) and \(r=1/4\).
	For fixed \(p,q>0\), \(t>1\), and \(S>0\), the best constants
	in the three inequalities are strictly below their model bounds
	for \(a>1\) sufficiently close to \(1\), with \(b=a\) in the
	product inequality (Proposition~\ref{ex:tight-bound}).
	These strict gaps on nontrivial input spaces show that
	optimality of the pointwise curvature bound does not guarantee
	sharpness of the model inequalities.
	The actual nontriviality threshold \(1\) exceeds the model
	threshold \(1/4\), making the global integrability obstruction
	explicit.

	\subsection{Criteria for simultaneous sharpness}
	
	Our main characterization relates sharpness of the three families
	to the existence of nonzero inputs near the model threshold \(r\).
	It also gives a geometric criterion in terms of Green integrals
	of the excess negative curvature.
	
	For a connected Dirichlet regular domain \(\Omega\Subset X\)
	containing zero, let \(G_\Omega=G_\Omega(0,\cdot)\) be its positive
	Dirichlet Green function with
	\(-\Delta G_\Omega=\delta_0^{\mathrm{Dirac}}\), where
	\(\delta_0^{\mathrm{Dirac}}\) is the unit point mass at \(0\). Put
	\begin{equation}
		\label{eq:green-general}
		W_\Omega=\int_\Omega G_\Omega\,d\nu_\psi,\qquad
		B_{\kappa,\Omega}=
		\int_\Omega G_\Omega(-K_\psi-\kappa)\,d\nu_\psi.
	\end{equation}
	We use the condition
	\begin{equation}
		\label{eq:Gk}
		\forall\varepsilon>0\ \exists C_\varepsilon<\infty:
		\quad B_{\kappa,\Omega}
		\leq\varepsilon W_\Omega+C_\varepsilon
		\quad\text{for every such }\Omega.
		\tag{$G_\kappa$}
	\end{equation}
	The domains may have holes. In the plane case \(\kappa=0\), this
	condition uses Dirichlet Green functions of bounded test domains.
	For each fixed \(\varepsilon>0\), the constant \(C_\varepsilon\)
	is independent of the size, shape, and topology of the test
	domain; the Green pole remains fixed at \(0\).
	When several potentials are involved,
	a superscript on a Green integral specifies the potential used to
	compute it.
	
	\begin{theorem}[Characterization of simultaneous sharpness]
		\label{thm:overview}
		Under the standing assumptions with \(\kappa\geq0\), the following
		statements are equivalent.
		\begin{enumerate}
			\item \label{opt:all}
			All three families of bounds in Theorem~\ref{thm:upper} are
			sharp for every admissible choice of parameters.
			
			\item \label{opt:one}
			At least one of the three families is sharp for every
			admissible choice of its parameters.
			
			\item \label{opt:nontrivial}
			There exist \(p_0>0\) and a sequence \(a_j>r\) decreasing to
			\(r\) such that \(A_{a_j}^{p_0}(\psi)\ne\{0\}\).
			
			\item \label{opt:green}
			The Green condition \eqref{eq:Gk} holds.
		\end{enumerate}
	\end{theorem}
	
	\begin{remark}
		The decisive issue is whether global holomorphic integrability
		requires the weight parameter to stay a positive distance above
		the model threshold \(r\). Nontriviality arbitrarily close to
		\(r\) at one fixed exponent suffices to rule out such a gap and
		hence to establish sharpness throughout the admissible range.
		Only the sequence in assertion~\ref{opt:nontrivial} is assumed;
		nontriviality for every \(p>0\) and \(a>r\) is a consequence.
		
		To explain the analytic role of \((G_\kappa)\), put
		\(M_\gamma=(\gamma+\kappa/2)\psi-\log\lambda_\psi\)
		for \(\gamma>0\), and let \(\omega_\Omega^0\) denote harmonic
		measure on \(\partial\Omega\) with pole \(0\).
		Green's formula gives
		\[
		\int_{\partial\Omega}M_\gamma\,d\omega_\Omega^0-M_\gamma(0)
		=4\gamma W_\Omega-2B_{\kappa,\Omega}.
		\]
		Thus \((G_\kappa)\) bounds these harmonic means from below,
		uniformly over the test domains, for every \(\gamma>0\).
		By Lemma~\ref{pot:controlled}, it is equivalent to the existence
		of finite subharmonic minorants \(v_\gamma\le M_\gamma\)
		satisfying
		\(0\le\partial_z\partial_{\bar z}v_\gamma
		\le\gamma\lambda_\psi\) in the sense of distributions.
		These minorants provide the global control needed for the
		holomorphic constructions. The Green condition therefore
		gives a geometric criterion for near-critical global
		holomorphic nontriviality.
	\end{remark}
	
	Simultaneous sharpness for all admissible parameters forces
	\(\kappa=-\sup_X K_\psi\).
	This follows by applying Theorem~\ref{thm:upper} with a larger
	curvature parameter and using the strict decrease of the product
	constant in \(r\).
	The converse fails, as Proposition~\ref{ex:tight-bound} shows.
	
	The criterion in
	Theorem~\ref{thm:overview} has several further forms that make it
	applicable without testing holomorphic extremizing sequences.
	In the hyperbolic case, we characterize simultaneous sharpness
	through harmonic lower bounds and sublevel area growth after
	harmonic correction, and give sufficient conditions that can
	be checked at the boundary
	(Section~\ref{sec:hyperbolic}).
	For radial potentials, we compute
	the critical weight parameter for nontriviality and express
	sharpness in terms of potential growth and the geometry of
	geodesic disks
	(Section~\ref{sec:radial}).
	We also determine when sharpness
	transfers between potentials with comparable Hessian densities
	(Corollaries~\ref{hcr:Green}
	and~\ref{hcr:hyperbolic-comparison}).

	\subsection{Attainment and extremizers}
	
	Theorem~\ref{thm:overview} determines when the model constants
	are best for all admissible parameters.
	Attainment by nonzero inputs for a single admissible choice
	of parameters already forces constant model curvature, as the
	following theorem shows. This rigidity statement requires
	only the standing assumptions.
	
	\begin{theorem}[Attainment and rigidity]
		\label{thm:attainment}
		Under the standing assumptions, the following are equivalent.
		\begin{enumerate}
			\item At least one of the bounds in Theorem~\ref{thm:upper}
			is attained by nonzero inputs for some admissible choice of
			parameters.
			
			\item All three model bounds are attained by nonzero inputs
			for every admissible choice of parameters.
			
			\item \(K_\psi\equiv-\kappa\) on \(X\).
		\end{enumerate}
		When \(\kappa=0\), these conditions hold precisely for
		\(X=\mathbb C\) with constant Hessian density
		\(\lambda_\psi=\lambda_0\).
		Writing
		\(\psi(z)=\lambda_0|z|^2+2\operatorname{Re}H(z)\)
		with \(H\) entire, the nonzero extremizers at parameters
		\((p,a)\) are
		\begin{equation}
			\label{eq:coherent-plane}
			f(z)=c\exp\!\left(\frac{2a}{p}
			\bigl(H(z)+\lambda_0\overline{\xi}z\bigr)\right),
			\qquad c\ne0,\quad \xi\in\mathbb C.
		\end{equation}
		When \(\kappa>0\), these conditions hold precisely for
		\(X=\mathbb D\) with \(\lambda_\psi=\lambda_\kappa\).
		Writing \(\psi=\psi_\kappa+2\operatorname{Re}H\) with
		\(H\in H(\mathbb D)\), the corresponding functions are
		\begin{equation}
			\label{eq:coherent-disk}
			f(z)=c\exp\!\left(\frac{2a}{p}H(z)\right)
			(1-\overline{\xi}z)^{-2a/(rp)},
			\qquad c\ne0,\quad \xi\in\mathbb D.
		\end{equation}
		The holomorphic power in \eqref{eq:coherent-disk} is defined
		using the logarithm that vanishes at \(z=0\).
		In each case, the displayed functions are exactly the nonzero
		extremizers for the contractive embedding for every \(t>1\).
		Equality in the product inequality for nonzero inputs holds
		if and only if both functions have the indicated form at their
		respective parameters and share the same center \(\xi\).
		Equality in the concentration inequality for a nonzero function
		holds if and only if the function has the indicated form and
		the set agrees, up to a \(\nu_\psi\)-null set, with the geodesic
		disk of Hessian area \(S\) centered at \(\xi\).
	\end{theorem}
	
	Under \((G_\kappa)\), if \(K_\psi\not\equiv-\kappa\), all three
	model bounds are sharp for every admissible choice of parameters
	and have no nonzero extremizers. On \(\mathbb D\), this applies
	to every Gaussian comparison satisfying \((G_0)\), since the
	standing assumptions exclude a flat metric on the disk.
	For example,
	the potentials \(\psi(z)=A(1-|z|^2)^{-\sigma}\), with \(A,\sigma>0\),
	satisfy \((G_0)\) and have sharp Gaussian bounds without nonzero
	extremizers (Proposition~\ref{prop:powers}).
	Proposition~\ref{ex:plane-sharp} gives analogous examples on
	\(\mathbb C\), including \(\psi(z)=|z|^2+|z|^4\).
	Together with Proposition~\ref{ex:tight-bound}, these examples
	distinguish optimality of the curvature bound from sharpness
	of the model inequalities, and sharpness from attainment
	by nonzero inputs.
	
	For \(a>r\), let \(P_a\) be the orthogonal projection from
	\(L^2(X,e^{-a\psi}d\nu_\psi)\) onto \(A_a^2(\psi)\), and define
	\(T_Ef=P_a(\mathbf1_Ef)\).
	The same distinction arises for localization operators \(T_E\).
	Under \((G_\kappa)\), for every \(a>r\) and \(S\in(0,\infty)\),
	the supremum of \(\|T_E\|\) on \(A_a^2(\psi)\) over all measurable
	sets \(E\) with \(\nu_\psi(E)=S\) is \(\Theta_{a,r}(S)\).
	If \(K_\psi\not\equiv-\kappa\), no such set attains this supremum
	(Corollary~\ref{cor:operator}).

	\subsection{Proof strategy and organization}
	
	The curvature bound gives an isoperimetric inequality and hence a
	cumulative rearrangement estimate for all three comparisons.
	Attainment of any one model bound by nonzero inputs forces
	isoperimetric equality on almost every positive superlevel set,
	and hence \(K_\psi\equiv-\kappa\).
	
	We prove the implication from fixed-exponent near-critical
	nontriviality to \eqref{eq:Gk} by using positive kernels to
	construct subharmonic minorants from nonzero inputs and then
	applying Green's formula.
	For the implication from \eqref{eq:Gk} to simultaneous sharpness,
	controlled subharmonic minorants provide global estimates
	for the extremizing sequences.
	In the hyperbolic case,
	the resulting harmonic lower bounds give an integrable majorant
	after recentering by disk automorphisms.
	
	In the Gaussian case, affine rescaling and auxiliary weights
	from the controlled minorants allow us to solve the cutoff
	\(\bar\partial\) equation with an error tending to zero in the
	global weighted \(L^2\) norm. After normalization at the centers,
	the pointwise estimate gives a matching lower bound for the
	full norm. Combining the resulting norm limit with local
	compactness identifies the Gaussian profile. Agreement between
	the limiting local mass and the full mass then yields the
	vanishing tail estimate. Integer powers extend the construction
	to every positive integrability exponent.
	The two inputs in the product inequality are constructed at
	common centers.
	
	Section~\ref{sec:local} establishes the local estimates and the
	isoperimetric comparison. Section~\ref{sec:rearrangement} proves
	the three inequalities and the attainment theorem,
	with an application to localization operators.
	Section~\ref{sec:controlled-minorants} proves the obstacle estimates
	and shows that the Green condition is equivalent to the existence
	of controlled subharmonic minorants. Section~\ref{sec:hyperbolic}
	treats hyperbolic sharpness, while Section~\ref{sec:gaussian} proves
	Gaussian localization, completes the proof of
	Theorem~\ref{thm:overview}, and studies the transfer of sharpness
	between potentials with comparable Hessian densities.
	Section~\ref{sec:radial} develops the radial characterizations,
	and Section~\ref{sec:examples} gives examples and limitations.
	
	\bigskip
	\noindent\textbf{Notation.}
	When the potential \(\psi\) is clear from the context, we write
	\(\lambda,\rho,\nu\) for
	\(\lambda_\psi,\rho_\psi,\nu_\psi\), respectively.
	For nonnegative quantities \(A\) and \(B\), we write
	\(A\lesssim B\) if \(A\le CB\) for some constant \(C>0\)
	independent of the variables under consideration.
	We write \(A\gtrsim B\) if \(B\lesssim A\), and
	\(A\asymp B\) if both \(A\lesssim B\) and \(B\lesssim A\) hold.
	
	\bigskip
	\noindent\textbf{AI Statement.}
	The authors used artificial intelligence tools for language editing,
	\LaTeX{} formatting, and limited assistance with individual mathematical
	arguments. The overall proof strategy and mathematical development
	are the authors' own. All mathematical content was independently
	reviewed and verified by the authors, who take full responsibility
	for the final manuscript.

	\section{Hessian geometry and the sharp isoperimetric comparison}
	\label{sec:local}
	\begin{lemma}
		\label{lem:scale}
		Under \eqref{eq:standing} and \eqref{eq:L}, there is $d>0$ such that
		$\overline{D(z,2d\rho(z))}\subset X$ for every $z\in X$ and
		\[
		\tfrac12\rho(z)\le\rho(w)\le\tfrac32\rho(z)
		\quad \text{whenever }|w-z|\le2d\rho(z).
		\]
		The metric \(ds_\psi^2\) is complete and \(\nu_\psi(X)=\infty\).
		For every compact set \(K\subset X\), there is \(0<R<R_X\)
		such that \(\overline{D(z,2d\rho(z))}\cap K=\varnothing\)
		whenever \(z\in X\) and \(|z|>R\).
	\end{lemma}
	\begin{proof}
		Let $L>0$ be a Lipschitz bound for $\rho$, and take $2dL\le1/2$.
		On the disk, put $C_\partial=\sup_{\mathbb D}\rho(z)/(1-|z|)$
		and also take $2dC_\partial\le1/2$. Then $\overline{D(z,2d\rho(z))}\subset X$.
		For \(z,w\in X\) with \(|w-z|\le 2d\rho(z)\), we have
		\[
		|\rho(w)-\rho(z)|
		\le L|w-z|
		\le 2dL\rho(z)
		\le \tfrac12\rho(z).
		\]
		This gives the stated comparison for \(\rho\).
		On the unit disk, the metric length and area elements satisfy
		\[
		ds_\psi\ge C_\partial^{-1}\frac{|dz|}{1-|z|},\qquad
		d\nu_\psi\ge C_\partial^{-2}(1-|z|)^{-2}dA.
		\]
		The metric $ds_\psi^2$ is complete and $\nu_\psi(X)=\infty$.
		Since $2d\rho(z)\le (1-|z|)/2$, each
		$w\in\overline{D(z,2d\rho(z))}$ satisfies
		\[
		1-|w|\le 1-|z|+|w-z|\le \tfrac32(1-|z|).
		\]
		Thus the closed disks are eventually disjoint from every compact
		subset of $\mathbb D$ as $|z|\uparrow1$.
		On the plane, $\rho(z)\le\rho(0)+L|z|$, so the length and area elements
		are bounded below by $|dz|/(\rho(0)+L|z|)$ and
		$(\rho(0)+L|z|)^{-2}dA$, respectively. These bounds again imply that \(ds_\psi^2\) is complete and that \(\nu_\psi(\mathbb C)=\infty\). Since $|w|\ge |z|/2-2d\rho(0)$ for every
		$w\in\overline{D(z,2d\rho(z))}$, the closed disks are eventually
		disjoint from every compact subset of $\mathbb C$ as $|z|\to\infty$.
	\end{proof}
	
	\begin{lemma}
		\label{loc:estimate}
		Let \(d\) be as in Lemma~\ref{lem:scale}. For every \(a>0\) and
		\(0<b\le d\) there is \(C_{a,b}<\infty\) such that for every
		\(z\in X\), \(p>0\), and \(f\) holomorphic on \(D(z,2b\rho(z))\),
		\begin{equation}
			\label{loc:evaluation}
			|f(z)|^pe^{-a\psi(z)}
			\le C_{a,b}\int_{D(z,b\rho(z))}|f|^pe^{-a\psi}\,d\nu_\psi.
		\end{equation}
		If \(f\in A_a^p(\psi)\), then
		\(|f(z)|^pe^{-a\psi(z)}\) is bounded on \(X\)
		and tends uniformly to zero as \(|z|\uparrow R_X\).
	\end{lemma}
	\begin{proof}
		On \(D(z,2b\rho(z))\), the density \(\lambda\) is comparable to
		\(\lambda(z)\) by Lemma~\ref{lem:scale}. Solve
		\(\Delta P=4\lambda\) on this disk with zero boundary values.
		Since \(\Delta P=4\lambda\ge0\) and \(P=0\) on the boundary,
		the maximum principle gives \(P\le0\). By
		Lemma~\ref{lem:scale}, \(\lambda(w)\le4\rho(z)^{-2}\) on
		\(D(z,2b\rho(z))\). Set
		\[
		Q(w)=4\rho(z)^{-2}\bigl(|w-z|^2-4b^2\rho(z)^2\bigr).
		\]
		Then \(Q=0\) on the boundary and
		\(\Delta Q=16\rho(z)^{-2}\ge\Delta P\). Thus \(P-Q\) is
		superharmonic with zero boundary values, so the minimum
		principle gives \(P\ge Q\). Consequently,
		\[
		-16b^2\le Q\le P\le0
		\qquad\text{on }D(z,2b\rho(z)).
		\]
		Since \(\Delta(\psi-P)=0\), the function \(\psi-P\) is harmonic
		on the simply connected disk \(D(z,2b\rho(z))\). Hence we may
		write \(\psi-P=2\operatorname{Re}H\) with \(H\) holomorphic
		on that disk. Apply the submean inequality to the subharmonic function
		\(|f\exp(-2aH/p)|^p\) on \(D(z,b\rho(z))\). The bounds on \(P\)
		and the comparison \(\lambda\asymp\rho(z)^{-2}\) then give
		\eqref{loc:evaluation} with a constant independent of \(p\) and \(z\).
		For \(f\in A_a^p(\psi)\), the integral over \(X\) is finite, so
		\eqref{loc:evaluation} gives boundedness of the weighted density.
		Given \(\varepsilon>0\), choose a compact set \(K\subset X\) such that
		\[
		C_{a,b}\int_{X\setminus K}|f|^pe^{-a\psi}\,d\nu_\psi
		<\varepsilon.
		\]
		By Lemma~\ref{lem:scale}, there is \(0<R<R_X\) such that
		\(\overline{D(z,2d\rho(z))}\cap K=\varnothing\) whenever
		\(z\in X\) and \(|z|>R\). Since \(b\le d\), \eqref{loc:evaluation}
		then gives
		\[
		|f(z)|^pe^{-a\psi(z)}
		\le C_{a,b}\int_{X\setminus K}|f|^pe^{-a\psi}\,d\nu_\psi
		<\varepsilon
		\qquad (z\in X,\ |z|>R).
		\]
	\end{proof}
	
	For a piecewise smooth curve $\Gamma$, let
	$L_\psi(\Gamma)=\int_\Gamma\sqrt{\lambda_\psi}\,|dz|$ denote its length.
	
	\begin{lemma}
		\label{lem:iso}
		Let \(E\Subset X\) be a nonempty open set with \(C^2\) boundary,
		possibly disconnected. If \(K_\psi\le-\kappa\le0\), then
		\begin{equation}
			\label{eq:iso}
			L_\psi(\partial E)^2\ge4\pi \nu_\psi(E)+\kappa \nu_\psi(E)^2.
		\end{equation}
		Equality requires \(E\) to be a Jordan domain and
		\(K_\psi\equiv-\kappa\) on \(E\). In particular, the inequality
		is strict if \(K_\psi<-\kappa\) at any point of \(E\).
	\end{lemma}
	\begin{proof}
		For a topological disk this is the Bol--Fiala inequality
		in~\cite[Theorem 4.3 and (4.25)]{Osserman}. To justify the
		comparison for a positive \(C^2\) metric density, set
		\(u=\log\lambda_\psi\) and convolve locally on a neighborhood of
		the closed disk with a nonnegative mollifier \(\eta_\varepsilon\)
		of unit mass. Since \(\Delta u\ge2\kappa e^u\), Jensen's inequality gives
		\[
		\Delta(u*\eta_\varepsilon)\ge2\kappa(e^u*\eta_\varepsilon)
		\ge2\kappa e^{u*\eta_\varepsilon}.
		\]
		Thus the regularized metrics retain the curvature bound and
		their areas and perimeters converge to those of the original
		metric. A \(C^2\) Jordan boundary can also be approximated in
		\(C^1\) by smooth Jordan curves.
		
		For a general \(E\), take the outermost boundary curves and let
		\(D_\ell\) be their bounded Jordan interiors. These disks are
		disjoint and their closures lie in \(X\) by simple connectivity.
		Write $A_\ell=\nu_\psi(D_\ell)$ and $L_\ell=L_\psi(\partial D_\ell)$.
		Then $E\subset\bigcup D_\ell$, $L_\psi(\partial E)\ge\sum L_\ell$,
		and $L_\ell^2\ge4\pi A_\ell+\kappa A_\ell^2$.
		In particular $L_\ell\ge\sqrt\kappa A_\ell$, so
		\[
		\left(\sum L_\ell\right)^2
		\ge4\pi\sum A_\ell+\kappa\left(\sum A_\ell\right)^2.
		\]
		This implies \eqref{eq:iso}.
		
		In fact \(L_\ell>\sqrt\kappa A_\ell\) for every \(\ell\), since
		\(A_\ell>0\). Thus two or more outermost disks give a strict
		inequality through the cross terms. Discarding any inner boundary
		component also makes the perimeter comparison strict. Therefore
		equality requires \(E\) to be a Jordan domain.
		
		To prove rigidity, suppose that \(K_\psi<-\kappa\) at some
		point of \(E\). Put \(u=\log\lambda_\psi\), and choose a
		nonnegative, nonzero \(\chi\in C_c^\infty(E)\) supported
		in a neighborhood where \(\Delta u-2\kappa e^u>0\).
		This difference has a positive minimum on \(\operatorname{supp}\chi\).
		Thus, for all sufficiently small \(\varepsilon>0\),
		\[
		\Delta(u+\varepsilon\chi)\ge 2\kappa e^{u+\varepsilon\chi}
		\quad\text{on }X.
		\]
		Indeed, the perturbation of \(\Delta u-2\kappa e^u\) tends
		uniformly to zero on the support and vanishes off it.
		The metric \(e^{u+\varepsilon\chi}|dz|^2\) has the same
		boundary length on \(\partial E\), but its area
		\(A_\varepsilon=\int_E e^{u+\varepsilon\chi}\,dA\)
		is strictly larger than \(\nu_\psi(E)\). Applying the
		isoperimetric bound just proved to this metric yields
		\[
		L_\psi(\partial E)^2\ge 4\pi A_\varepsilon+\kappa A_\varepsilon^2
		>4\pi\nu_\psi(E)+\kappa\nu_\psi(E)^2.
		\]
		Hence equality requires \(K_\psi\equiv-\kappa\) on \(E\).
		
	\end{proof}
	
	\section{Comparison inequalities and equality cases}
	\label{sec:rearrangement}
	
	In the Hessian area coordinate \(s\geq0\), define the normalized
	model density for \(a>r\geq0\) by
	\[
	v_{a,r}(s):=\Theta_{a,r}'(s)=
	\begin{cases}
		\dfrac{a}{\pi}e^{-as/\pi},& r=0,\\[6pt]
		\dfrac{a-r}{\pi}\left(1+\dfrac{rs}{\pi}\right)^{-a/r},& r>0.
	\end{cases}
	\]
	Then
	\[
	\Theta_{a,r}(S)=\int_0^S v_{a,r}(s)\,ds,
	\qquad \int_0^\infty v_{a,r}(s)\,ds=1.
	\]
	For \(a,b>r\), direct integration gives
	\begin{equation}
		\label{eq:C}
		\int_0^\infty v_{a,r}(s)v_{b,r}(s)\,ds
		=\frac{(a-r)(b-r)}{\pi(a+b-r)}.
	\end{equation}
	
	\begin{lemma}
		\label{lem:distribution}
		Let $0\ne f\in A_a^p(\psi)$, $p,a>0$, and put
		$u=|f|^pe^{-a\psi}$, $t_0=\max u$, and
		$\mu(t)=\nu_\psi(\{u>t\})$. Then \(0<t_0<\infty\), and
		\(\mu\) is continuous and strictly decreasing on \((0,t_0)\), with
		\(\mu(t_0)=0\) and \(\lim_{t\downarrow0}\mu(t)=\infty\).
		For every \(0<\epsilon<t_0\), the function \(\mu\) is
		absolutely continuous on \([\epsilon,t_0]\). It satisfies
		\begin{equation}
			\label{eq:mu}
			-t\mu'(t)\ge\frac\pi a+\frac\kappa{4a}\mu(t)
			\quad\text{for almost every }t\in(0,t_0).
		\end{equation}
		The decreasing rearrangement $h=u^*$ is the inverse of $\mu$,
		with \(h(0)=\lim_{s\downarrow0}h(s)=t_0\). It is locally Lipschitz
		and satisfies
		\begin{equation}
			\label{eq:rearr-diff}
			(\pi+rs)h'(s)+ah(s)\ge0\quad\text{for almost every }s>0,
			\qquad \int_0^\infty h\,ds=\|f\|_{A_{a}^{p}(\psi)}^{p}.
		\end{equation}
		Both differential inequalities are strict almost everywhere under
		$K_\psi<-\kappa$ everywhere.
	\end{lemma}
	\begin{proof}
		Lemma~\ref{loc:estimate} gives boundedness and vanishing of $u$ off compact sets,
		so \(u\) attains a positive maximum and has relatively compact
		positive superlevel sets. Away from the discrete zero set of \(f\),
		\(u\) is \(C^4\) and
		\begin{equation}
			\label{eq:log-density}
			\Delta\log u=-4a\lambda<0.
		\end{equation}
		The critical set $\{\nabla u=0\}\cap\{u>0\}$ has area zero.
		Indeed, the derivative of a $C^1$ function vanishes almost everywhere
		on its zero set. Applying this to each component of $\nabla u$
		gives $D^2u=0$ almost everywhere on the critical set, contradicting
		\eqref{eq:log-density} if it had positive area. The same fact applied
		to $u-t$ shows that every positive level has area zero.
		
		Coarea on each compact positive level band, with the null critical
		set removed, gives
		\[
		\mu(t)=\int_t^{t_0}\left(\int_{\{u=\tau\}}
		\frac\lambda{|\nabla u|}\,d\ell\right)d\tau,
		\]
		where \(d\ell\) denotes Euclidean arclength.
		This proves the stated absolute continuity. Since \(X\) is
		connected and \(\inf_X u=0\), the function \(u\) takes every
		value in \((0,t_0)\). The preimage of each open subinterval has
		positive Hessian area, giving strict decrease. The limit at zero is infinite by
		Lemma~\ref{lem:scale}, since the zero set of $f$ is null.
		
		By Sard's theorem, almost every \(t\in(0,t_0)\) is a regular value.
		The implicit function theorem gives a \(C^4\) boundary for the
		relatively compact set \(E_t=\{u>t\}\). Since \(u\ge t>0\) on
		\(\overline{E_t}\), the function \(f\) has no zeros there.
		On \(\partial E_t\), the outward normal derivative of
		\(\log u\) equals \(-|\nabla u|/t\). Green's formula and coarea give
		\[
		\int_{\partial E_t}|\nabla u|\,d\ell=4at\mu(t),\qquad
		-\mu'(t)=\int_{\partial E_t}\frac\lambda{|\nabla u|}\,d\ell.
		\]
		Consequently Cauchy--Schwarz and \eqref{eq:iso} give
		\[
		4\pi\mu(t)+\kappa\mu(t)^2
		\le L_\psi(\partial E_t)^2\le-4at\mu(t)\mu'(t).
		\]
		Division proves \eqref{eq:mu}, including its strict form.
		This lower bound for $-\mu'$ makes the inverse locally Lipschitz.
		Inverse differentiation gives \eqref{eq:rearr-diff}; absolute
		continuity of $\mu$ sends the exceptional null set to a null set,
		also preserving the strict conclusion. Equimeasurability gives
		the integral identity.
	\end{proof}
	
	If \(r>0\), integration of \eqref{eq:rearr-diff} yields
	\[
	h(s)\ge h(0)(1+rs/\pi)^{-a/r}.
	\]
	Thus a nonzero input requires \(a>r\), since \(h\) is integrable.
	
	\begin{lemma}
		\label{lem:cumulative}
		Suppose $a>r\ge0$ and $h$ is nonnegative, nonincreasing, locally
		absolutely continuous, has integral $N\in(0,\infty)$, and satisfies
		\( (\pi+rs)h'+ah\ge0\). Write \(h(0)=\lim_{s\downarrow0}h(s)\).
		For every \(S>0\),
		\begin{equation}
			\label{eq:cumulative}
			\int_0^S h\,ds\le N\Theta_{a,r}(S),\qquad
			h(0)\le N\frac{a-r}\pi.
		\end{equation}
		Equality in the cumulative bound for some \(S>0\), or equality
		in the endpoint bound \(h(0)\le Nv_{a,r}(0)\), is equivalent to
		\(h=Nv_{a,r}\). For every nonnegative nonincreasing \(W\),
		\begin{equation}
			\label{eq:test-weight}
			\int_0^\infty hW\,ds\le N\int_0^\infty v_{a,r}W\,ds.
		\end{equation}
		If $W$ is locally absolutely continuous, $-W'>0$ almost everywhere,
		and both integrals are finite, equality also forces $h=Nv_{a,r}$.
	\end{lemma}
	\begin{proof}
		Write \(v=v_{a,r}\). Since \(v'/v=-a/(\pi+rs)\), the
		differential inequality shows that \(h/v\) is nondecreasing.
		For any \(S>0\), its average over \((0,S)\) with respect
		to \(v(s)\,ds\) is at most its average over \((S,\infty)\).
		The average over the full half-line is \(N\), since
		\(\int_0^\infty v\,ds=1\). It follows that
		\(\int_0^S h\,ds\le N\int_0^S v\,ds=N\Theta_{a,r}(S)\).
		If equality holds, both averages equal \(N\). By monotonicity
		this forces \(h/v\) to be constant, and hence \(h=Nv\).
		
		Dividing the cumulative bound by \(S\) and letting \(S\downarrow0\)
		gives \(h(0)\le Nv_{a,r}(0)=N(a-r)/\pi\).
		If equality holds in this endpoint estimate, monotonicity gives
		\(h\ge Nv_{a,r}\), and equality of the total masses yields
		\(h=Nv_{a,r}\). Conversely, \(h=Nv_{a,r}\) gives equality
		in both bounds in \eqref{eq:cumulative}.
		
		Decreasing step weights give \eqref{eq:test-weight}, followed
		by monotone approximation. For a locally absolutely continuous
		weight \(W\), write \(W(s)=W(\infty)+\int_s^\infty(-W'(S))\,dS\).
		Apply Tonelli to the two nonnegative integrals in
		\eqref{eq:test-weight}. When both are finite, subtracting them
		cancels the terms with \(W(\infty)\) and gives
		\[
		N\int_0^\infty v_{a,r}W\,ds-\int_0^\infty hW\,ds
		=\int_0^\infty D(S)(-W'(S))\,dS,\qquad
		D(S)=\int_0^S(Nv_{a,r}-h)\,ds\ge0 .
		\]
		Thus equality with \(-W'>0\) a.e. forces \(D=0\) by continuity.
	\end{proof}
	
	\begin{lemma}
		\label{lem:profile-product}
		Let $h_1,h_2$ satisfy Lemma~\ref{lem:cumulative} at parameters
		$a,b>r$, with masses $N_1,N_2$. Then
		\begin{align}
			\label{eq:profile-product}
			\int_0^\infty h_1h_2\,ds&\le \frac{(a-r)(b-r)}{\pi(a+b-r)}N_1N_2,\\
			\label{eq:profile-power}
			\int_0^\infty h_1^t\,ds
			&\le\frac\pi{ta-r}\left(\frac{a-r}\pi N_1\right)^t
			\qquad(t>1).
		\end{align}
		Equality in \eqref{eq:profile-product} holds if and only if
		\(h_1=N_1v_{a,r}\) and \(h_2=N_2v_{b,r}\).
		Equality in \eqref{eq:profile-power} holds if and only if
		\(h_1=N_1v_{a,r}\).
	\end{lemma}
	\begin{proof}
		Apply \eqref{eq:test-weight} first with $W=h_2$ and then with
		$W=v_{a,r}$ to get
		$\int h_1h_2\le N_1\int v_{a,r}h_2\le N_1N_2\int v_{a,r}v_{b,r}$.
		Evaluating the last integral by \eqref{eq:C} gives
		\eqref{eq:profile-product}.
		If equality holds, the second comparison with the strictly
		decreasing weight \(v_{a,r}\) gives \(h_2=N_2v_{b,r}\).
		This makes \(h_2\) a strictly decreasing test weight in the
		first comparison, so \(h_1=N_1v_{a,r}\). Both model profiles
		give equality.
		
		For the power bound put \(V=N_1v_{a,r}\). The endpoint estimate
		in \eqref{eq:cumulative} and integrability give \(h_1\in L^t\).
		Use \(W=h_1^{t-1}\) in \eqref{eq:test-weight} and apply
		H\"older's inequality to get
		\[
		\int_0^\infty h_1^t\,ds
		\le\int_0^\infty Vh_1^{t-1}\,ds
		\le\|V\|_t\|h_1\|_t^{t-1}.
		\]
		Dividing by \(\|h_1\|_t^{t-1}\) and integrating \(V^t\) proves
		\eqref{eq:profile-power}. Equality in H\"older requires
		proportionality, and the masses agree, so \(h_1=V\).
	\end{proof}
	
	\begin{proof}[Proof of Theorem~\ref{thm:upper}]
		The inequalities are immediate when an input is zero. Assume
		\(f\ne0\) and, for the product estimate, \(g\ne0\). Set
		\(u=|f|^pe^{-a\psi}\). Lemmas~\ref{lem:distribution}
		and~\ref{lem:cumulative} give
		\begin{equation}
			\label{eq:common-comparison}
			\int_0^S u^*\,ds\le \|f\|_{A_{a}^{p}(\psi)}^{p}\Theta_{a,r}(S).
		\end{equation}
		For the product estimate, set \(v=|g|^qe^{-b\psi}\).
		The Hardy--Littlewood inequality gives
		\(\int_Xuv\,d\nu\le\int_0^\infty u^*v^*\,ds\).
		Applying \eqref{eq:profile-product} to \(u^*\) and \(v^*\)
		proves \eqref{eq:product}.
		Equimeasurability and \eqref{eq:profile-power} give
		\eqref{eq:contractive} and the inclusion
		\(A_a^p(\psi)\subset A_{ta}^{tp}(\psi)\) for every \(t>1\).
		
		For concentration, fix \(S>0\) and put \(F=\{u>u^*(S)\}\).
		Since \(u^*\) is the inverse of \(\mu\), we have
		\(\nu(F)=\mu(u^*(S))=S\). For every measurable \(E\) with
		\(\nu(E)=S\),
		\[
		\int_Fu\,d\nu-\int_Eu\,d\nu
		=\int_X(\mathbf1_F-\mathbf1_E)(u-u^*(S))\,d\nu\ge0.
		\]
		By equimeasurability,
		\(\int_Fu\,d\nu=\int_0^S u^*(s)\,ds\).
		Combining these two relations with \eqref{eq:common-comparison}
		proves \eqref{eq:concentration}.
		
		If \(K_\psi<-\kappa\) everywhere on \(X\), then the differential
		inequality in \eqref{eq:rearr-diff} is strict almost everywhere
		for each nonzero input. Equality in any of the three bounds would
		force \(u^*=\|f\|_{A_a^p(\psi)}^p v_{a,r}\) by the equality
		conditions in Lemmas~\ref{lem:cumulative}
		and~\ref{lem:profile-product}. This model profile satisfies
		\((\pi+rs)(u^*)'+au^*=0\), so all three bounds are strict.
	\end{proof}
	
	\begin{proposition}
		\label{prop:equality}
		Under the assumptions of Theorem~\ref{thm:upper}, let \(f\ne0\)
		and put \(u=|f|^pe^{-a\psi}\) and \(N=\|f\|_{A_a^p(\psi)}^p\).
		For a given \(t>1\), equality in \eqref{eq:contractive} holds
		if and only if \(u^*=Nv_{a,r}\). If \(E\subset X\) is measurable
		and \(\nu_\psi(E)=S\in(0,\infty)\), then equality in
		\eqref{eq:concentration} holds if and only if \(u^*=Nv_{a,r}\)
		and \(\nu_\psi(E\mathbin\triangle\{u>u^*(S)\})=0\).
		
		For \(g\ne0\), set \(u_1=|f|^pe^{-a\psi}\) and
		\(u_2=|g|^qe^{-b\psi}\). Equality in \eqref{eq:product}
		holds if and only if
		\(u_1^*=\|f\|_{A_a^p(\psi)}^p v_{a,r}\),
		\(u_2^*=\|g\|_{A_b^q(\psi)}^q v_{b,r}\), and
		\[
		\nu_\psi\bigl(\{u_1>u_1^*(s)\}\mathbin\triangle
		\{u_2>u_2^*(s)\}\bigr)=0\qquad(s>0).
		\]
	\end{proposition}
	\begin{proof}
		The contractive equality criterion follows from
		\eqref{eq:profile-power} by equimeasurability. For concentration,
		put \(F=\{u>u^*(S)\}\). Equality in the cumulative bound at \(S\)
		is equivalent to \(u^*=Nv_{a,r}\) by Lemma~\ref{lem:cumulative}.
		The difference \(\int_Fu\,d\nu-\int_Eu\,d\nu\) is the integral
		of \((\mathbf1_F-\mathbf1_E)(u-u^*(S))\). This integrand vanishes
		off \(E\mathbin\triangle F\) and is strictly positive on
		\(E\mathbin\triangle F\) away from the null level set
		\(\{u=u^*(S)\}\). The difference therefore vanishes exactly
		when \(\nu_\psi(E\mathbin\triangle F)=0\).
		
		Equality in the product bound requires both model profiles by
		\eqref{eq:profile-product} and equality in the Hardy--Littlewood
		inequality. Write \(F_i(x)=\{u_i>x\}\), \(i=1,2\).
		By the layer-cake formula, equality in Hardy--Littlewood is
		equivalent to
		\[
		\nu_\psi(F_1(x)\cap F_2(y))
		=\min\{\nu_\psi(F_1(x)),\nu_\psi(F_2(y))\}
		\]
		for almost every \(x,y>0\). Each positive level set of \(u_i\)
		is null. On compact intervals of positive levels the indicators
		are dominated by indicators of finite-area superlevel sets.
		Dominated convergence gives continuity of both sides in
		\(x,y>0\), so the identity holds for every such pair. Taking
		\(x=u_1^*(s)\) and \(y=u_2^*(s)\) gives two sets of area \(s\)
		whose intersection also has area \(s\).
		
		Conversely, if the equal-area superlevel sets of \(u_1\) and
		\(u_2\) agree up to null sets for every \(s>0\), then for any
		two positive levels the smaller superlevel set is contained
		in the larger one up to a null set, by nestedness of the
		superlevel sets of each \(u_i\). Thus the displayed intersection
		identity holds. The layer-cake formula gives equality in
		Hardy--Littlewood, and the two model profiles give equality
		in \eqref{eq:profile-product}.
	\end{proof}
	
	\begin{proof}[Proof of Theorem~\ref{thm:attainment}]
		Suppose that one of the model bounds is attained by nonzero inputs.
		For each function \(f\) involved in equality, with parameters
		\((p,a)\), set \(u=|f|^pe^{-a\psi}\). By
		Proposition~\ref{prop:equality}, \(u^*=Nv_{a,r}\), where
		\(N=\|f\|_{A_a^p(\psi)}^p\). The model profile satisfies
		\((\pi+rs)(u^*)'(s)=-au^*(s)\). Hence the inverse distribution
		\(\mu(\tau)=\nu_\psi(\{u>\tau\})\) satisfies
		\[
		-a\tau\mu'(\tau)=\pi+r\mu(\tau)
		\qquad (0<\tau<\max_X u).
		\]
		For almost every regular level \(\tau\), the two ends of the
		coarea and perimeter estimate in Lemma~\ref{lem:distribution}
		therefore agree:
		\[
		4\pi\mu(\tau)+\kappa\mu(\tau)^2
		\le L_\psi(\partial\{u>\tau\})^2
		\le -4a\tau\mu(\tau)\mu'(\tau)
		=4\pi\mu(\tau)+\kappa\mu(\tau)^2 .
		\]
		Lemma~\ref{lem:iso} yields \(K_\psi=-\kappa\) on each of these
		superlevel sets. A sequence of such levels tending to zero gives
		\(K_\psi=-\kappa\) wherever \(f\ne0\), and continuity extends
		the identity to \(X\).
		
		Conversely, suppose that \(K_\psi\equiv-\kappa\).
		Lemma~\ref{lem:scale} gives completeness, and \(X\) is simply
		connected. The metric is smooth by interior elliptic regularity
		applied to \(\Delta\log\lambda_\psi=2\kappa\lambda_\psi\).
		The classification of complete simply connected surfaces of
		constant curvature gives an orientation-preserving isometry from
		the corresponding model onto \(X\). Such an isometry is
		biholomorphic because the metrics are conformal. If \(\kappa=0\),
		the isometry is an injective entire map into \(\mathbb C\) and
		hence affine. This forces \(X=\mathbb C\) and
		\(\lambda_\psi=\lambda_0>0\). If \(\kappa>0\), we have
		\(X=\mathbb D\) and the isometry is a disk automorphism.
		Invariance of the model metric under disk automorphisms gives
		\(\lambda_\psi=\lambda_\kappa\). In either case, subtracting the
		corresponding model potential from \(\psi\) leaves a harmonic
		function, which is \(2\operatorname{Re}H\) on \(X\).
		
		To identify the equality functions, define the centered potential
		\[
		Q_\xi(z)=
		\begin{cases}
			\lambda_0|z-\xi|^2, & \kappa=0,\\
			\psi_\kappa\bigl((z-\xi)/(1-\overline{\xi}z)\bigr),
			& \kappa>0 .
		\end{cases}
		\]
		It is radial about \(\xi\) in the corresponding model metric,
		strictly increasing with the distance from \(\xi\), and satisfies
		\(\Delta Q_\xi=4\lambda_\psi\).
		An equality input has a regular superlevel set \(E_\tau=\{u>\tau\}\)
		attaining \eqref{eq:iso}, as shown above. In the constant-curvature
		model, isoperimetric equality characterizes geodesic
		disks~\cite[Section~4, Part~II]{Osserman}. Let \(\xi\) be the
		center of this disk and \(q_\tau\) the constant value of
		\(Q_\xi\) on its boundary. By \eqref{eq:log-density},
		\(\log u+aQ_\xi\) is harmonic on \(E_\tau\) and has constant
		boundary value \(\log\tau+aq_\tau\). Thus
		\(u=\tau e^{aq_\tau}e^{-aQ_\xi}\) on \(E_\tau\).
		
		Let \(F\) be the function in \eqref{eq:coherent-plane} or
		\eqref{eq:coherent-disk} with \(c=1\) and the same center.
		In the plane \(|F|^pe^{-a\psi}=e^{a\lambda_0|\xi|^2}e^{-aQ_\xi}\).
		On the disk the identity
		\[
		1-\left|\frac{z-\xi}{1-\overline{\xi}z}\right|^2
		=\frac{(1-|\xi|^2)(1-|z|^2)}{|1-\overline{\xi}z|^2}
		\]
		gives \(|F|^pe^{-a\psi}=(1-|\xi|^2)^{-a/r}e^{-aQ_\xi}\).
		In each case, \(f/F\) has constant modulus on \(E_\tau\), so the
		open mapping and identity theorems give \(f=cF\) on \(X\).
		
		Each function of this form has weighted density a positive
		multiple of \(e^{-aQ_\xi}\). Its normalized rearrangement is
		\(v_{a,r}\) by the model area formulas, and its superlevel sets
		are disks centered at \(\xi\). By Proposition~\ref{prop:equality},
		this gives contractive equality. Product equality holds exactly
		when the two centers coincide, since the equal-area superlevel
		disks must agree up to null sets. Concentration equality holds
		exactly for the centered disk of the specified area, up to null
		sets. These choices exist for all admissible parameters.
	\end{proof}
	
	\subsection{Localization operators}
	\begin{corollary}
		\label{cor:operator}
		Let \(a>r\) and let \(P_a\) be the orthogonal projection onto
		the closed subspace \(A_a^2(\psi)\subset L^2(X,e^{-a\psi}d\nu_\psi)\).
		For each measurable \(E\subset X\) of finite positive Hessian area,
		define \(T_E\) on \(A_a^2(\psi)\) by \(T_Ef=P_a(\mathbf1_Ef)\).
		Then \(T_E\) is positive and trace class, and
		\[
		\|T_E\|\le\Theta_{a,r}(\nu_\psi(E)),\qquad
		\operatorname{Tr}T_E\le\frac{a-r}\pi\nu_\psi(E).
		\]
		If \(A_a^2(\psi)\ne\{0\}\), then \(T_E\ne0\) and its norm
		equals its largest eigenvalue \(\lambda_1(T_E)\).
		If \eqref{eq:concentration} is sharp for \(p=2\), the fixed
		weight parameter \(a\), and an area \(S>0\), then
		\[
		\sup_{\nu_\psi(E)=S}\lambda_1(T_E)=\Theta_{a,r}(S),
		\]
		and there are measurable sets \(E_j\subset X\) with
		\(\nu_\psi(E_j)=S\) for every \(j\) and
		\(\|T_{E_j}\|\to\Theta_{a,r}(S)\).
		
		For a measurable set \(E\) of Hessian area \(S\in(0,\infty)\),
		equality \(\|T_E\|=\Theta_{a,r}(S)\) holds if and only if
		\(K_\psi\equiv-\kappa\) and \(E\) agrees up to a
		\(\nu_\psi\)-null set with a geodesic disk in \(ds_\psi^2\).
		Consequently, if \(K_\psi\not\equiv-\kappa\) and the concentration
		bound is sharp at the fixed parameters \(p=2\), \(a\), and \(S\),
		the supremum over sets of area \(S\) is unattained.
	\end{corollary}
	\begin{proof}
		By Lemma~\ref{loc:estimate}, an \(A_a^2(\psi)\)-Cauchy sequence
		is uniformly Cauchy on every compact subset of \(X\).
		Its locally uniform limit is holomorphic and agrees almost
		everywhere with its weighted \(L^2\) limit. This proves closedness.
		Let \(R_E\colon A_a^2(\psi)\to L^2(E,e^{-a\psi}d\nu_\psi)\)
		be the restriction operator. Then \(T_E=R_E^*R_E\) is positive.
		The variational formula and \eqref{eq:concentration} give
		\(\|T_E\|\le\Theta_{a,r}(\nu_\psi(E))\).
		
		For the trace estimate, let \(p>0\), \(0\ne f\in A_a^p(\psi)\),
		and \(u=|f|^pe^{-a\psi}\). Lemma~\ref{lem:distribution} shows
		that \(h=u^*\) satisfies the hypotheses of
		Lemma~\ref{lem:cumulative} and that \(h(0)=\max_X u\).
		Applying the endpoint bound in \eqref{eq:cumulative} gives
		\begin{equation}
			\label{eq:pointwise}
			|f(z)|^p e^{-a\psi(z)}
			\le \frac{a-r}{\pi}\|f\|_{A_a^p(\psi)}^p
			\qquad (z\in X).
		\end{equation}
		The same bound holds for \(f=0\). For an orthonormal basis
		\((e_n)\) of \(A_a^2(\psi)\) and any finite set \(I\) of its
		indices, the Cauchy--Schwarz inequality and its equality case give
		\[
		\sum_{n\in I}|e_n(z)|^2e^{-a\psi(z)}
		=
		\sup_{\substack{f\in\operatorname{span}\{e_n:n\in I\}\\
				\|f\|_{A_a^2(\psi)}\le1}}
		|f(z)|^2e^{-a\psi(z)}
		\le \frac{a-r}{\pi},
		\]
		where the last inequality is \eqref{eq:pointwise} with \(p=2\).
		By monotone convergence,
		\[
		\sum_n\|R_Ee_n\|^2
		=\int_E\sum_n|e_n(z)|^2e^{-a\psi(z)}\,d\nu_\psi(z)
		\le\frac{a-r}\pi\nu_\psi(E).
		\]
		Thus \(R_E\) is Hilbert--Schmidt and \(T_E=R_E^*R_E\) is
		trace class, with \(\operatorname{Tr}T_E=\sum_n\|R_Ee_n\|^2\).
		
		If \(A_a^2(\psi)\ne\{0\}\), then \(T_E\ne0\) because
		\(\nu_\psi(E)>0\) and every nonzero holomorphic function has
		a null zero set. Positivity and compactness give a unit
		eigenvector for \(\|T_E\|=\lambda_1(T_E)\).
		If \(\|T_E\|=\Theta_{a,r}(S)\), that eigenvector attains the
		concentration bound. Theorem~\ref{thm:attainment} gives
		\(K_\psi\equiv-\kappa\) and the disk condition on \(E\).
		Conversely, under these two conditions a centered extremizer
		at \(p=2\) realizes the model bound in the variational formula.
		If \(A_a^2(\psi)=\{0\}\), then
		\(\|T_E\|=0<\Theta_{a,r}(S)\).
		
		For a fixed \(a\) and \(S>0\), the variational formula gives
		\[
		\sup_{\nu_\psi(E)=S}\|T_E\|
		=
		\sup_{\substack{\nu_\psi(E)=S,\ f\in A_a^2(\psi)\\
				\|f\|_{A_a^2(\psi)}=1}}
		\int_E |f|^2e^{-a\psi}\,d\nu_\psi
		\]
		when \(A_a^2(\psi)\ne\{0\}\). Sharpness at \(p=2\), \(a\),
		and \(S\) implies this nontriviality and makes the right-hand
		side equal to \(\Theta_{a,r}(S)\). For each \(j\), choose
		\(E_j\) of area \(S\) with
		\(\|T_{E_j}\|>\Theta_{a,r}(S)-1/j\).
		If \(K_\psi\not\equiv-\kappa\), the equality
		criterion above excludes attainment of this supremum.
	\end{proof}

	\section{Green conditions and controlled minorants}
	\label{sec:controlled-minorants}
	
	We construct the largest subharmonic minorant on a disk and
	then on \(X\). The bound on its Laplacian gives the Hessian
	control used in
	Lemma~\ref{pot:controlled} and Proposition~\ref{uho:sufficiency}.
	These estimates provide a common tool for the hyperbolic and
	Gaussian sharpness constructions. For background on minorants and
	harmonic or Jensen measures, see \cite{Khab07,HansenNetuka,GPP}.
	
	Write \(\omega_\Omega^0\) for harmonic measure on \(\partial\Omega\)
	with pole \(0\). With \(-\Delta G_\Omega=\delta_0^{\mathrm{Dirac}}\),
	Green's formula for \(u\) of class \(C^2\) on a neighborhood of
	\(\overline\Omega\) is
	\begin{equation}
		\label{eq:green-formula}
		\int_{\partial\Omega}u\,d\omega_\Omega^0-u(0)
		=\int_\Omega G_\Omega(0,z)\Delta u(z)\,dA(z).
	\end{equation}
	The test domains are connected Dirichlet regular domains
	\(\Omega\Subset X\) containing \(0\); they may have holes.
	It suffices to check \eqref{eq:Gk} on smooth test domains:
	for a smooth connected exhaustion \(\Omega_n\Subset\Omega\)
	containing \(0\), the Green functions extended by zero increase
	to \(G_\Omega\). Monotone convergence then gives
	\(W_{\Omega_n}\uparrow W_\Omega\) and
	\(B_{\kappa,\Omega_n}\uparrow B_{\kappa,\Omega}\).
	
	\begin{lemma}
		\label{flg:bounded-obstacle}
		Let $D_R=D(0,R)$ with $0<R<\infty$, let $M\in C^2(\overline{D_R})$,
		and let \(F\in C(\overline{D_R})\) be nonnegative with \(\Delta M\le F\).
		There is a largest subharmonic function $v_R\le M$ on $D_R$.
		It belongs to \(C^1(\overline{D_R})\) and to \(W^{2,p}(D_R)\)
		for every \(1<p<\infty\). It equals \(M\) on the boundary, is
		harmonic on \(\{v_R<M\}\), and satisfies
		\begin{equation}
			\label{flg:obstacle-laplacian}
			\Delta v_R=\mathbf1_{\{v_R=M\}}\Delta M,\qquad
			0\le\Delta v_R\le F\quad\text{almost everywhere on }D_R.
		\end{equation}
	\end{lemma}
	
	\begin{proof}
		For $t>0$ minimize
		\[
		J_t(v)=\frac12\int_{D_R}|\nabla v|^2\,dA
		+\frac1{2t}\int_{D_R}(v-M)_+^2\,dA
		\]
		over $M+H_0^1(D_R)$. Strict convexity and coercivity give a unique
		minimizer $v_t$, and its weak equation is
		\begin{equation}
			\label{flg:penalty-equation}
			\Delta v_t=t^{-1}(v_t-M)_+,\qquad v_t|_{\partial D_R}=M.
		\end{equation}
		Put \(w_t=v_t-M\) and \(C=\|(\Delta M)_+\|_{L^\infty(D_R)}\).
		The function \(w_t\) satisfies
		\[
		-\Delta w_t+t^{-1}(w_t)_+=\Delta M,\qquad
		w_t|_{\partial D_R}=0.
		\]
		The constant \(tC\) is a supersolution with nonnegative boundary
		value. Test the difference of the weak equation and the
		supersolution inequality with \(\eta=(w_t-tC)_+\in H_0^1(D_R)\).
		Since \(x\mapsto x_+\) is nondecreasing, the penalty term in
		the resulting inequality is nonnegative. Thus
		\(\int_{D_R}|\nabla\eta|^2\,dA=0\) and \(w_t\le tC\). Hence
		\begin{equation}
			\label{flg:penalty-bound}
			0\le\Delta v_t=t^{-1}(w_t)_+\le C.
		\end{equation}
		The Laplacian \(\Delta w_t=\Delta v_t-\Delta M\) is uniformly
		bounded in \(L^\infty(D_R)\), and \(w_t\) has zero trace.
		The Dirichlet estimates therefore bound \(w_t\), and hence
		\(v_t\), in \(W^{2,p}(D_R)\) for each \(1<p<\infty\).
		Using \(p>2\) and compact embedding, take \(t_n\downarrow0\)
		so that \(v_{t_n}\) converges in \(C^1(\overline{D_R})\) to a
		function \(v_R\). For each \(p\), weak \(W^{2,p}\) compactness
		gives \(v_R\in W^{2,p}(D_R)\). The boundary values pass to the
		limit, \(w_{t_n}\le t_n C\) gives \(v_R\le M\), and
		\(\Delta v_{t_n}\ge0\) gives \(\Delta v_R\ge0\) in distributions.
		
		To prove maximality, let $u\le M$ be subharmonic on $D_R$.
		By \eqref{flg:penalty-equation}, \(v_t\) is harmonic on
		\(\{v_t<M\}\), so \(u-v_t\) is subharmonic there.
		At every boundary point of this open set, including those on
		\(\partial D_R\), we have \(v_t=M\). Since \(u\le M\), the upper
		boundary limits of \(u-v_t\) are nonpositive.
		The maximum principle gives \(u\le v_t\) on \(\{v_t<M\}\),
		and \(u\le M\le v_t\) on its complement in \(D_R\).
		Letting \(t=t_n\to0\) shows that \(v_R\) is the largest
		subharmonic minorant of \(M\).
		On each closed disk in \(\{v_R<M\}\), uniform convergence
		ensures \(v_{t_n}<M\) for all sufficiently large \(n\).
		By \eqref{flg:penalty-equation}, \(v_{t_n}\) is harmonic on the
		interior of that disk. Hence \(v_R\) is harmonic on \(\{v_R<M\}\).
		The nonnegative \(C^1\) function \(g=M-v_R\) has \(\nabla g=0\)
		on \(\{v_R=M\}\subset D_R\). Each \(\partial_i g\in W^{1,p}\)
		has weak gradient zero almost everywhere on its zero set.
		Indeed it is absolutely continuous on almost every coordinate
		line, and an absolutely continuous function has derivative zero
		almost everywhere on its zero set.
		Hence \(D^2g=0\) almost everywhere on \(\{v_R=M\}\).
		Consequently
		\[
		\Delta v_R=\mathbf1_{\{v_R=M\}}\Delta M\quad\text{a.e.},
		\qquad 0\le\Delta v_R\le(\Delta M)_+\le F.
		\]
	\end{proof}
	
	\begin{lemma}
		\label{flg:global-obstacle}
		Let \(M\in C^2(X)\) and let \(F\in C(X)\) be nonnegative with
		\(\Delta M\le F\). Let \(\mathcal T\) be the collection of smooth
		connected domains \(\Omega\Subset X\) containing \(0\), possibly
		with holes. Suppose
		\begin{equation}
			\label{flg:mean-bound}
			L:=\inf_{\Omega\in\mathcal T}\int_{\partial\Omega}M\,d\omega_\Omega^0
			>-\infty .
		\end{equation}
		Then there is a largest global subharmonic minorant \(v\le M\).
		It belongs to \(C^1(X)\) and to \(W^{2,p}_{\rm loc}(X)\) for every
		\(1<p<\infty\), is harmonic on \(\{v<M\}\), and satisfies
		\begin{equation}
			\label{flg:global-laplacian}
			\Delta v=\mathbf1_{\{v=M\}}\Delta M,\qquad
			0\le\Delta v\le F\quad\text{almost everywhere on }X.
		\end{equation}
		In addition,
		\begin{equation}
			\label{flg:envelope-value}
			v(0)=\inf_{\substack{0\in\Omega\Subset X\\
					\Omega\text{ connected and Dirichlet regular}}}
			\int_{\partial\Omega}M\,d\omega_\Omega^0=L .
		\end{equation}
	\end{lemma}
	
	\begin{proof}
		For \(0<R<R_X\), let \(v_R\) be the minorant on \(D_R=D(0,R)\)
		given by Lemma~\ref{flg:bounded-obstacle}. The boundary averages on
		small concentric disks tend to \(M(0)\), so \(L\le M(0)\). We claim
		\begin{equation}
			\label{flg:center-bound}
			v_R(0)\ge L\qquad(0<R<R_X).
		\end{equation}
		If \(v_R(0)=M(0)\), the claim follows from \(L\le M(0)\).
		If \(v_R(0)<M(0)\), let \(U\) be the component of \(\{v_R<M\}\)
		containing \(0\). The function \(v_R\) is harmonic on \(U\).
		Since \(M-v_R=0\) on \(\partial U\), including its intersection
		with \(\partial D_R\), the extension of \(g=(M-v_R)|_U\)
		by zero is continuous with compact support in \(\mathbb C\).
		For \(0<\epsilon<g(0)\), take a smooth \(g_\epsilon\) with
		\(\|g_\epsilon-g\|_\infty<\epsilon/4\). By Sard's theorem,
		choose a regular value \(\tau_\epsilon\in(\epsilon/2,3\epsilon/4)\)
		of \(g_\epsilon\). Let \(U_\epsilon\) be the component of
		\(\{g_\epsilon>\tau_\epsilon\}\) containing \(0\). Its closure
		is contained in \(\{g\ge\epsilon/4\}\Subset U\), and on its
		boundary \(g\le\epsilon\). The boundary is smooth, so
		\(U_\epsilon\in\mathcal T\). Since \(v_R\) is harmonic on \(U\)
		and \(v_R\ge M-\epsilon\) on \(\partial U_\epsilon\),
		\[
		v_R(0)=\int_{\partial U_\epsilon}v_R\,d\omega_{U_\epsilon}^0
		\ge \int_{\partial U_\epsilon}M\,d\omega_{U_\epsilon}^0-\epsilon
		\ge L-\epsilon.
		\]
		Letting \(\epsilon\downarrow0\) proves \eqref{flg:center-bound}.
		
		If $R_2>R_1$, restriction of $v_{R_2}$ is a subharmonic
		minorant on $D_{R_1}$, so maximality gives
		$v_{R_2}\le v_{R_1}$ there. Thus $v_R$ decreases as $R\uparrow R_X$.
		We next prove uniform upper and lower bounds on compact subsets
		of \(X\). On a fixed disk \(D_s\Subset X\), solve
		\[
		\Delta p_R=\Delta v_R,\qquad p_R|_{\partial D_s}=0
		\quad(R>s).
		\]
		Comparison with a quadratic function gives
		\[
		-\frac{\|F\|_{L^\infty(D_s)}}4(s^2-|z|^2)\le p_R(z)\le0.
		\]
		The harmonic functions \(h_R=v_R-p_R\) satisfy
		\(h_R\le \sup_{\overline{D_s}}M+s^2\|F\|_{L^\infty(D_s)}/4\)
		and \(h_R(0)\ge L\). Take \(A_s\) strictly above this upper
		bound and apply Harnack's inequality to \(A_s-h_R\).
		For each \(s'<s\),
		\[
		h_R(z)\ge A_s-C_{s',s}(A_s-L)\qquad (|z|\le s'),
		\]
		with \(C_{s',s}\) independent of \(R\). Together with the
		lower bound on \(p_R\) and \(v_R\le M\), this bounds \(v_R\)
		uniformly on compact subsets of \(X\).
		
		The local bounds on \(v_R\) and \(0\le\Delta v_R\le F\) give
		uniform interior \(W^{2,p}\) estimates for each \(1<p<\infty\).
		For \(p>2\), compact embedding gives \(C^1_{\rm loc}\)
		subsequential limits, all equal to the pointwise decreasing
		limit \(v\). Thus \(v_R\to v\) in \(C^1_{\rm loc}\) as
		\(R\uparrow R_X\). Weak compactness gives
		\(v\in W^{2,p}_{\rm loc}(X)\) for every \(1<p<\infty\).
		For every nonnegative \(\eta\in C_c^\infty(X)\) and all
		\(R\) with \(\operatorname{supp}\eta\subset D_R\),
		\[
		0\le\int_{D_R}v_R\Delta\eta\,dA
		\le\int_X F\eta\,dA .
		\]
		Passing to the limit proves the almost-everywhere Laplacian bound
		and subharmonicity of \(v\). Also \(v\le M\) and \(v(0)\ge L\).
		
		On each closed disk contained in \(\{v<M\}\), local uniform
		convergence gives \(v_R<M\) for all sufficiently large \(R\).
		Hence \(v\) is harmonic on \(\{v<M\}\). On the contact set,
		the weak derivative locality argument from the disk case gives
		\(D^2(M-v)=0\) almost everywhere, proving the identity
		in \eqref{flg:global-laplacian}. Any global subharmonic minorant
		\(u\le M\) has \(u|_{D_R}\le v_R\), so \(u\le v\) and \(v\) is maximal.
		
		For every test domain \(\Omega\),
		the harmonic extension of \(v|_{\partial\Omega}\) majorizes \(v\)
		on \(\Omega\). Thus
		\(v(0)\le\int_{\partial\Omega}M\,d\omega_\Omega^0\).
		Taking the infimum over all such \(\Omega\) gives a value at
		least \(v(0)\) and at most \(L\), since the class includes
		\(\mathcal T\). By \eqref{flg:center-bound}, \(v(0)\ge L\).
		Hence both infima equal \(v(0)\), proving \eqref{flg:envelope-value}.
	\end{proof}

	\begin{lemma}
		\label{pot:controlled}
		Under the standing assumptions, $(G_\kappa)$ is equivalent to the
		following statement. For every \(\gamma>0\) there is a real-valued
		subharmonic function \(v_\gamma\) that belongs to \(W^{2,p}_{\rm loc}(X)\)
		for every \(1<p<\infty\) and satisfies
		\begin{equation}
			\label{pot:minorant}
			v_\gamma\le(\gamma+\kappa/2)\psi-\log\lambda_\psi
			\quad\text{on }X,\qquad
			0\le(v_\gamma)_{z\bar z}\le\gamma\lambda_\psi
			\quad\text{a.e.}
		\end{equation}
	\end{lemma}
	\begin{proof}
		Put $D_\kappa=-K_\psi-\kappa\ge0$ and
		$M_\gamma=(\gamma+\kappa/2)\psi-\log\lambda_\psi$.
		Then $M_\gamma\in C^2$ and
		\[
		\Delta M_\gamma=4\gamma\lambda_\psi-2D_\kappa\lambda_\psi
		\le4\gamma\lambda_\psi.
		\]
		Green's formula gives
		\[
		\int_{\partial\Omega}M_\gamma\,d\omega_\Omega^0-M_\gamma(0)
		=4\gamma W_\Omega-2B_{\kappa,\Omega}.
		\]
		Condition \eqref{eq:Gk} with \(\varepsilon=2\gamma\) gives the
		lower bound \(M_\gamma(0)-2C_{2\gamma}\) for the boundary
		mean of \(M_\gamma\), uniformly over the test domains.
		Lemma~\ref{flg:global-obstacle}, applied with \(F=4\gamma\lambda_\psi\),
		gives the largest subharmonic minorant \(v_\gamma\) of \(M_\gamma\)
		and the Laplacian bound in \eqref{pot:minorant}. For this choice
		of \(v_\gamma\), Green's formula and
		\eqref{flg:envelope-value} give the exact identity
		\[
		M_\gamma(0)-v_\gamma(0)
		=\sup_{\Omega}\bigl(2B_{\kappa,\Omega}-4\gamma W_\Omega\bigr),
		\]
		where the supremum is over the test domains in \eqref{eq:Gk}.
		Conversely, the submean inequality for \(v_\gamma\) and the
		bound \(v_\gamma\le M_\gamma\) give
		\[
		4\gamma W_\Omega-2B_{\kappa,\Omega}
		\ge v_\gamma(0)-M_\gamma(0).
		\]
		Thus \eqref{eq:Gk} holds with \(\varepsilon=2\gamma\) and
		\(C_{2\gamma}=(M_\gamma(0)-v_\gamma(0))/2\).
	\end{proof}
	
	\section{Hyperbolic sharpness on the disk}
	\label{sec:hyperbolic}
	
	\subsection{Green conditions and harmonic minorants}
	
	Throughout this section, assume \(\kappa>0\), so
	\(X=\mathbb D\). Put \(c=1/r\) and
	\[
	\delta_z=1-|z|^2,\qquad q_\psi=\frac{\lambda_\psi}{\lambda_\kappa},
	\qquad D_\kappa=-K_\psi-\kappa.
	\]
	For \(\xi\in\mathbb D\), let
	\(T_\xi(w)=(\xi+w)/(1+\overline\xi w)\). Write \(d_0\) for the
	distance induced by the metric \(\delta_z^{-2}|dz|^2\), and put
	\(W_\Omega^{\psi_\kappa}=\int_\Omega G_\Omega\lambda_\kappa\,dA\).
	With \(L_\rho=\sup_{\mathbb D}|\nabla\rho_\psi|\) and
	\(C_\partial=\sup_{\mathbb D}\rho_\psi(z)/(1-|z|)\), the
	Ahlfors--Schwarz lemma~\cite{Ahlfors} and \eqref{eq:L} give
	\begin{equation}
		\label{uho:q-bounds}
		0<m:=\frac{1}{cC_\partial^2}\le q_\psi\le1,\qquad
		\delta_z|\nabla\log q_\psi(z)|\le 4+2\sqrt c\,L_\rho.
	\end{equation}
	Indeed, \(q_\psi=\delta_z^2/(c\rho_\psi^2)\) and
	\(\delta_z/\sqrt c\le\rho_\psi(z)\le C_\partial(1-|z|)\).
	Differentiating \(\log q_\psi\) gives the gradient bound.
	Since \(q_\psi\le1\), the same bound holds for
	\(\delta_z|\nabla q_\psi(z)|\). Integrating along paths shows
	that \(q_\psi\) is Lipschitz with respect to \(d_0\).
	
	\begin{lemma}
		\label{uho:green-comparison}
		The curvature condition \eqref{eq:Gk} is equivalent to
		\begin{equation}
			\label{uho:density-CG}
			\forall\eta>0\ \exists C_\eta'<\infty:\qquad
			W_\Omega^{\psi_\kappa}-W_\Omega\le\eta W_\Omega^{\psi_\kappa}+C_\eta'
			\quad\text{for every test domain }\Omega.
		\end{equation}
		It is also equivalent to
		\begin{equation}
			\label{uho:asymptotic-density}
			\lim_{T\to\infty}\ \sup_{\substack{\Omega\text{ a test domain}\\W_\Omega\ge T}}
			\frac{B_{\kappa,\Omega}}{W_\Omega}=0.
		\end{equation}
	\end{lemma}
	
	\begin{proof}
		The curvature identity is
		\[
		\Delta\log q_\psi=2D_\kappa\lambda_\psi
		-2\kappa(\lambda_\kappa-\lambda_\psi).
		\]
		Integrating against \(G_\Omega\) and using \eqref{eq:green-formula}
		gives
		\begin{equation}
			\label{uho:curvature-density-identity}
			B_{\kappa,\Omega}=\kappa (W_\Omega^{\psi_\kappa}-W_\Omega)+
			\frac12\left(\int_{\partial\Omega}\log q_\psi\,d\omega_\Omega^0
			-\log q_\psi(0)\right).
		\end{equation}
		The harmonic-measure term, including the factor \(1/2\), has
		absolute value at most \(|\log m|/2\).
		If \eqref{eq:Gk} holds, \eqref{uho:curvature-density-identity} and
		\(W_\Omega\le W_\Omega^{\psi_\kappa}\) give \eqref{uho:density-CG}.
		Conversely, \eqref{uho:density-CG} and
		\(mW_\Omega^{\psi_\kappa}\le W_\Omega\) give \eqref{eq:Gk}, since
		\(\eta>0\) can be arbitrarily small. Moreover,
		\[
		0\le B_{\kappa,\Omega}\le\frac{\kappa(1-m)}m W_\Omega
		+\frac12|\log m|.
		\]
		Thus \(B_{\kappa,\Omega}\) is uniformly bounded over test domains
		with \(W_\Omega\) bounded. The families with \(W_\Omega\ge T\)
		are nonempty for every \(T>0\). Indeed, on concentric disks
		\(W_{D(0,R)}\ge m\psi_\kappa(R)/4\to\infty\) as \(R\uparrow1\),
		by \eqref{eq:green-formula}.
		Dividing \eqref{eq:Gk} by \(W_\Omega\) gives
		\eqref{uho:asymptotic-density}. Conversely, the limit gives
		\(B_{\kappa,\Omega}\le\varepsilon W_\Omega\) when \(W_\Omega\) is
		sufficiently large, and the preceding uniform estimate gives an
		additive constant for the other test domains.
	\end{proof}
	
	\begin{lemma}
		\label{uho:envelope}
		Let \(u\not\equiv-\infty\) be subharmonic on \(\mathbb D\).
		Suppose that \(\beta>0\), \(d>1\), and
		\[
		\int_{\mathbb D}e^{\beta u}\delta_z^{d-2}\,dA<\infty.
		\]
		Then there exists a nonnegative harmonic function \(h\) on
		\(\mathbb D\) such that
		\[
		u\le\frac{d-1}{\beta}\log\frac1{\delta_z}+h.
		\]
	\end{lemma}
	
	\begin{proof}
		Set \(d\mu(w)=e^{\beta u(w)}\delta_w^{d-2}\,dA(w)\) and define
		\[
		P(z,w)=\operatorname{Re}\frac{1+\overline w z}{1-\overline w z}
		=\frac{1-|w|^2|z|^2}{|1-\overline w z|^2},\qquad
		H(z)=\int_{\mathbb D} P(z,w)\,d\mu(w).
		\]
		The kernel is positive and harmonic in \(z\), and is uniformly
		bounded for \(z\) in compact subsets of \(\mathbb D\), independently
		of \(w\). Since \(\mu\) is finite and nonzero, \(H\) is positive
		and harmonic. For \(w\in D(z,\delta_z/8)\Subset\mathbb D\) we
		have \(\delta_w\asymp\delta_z\) and
		\(|1-\overline w z|\le\delta_z+|z|\,|w-z|\le(9/8)\delta_z\).
		Since \(1-|w|^2|z|^2\ge\delta_z\), this gives
		\(P(z,w)\gtrsim\delta_z^{-1}\). The submean inequality for
		\(e^{\beta u}\) on this disk therefore yields
		\[
		H(z)\gtrsim\delta_z^{d-3}\int_{D(z,\delta_z/8)}
		e^{\beta u(w)}\,dA(w)
		\gtrsim\delta_z^{d-1}e^{\beta u(z)}.
		\]
		Taking logarithms and using \(\log(CH)\le CH\) gives the assertion
		with \(h=CH/\beta\) for a suitably chosen constant \(C>0\).
	\end{proof}
	
	\begin{proposition}
		\label{uho:near-critical-green}
		If \(0\ne F\in A_b^P(\psi)\) with \(b>r\) and \(P>0\), then
		there is a finite constant \(C_{F,b,P}\) such that
		\[
		W_\Omega^{\psi_\kappa}-W_\Omega
		\le (1-r/b)W_\Omega^{\psi_\kappa}+C_{F,b,P}
		\]
		for every test domain. In particular, if
		\(A_{b_j}^{P_j}(\psi)\ne\{0\}\) for \(b_j>r\) with
		\(b_j\downarrow r\) and \(P_j>0\), then \eqref{eq:Gk} holds.
	\end{proposition}
	
	\begin{proof}
		By dividing out a zero at the origin if necessary, we may
		assume \(F(0)\ne0\). The quotient remains in \(A_b^P(\psi)\):
		it is holomorphic at the origin and the dividing factor is
		bounded outside a neighborhood of \(0\).
		
		Put \(s=r/b\), \(\tau=P/b\), and
		\(u=\psi_\kappa-\psi+\tau\log|F|\). This function is
		subharmonic since \(\lambda_\psi\le\lambda_\kappa\).
		With \(c=1/r\) and \(\lambda_\psi\ge mc\delta_z^{-2}\),
		\[
		\int_{\mathbb D}e^{bu}\delta_z^{bc-2}\,dA
		=\int_{\mathbb D}|F|^Pe^{-b\psi}\delta_z^{-2}\,dA<\infty.
		\]
		Lemma~\ref{uho:envelope} with \(\beta=b\) and \(d=bc>1\)
		gives a harmonic \(h\) such that
		\(u\le(c-b^{-1})\log(1/\delta_z)+h\). Since
		\(\psi_\kappa=c\log(1/\delta_z)\), we obtain the
		subharmonic minorant
		\[
		v:=\tau\log|F|-h\le M:=\psi-s\psi_\kappa.
		\]
		For each test domain \(\Omega\), the harmonic extension
		of \(M|_{\partial\Omega}\) majorizes \(v\) on \(\Omega\)
		by the maximum principle. Evaluating at \(0\) and using
		\eqref{eq:green-formula} gives
		\[
		v(0)\le \int_{\partial\Omega}M\,d\omega_\Omega^0
		= M(0)+4\bigl(W_\Omega-sW_\Omega^{\psi_\kappa}\bigr).
		\]
		Rearranging proves the estimate with
		\(C_{F,b,P}=(M(0)-v(0))/4\).
		For \(b_j\downarrow r\), the coefficients \(1-r/b_j\)
		tend to zero, so \eqref{uho:density-CG} holds. By
		Lemma~\ref{uho:green-comparison} this is equivalent to
		\eqref{eq:Gk}.
	\end{proof}
	
	\begin{lemma}
		\label{uho:small-hessian}
		There are universal constants $C_0,C_1>0$ with the following
		property. Let \(\varepsilon>0\), and let \(v\) be real-valued
		and belong to \(W^{2,p}_{\rm loc}(\mathbb D)\) for every
		\(1<p<\infty\). Suppose that
		\[
		0\le\partial_z\partial_{\bar z}v
		\le\varepsilon\lambda_\kappa
		\quad\text{almost everywhere}.
		\]
		We use the \(C^1_{\mathrm{loc}}\) representative of \(v\).
		Then there exists a real harmonic function \(h\) on \(\mathbb D\)
		such that
		\begin{equation}
			\label{uho:small-hessian-bound}
			v(z)\ge h(z)-C_0\varepsilon\psi_\kappa(z)-C_1\varepsilon c
			\qquad(z\in\mathbb D).
		\end{equation}
		The constants do not depend on $v$, $\varepsilon$, or $c$.
	\end{lemma}
	
	\begin{proof}
		Put $R=\partial_z\partial_{\bar z}v$ and set
		\[
		b(z)=\frac1\pi\int_{\mathbb D}
		\frac{R(\zeta)(1-|\zeta|^2)^2}
		{(z-\zeta)(1-\overline\zeta z)^2}\,dA(\zeta).
		\]
		The integral converges absolutely for each \(z\in\mathbb D\) and
		satisfies the pointwise bound
		\[
		|b(z)|\le C\varepsilon c\,(1-|z|^2)^{-1}.
		\]
		The function \(b\) satisfies \(\partial_{\bar z}b=R\) in
		distributions. To obtain the size bound, use
		\(|R(\zeta)|(1-|\zeta|^2)^2\le\varepsilon c\) and change variables
		by \(\zeta=T_z(w)\). This gives
		\[
		\int_{\mathbb D}
		\frac{dA(\zeta)}{|z-\zeta|\,|1-\overline\zeta z|^2}
		=\frac1{1-|z|^2}\int_{\mathbb D}
		\frac{dA(w)}{|w|\,|1+\overline zw|}
		\le\frac C{1-|z|^2}.
		\]
		For \(|w|\le1/2\), the factor \(|1+\overline zw|\) is bounded
		below by \(1/2\). The same bound holds on the whole disk when
		\(|z|\le1/2\). On the remaining region the integrand is
		bounded by \(C|w+1/\overline z|^{-1}\), whose integral is bounded
		uniformly in the center of the singularity.
		For the distributional derivative, Fubini's theorem applies on
		compact \(z\)-sets because \(R(\zeta)(1-|\zeta|^2)^2\) is bounded,
		\(|1-\overline\zeta z|\) is bounded below there, and
		\(|z-\zeta|^{-1}\) is locally integrable.
		The distributional identity
		\(\partial_{\bar z}(1/(\pi(z-\zeta)))=\delta_\zeta^{\rm Dirac}\),
		where \(\delta_\zeta^{\rm Dirac}\) is the unit point mass at \(\zeta\), gives
		\(\partial_{\bar z}b=R\), since the remaining
		holomorphic multiplier has value one at \(z=\zeta\).
		
		Since \(\partial_{\bar z}(\partial_zv-b)=0\), the distribution
		\(\partial_zv-b\) is represented by a holomorphic function.
		Let \(A\) be its holomorphic primitive on \(\mathbb D\) and put
		\(w=v-2\operatorname{Re}A\). By Sobolev embedding with \(p>2\),
		\(w\) has a \(C^1_{\rm loc}\) representative. Since \(w\) is real,
		\(|\nabla w|=2|b|\) almost everywhere. The bound for \(|b|\)
		thus gives \(|\nabla w(z)|\le 2C\varepsilon c/\delta_z\) everywhere
		by continuity. Integrating along the segment from \(0\) to \(z\)
		gives
		\[
		|w(z)-w(0)|\le C\varepsilon c\,d_0(0,z).
		\]
		For \(t=|z|\),
		\[
		d_0(0,z)=\frac12\log\frac1{1-t^2}+\log(1+t)
		\le\frac{\psi_\kappa(z)}{2c}+\log2.
		\]
		Taking \(h=2\operatorname{Re}A+w(0)\) gives
		\eqref{uho:small-hessian-bound} with universal constants.
	\end{proof}
	
	\begin{proposition}
		\label{uho:sufficiency}
		For \(\kappa>0\), condition \eqref{eq:Gk} is equivalent to the
		following property. For every \(0<\eta<1\) there exists a real
		harmonic function \(h_\eta\) on \(\mathbb D\) such that
		\begin{equation}
			\label{uho:H}
			\psi\ge(1-\eta)\psi_\kappa+h_\eta
			\qquad\text{on }\mathbb D.
		\end{equation}
	\end{proposition}
	
	\begin{proof}
		Assume \eqref{eq:Gk}. By Lemma~\ref{uho:green-comparison},
		\eqref{uho:density-CG} holds with \(\eta=\varepsilon\) for every
		\(\varepsilon>0\).
		
		Fix such an \(\varepsilon\) and set
		\[
		M_\varepsilon=\psi-(1-\varepsilon)\psi_\kappa.
		\]
		The bound \(\lambda_\psi\le\lambda_\kappa\) gives
		\begin{equation}
			\label{uho:obstacle-upper}
			\Delta M_\varepsilon
			=4\bigl(\lambda_\psi-(1-\varepsilon)\lambda_\kappa\bigr)
			\le4\varepsilon\lambda_\kappa.
		\end{equation}
		The Green formula and \eqref{uho:density-CG} give
		\begin{align*}
			\int_{\partial\Omega}M_\varepsilon\,d\omega_\Omega^0
			&=M_\varepsilon(0)+4(\varepsilon W_\Omega^{\psi_\kappa}-(W_\Omega^{\psi_\kappa}-W_\Omega))\\
			&\ge M_\varepsilon(0)-4C_\varepsilon'.
		\end{align*}
		The harmonic means of \(M_\varepsilon\) therefore have the common
		lower bound \(M_\varepsilon(0)-4C_\varepsilon'\).
		Apply Lemma~\ref{flg:global-obstacle} with
		\(F=4\varepsilon\lambda_\kappa\). It gives a global subharmonic
		minorant \(v_\varepsilon\in W^{2,p}_{\rm loc}(\mathbb D)\) for every
		\(1<p<\infty\), with
		\begin{equation}
			\label{uho:key-envelope}
			v_\varepsilon\le\psi-(1-\varepsilon)\psi_\kappa
			\quad\text{on }\mathbb D,
			\qquad
			0\le\partial_z\partial_{\bar z}v_\varepsilon
			\le\varepsilon\lambda_\kappa
			\quad\text{a.e.}
		\end{equation}
		The Hessian bound in \eqref{uho:key-envelope} lets us apply
		Lemma~\ref{uho:small-hessian} to \(v_\varepsilon\).
		
		The resulting real harmonic function \(h\) satisfies
		\[
		v_\varepsilon\ge h
		-C_0\varepsilon\psi_\kappa-C_1\varepsilon c.
		\]
		Combining this with \eqref{uho:key-envelope},
		\[
		\psi\ge\bigl(1-(1+C_0)\varepsilon\bigr)\psi_\kappa
		+h-C_1\varepsilon c.
		\]
		For a given \(0<\eta<1\), take \(\varepsilon=\eta/(1+C_0)\)
		and set \(h_\eta=h-C_1\varepsilon c\). The preceding inequality
		is then \eqref{uho:H}.
		
		Conversely, suppose \eqref{uho:H} holds and put
		\(M_\eta=\psi-(1-\eta)\psi_\kappa\). Since \(M_\eta\ge h_\eta\),
		\[
		h_\eta(0)\le\int_{\partial\Omega}M_\eta\,d\omega_\Omega^0
		=M_\eta(0)+4\bigl(W_\Omega-(1-\eta)W_\Omega^{\psi_\kappa}\bigr).
		\]
		Rearranging gives
		\(W_\Omega^{\psi_\kappa}-W_\Omega\le
		\eta W_\Omega^{\psi_\kappa}+(M_\eta(0)-h_\eta(0))/4\).
		Letting \(\eta\) be arbitrarily small gives \eqref{uho:density-CG}
		and hence \eqref{eq:Gk}.
	\end{proof}
	
	\subsection{Extremizing sequences and criteria for sharpness}
	
	\begin{lemma}
		\label{uho:penalized-minima}
		Assume that the harmonic minorants in \eqref{uho:H} exist for
		every \(0<\eta<1\). There are holomorphic functions \(H_j\) on
		\(\mathbb D\), points \(\xi_j\in\mathbb D\), and positive
		numbers \(\beta_j\downarrow0\) such that, with
		\[
		\eta_j=\psi-\psi_\kappa-2\operatorname{Re}H_j,\qquad
		\theta_j(w)=\eta_j(T_{\xi_j}(w))-\eta_j(\xi_j),
		\]
		one has
		\begin{equation}
			\label{uho:cone-bound}
			\theta_j(w)\ge-\beta_jd_0(0,w)\quad(w\in\mathbb D),
			\qquad\theta_j(0)=0,
		\end{equation}
		and
		\begin{equation}
			\label{uho:model-convergence}
			\theta_j\to0,\qquad q_\psi\circ T_{\xi_j}\to1
			\quad\text{locally uniformly on }\mathbb D.
		\end{equation}
		If $q_\psi\not\equiv1$, then $|\xi_j|\to1$.
	\end{lemma}
	
	\begin{proof}
		Choose \(\varepsilon_j\in(0,1)\) decreasing to zero. For each
		\(j\), choose \(H_j\) with \(2\operatorname{Re}H_j=h_{\varepsilon_j}\),
		where \(h_{\varepsilon_j}\) is given by \eqref{uho:H}. Thus
		\(\eta_j\ge-\varepsilon_j\psi_\kappa\).
		Set $\beta_j=4c\varepsilon_j$ and minimize the continuous function
		\[
		P_j(z)=\eta_j(z)+\beta_jd_0(0,z).
		\]
		Since $\psi_\kappa(z)\le2c\,d_0(0,z)$,
		\[
		P_j(z)\ge2c\varepsilon_jd_0(0,z)\longrightarrow+\infty
		\quad(|z|\to1)
		\]
		for each $j$. Consequently a global minimum is attained at
		some $\xi_j\in\mathbb D$. Minimality and the triangle inequality give
		\[
		\eta_j(z)-\eta_j(\xi_j)
		\ge-\beta_j\bigl(d_0(0,z)-d_0(0,\xi_j)\bigr)
		\ge-\beta_jd_0(z,\xi_j).
		\]
		Since \(T_{\xi_j}\) is an isometry for \(d_0\) and maps \(0\) to
		\(\xi_j\), substituting \(z=T_{\xi_j}(w)\) gives
		\eqref{uho:cone-bound}.
		
		Put
		\[
		\lambda_j=(\lambda_\psi\circ T_{\xi_j})|T_{\xi_j}'|^2
		=(q_\psi\circ T_{\xi_j})\lambda_\kappa.
		\]
		Here we use the invariance
		\((\lambda_\kappa\circ T_{\xi_j})|T_{\xi_j}'|^2=\lambda_\kappa\).
		Then \(\Delta\theta_j=4(\lambda_j-\lambda_\kappa)\le0\).
		For fixed \(0<R<1\), put \(d_R=\operatorname{arctanh}R\).
		By \eqref{uho:cone-bound}, \(\theta_j+\beta_jd_R\) is
		nonnegative and superharmonic on \(D(0,R)\), with value
		\(\beta_jd_R\) at zero. The disk mean inequality and
		\(|\theta_j|\le(\theta_j+\beta_jd_R)+\beta_jd_R\) give
		\begin{equation}
			\label{uho:local-L1}
			\int_{D(0,R)}|\theta_j|\,dA
			\le2\pi R^2\beta_jd_R\longrightarrow0.
		\end{equation}
		Since \(4(\lambda_\kappa-\lambda_j)=-\Delta\theta_j\),
		\eqref{uho:local-L1} gives convergence of
		\((\lambda_\kappa-\lambda_j)\,dA\) to zero in distributions.
		These measures are nonnegative, so testing with a nonnegative
		smooth function equal to one on a given compact set gives
		convergence of their masses on that set to zero.
		The functions \(q_\psi\circ T_{\xi_j}\) share a Lipschitz bound
		with respect to \(d_0\). On a slightly larger compact disk this
		gives a common Euclidean Lipschitz bound. If
		\(1-q_\psi\circ T_{\xi_j}\ge\epsilon>0\) at a point of the
		smaller disk for infinitely many \(j\), the deficit is at least
		\(\epsilon/2\) on Euclidean disks of a fixed positive radius
		in the larger disk. Since \(\lambda_\kappa\) is bounded below
		there, this contradicts the vanishing mass. Hence
		\(q_\psi\circ T_{\xi_j}\to1\) locally uniformly.
		In particular $\Delta\theta_j\to0$ locally uniformly.
		Together with \eqref{uho:local-L1}, the interior Poisson estimate
		\[
		\|\theta_j\|_{C^0(D(0,R))}
		\le C_{R,R'}\left(\|\theta_j\|_{L^1(D(0,R'))}
		+\|\Delta\theta_j\|_{L^\infty(D(0,R'))}\right)
		\quad(R<R'<1)
		\]
		proves the first convergence in \eqref{uho:model-convergence}.
		This estimate follows by solving the zero-boundary Poisson problem
		on $D(0,R')$ and applying the mean estimate to the harmonic remainder.
		
		If a subsequence of centers converged to an interior point $\xi$,
		the second limit in \eqref{uho:model-convergence} would give
		$q_\psi\circ T_\xi\equiv1$. This is possible only when $q_\psi\equiv1$.
	\end{proof}
	
	\begin{proposition}
		\label{uho:direct-optimality}
		Suppose the harmonic minorants in \eqref{uho:H} exist for
		every \(0<\eta<1\). Then the product, contractivity, and
		concentration bounds in Theorem~\ref{thm:upper} are sharp for
		every admissible choice of parameters. There is one sequence of
		centers \(\xi_j\) such that, for each fixed \(p>0\) and \(a>r\),
		there are zero-free functions \(f_{j;p,a}\in A_a^p(\psi)\)
		for all sufficiently large \(j\) with
		\begin{equation}
			\label{uho:endpoint}
			|f_{j;p,a}(\xi_j)|^pe^{-a\psi(\xi_j)}=1,\qquad
			\|f_{j;p,a}\|_{A_a^p(\psi)}^p\longrightarrow\frac\pi{a-r}.
		\end{equation}
		For any fixed finite collection of parameter pairs, the same
		tail of the sequence works for all pairs. For each prescribed
		area \(S>0\), the concentration sets can be chosen with
		\(\nu_\psi(E_j)=S\) for every \(j\).
	\end{proposition}
	
	\begin{proof}
		Use \(\xi_j,H_j,\eta_j,\theta_j,\beta_j\) from
		Lemma~\ref{uho:penalized-minima} and put
		\(\lambda_j=(q_\psi\circ T_{\xi_j})\lambda_\kappa\).
		For fixed \(p>0\) and \(a>r\),
		define the zero-free holomorphic function
		\begin{equation}
			\label{uho:coherent-functions}
			f_{j;p,a}(z)=
			\exp\left(\frac{2a}{p}H_j(z)+\frac a p\eta_j(\xi_j)\right)
			\frac{(1-|\xi_j|^2)^{ca/p}}
			{(1-\overline{\xi_j}z)^{2ca/p}}.
		\end{equation}
		Use the holomorphic logarithm of $1-\overline{\xi_j}z$ that
		vanishes at $z=0$. The identities
		\[
		1-|T_\xi(w)|^2=\frac{(1-|\xi|^2)(1-|w|^2)}{|1+\overline\xi w|^2},
		\qquad
		1-\overline\xi T_\xi(w)=\frac{1-|\xi|^2}{1+\overline\xi w}
		\]
		give exactly
		\begin{equation}
			\label{uho:raw-density}
			|f_{j;p,a}(T_{\xi_j}(w))|^pe^{-a\psi(T_{\xi_j}(w))}
			=(1-|w|^2)^{ca}e^{-a\theta_j(w)}.
		\end{equation}
		The density in the \(w\)-coordinate takes the value \(1\) at
		\(w=0\) and is independent of \(p\). The change of variables
		\(z=T_{\xi_j}(w)\) gives
		\[
		J_j(a)=\int_{\mathbb D}(1-|w|^2)^{ca}
		e^{-a\theta_j(w)}\lambda_j(w)\,dA(w)
		=\int_{\mathbb D}|f_{j;p,a}|^pe^{-a\psi}\,d\nu_\psi.
		\]
		
		To control the integral near \(\partial\mathbb D\), use
		\eqref{uho:cone-bound} and \(\lambda_j\le\lambda_\kappa\):
		\begin{equation}
			\label{uho:full-tail-bound}
			(1-|w|^2)^{ca}e^{-a\theta_j(w)}\lambda_j(w)
			\le c(1-|w|^2)^{ca-2}e^{a\beta_jd_0(0,w)}.
		\end{equation}
		Choose $\beta_*>0$ with $a\beta_*<2ca-2$.
		For all large $j$, $\beta_j\le\beta_*$, and the common majorant
		\[
		c(1-|w|^2)^{ca-2}e^{a\beta_*d_0(0,w)}
		\]
		is integrable. Indeed, the formula for \(d_0(0,w)\) gives
		\[
		(1-|w|^2)^{ca-2}e^{a\beta_*d_0(0,w)}
		\le 2^{a\beta_*}(1-|w|^2)^{ca-2-a\beta_*/2}.
		\]
		The exponent on the right is greater than \(-1\).
		The local limits \eqref{uho:model-convergence} and dominated
		convergence yield
		\begin{equation}
			\label{uho:moment-limit}
			J_j(a)\longrightarrow
			c\int_{\mathbb D}(1-|w|^2)^{ca-2}\,dA(w)
			=\frac\pi{a-r}.
		\end{equation}
		In particular these functions belong to $A_a^p(\psi)$ for all
		large $j$, and \eqref{uho:endpoint} follows. The same majorant gives
		\begin{equation}
			\label{uho:tightness}
			\lim_{R\uparrow1}\limsup_{j\to\infty}
			\int_{|w|>R}(1-|w|^2)^{ca}
			e^{-a\theta_j(w)}\lambda_j(w)\,dA(w)=0.
		\end{equation}
		The functions \(H_j,\theta_j\) and the centers \(\xi_j\) are
		independent of \(p,a\). For a fixed finite collection of
		parameter pairs, take \(j\) sufficiently large that
		\(f_{j;p,a}\in A_a^p(\psi)\) for every pair in the collection.
		
		For two pairs \((p,a)\) and \((q,b)\), multiplying their
		densities in \eqref{uho:raw-density} gives
		\((1-|w|^2)^{c(a+b)}e^{-(a+b)\theta_j(w)}\).
		The numerator of the quotient in \eqref{eq:product} is
		therefore \(J_j(a+b)\). By \eqref{uho:moment-limit},
		the quotient satisfies
		\[
		\frac{J_j(a+b)}{J_j(a)J_j(b)}
		\longrightarrow\frac{(a-r)(b-r)}{\pi(a+b-r)}.
		\]
		The limit equals the constant in \eqref{eq:product}.
		For $t>1$, formula \eqref{uho:coherent-functions} gives
		$f_{j;tp,ta}=f_{j;p,a}$. Applying \eqref{uho:moment-limit} at
		$a$ and $ta$ gives
		\[
		\frac{\left(\frac{ta-r}\pi\right)^{1/(tp)}\|f_{j;p,a}\|_{A_{ta}^{tp}(\psi)}}
		{\left(\frac{a-r}\pi\right)^{1/(p)}\|f_{j;p,a}\|_{A_{a}^{p}(\psi)}}\longrightarrow1,
		\]
		which proves sharpness in \eqref{eq:contractive}.
		
		Finally fix $S>0$. Choose the unique radius $\sigma_j\in(0,1)$ with
		\[
		\int_{|w|<\sigma_j}\lambda_j(w)\,dA(w)=S.
		\]
		Such a radius exists because these disk areas increase continuously
		and strictly from zero to infinity, using
		\(\lambda_j\ge m\lambda_\kappa\).
		The limiting area of \(D(0,u)\) is \(\pi c u^2/(1-u^2)\).
		Convergence of areas at any two fixed radii on either side of the
		radius of model area \(S\) brackets \(\sigma_j\), and hence
		\[
		\sigma_j^2\longrightarrow\sigma^2:=\frac{S}{c\pi+S}.
		\]
		Thus the sets $E_j=T_{\xi_j}(D(0,\sigma_j))$ have
		\(\nu_\psi(E_j)=S\). Since \(\sigma<1\), all \(\sigma_j\)
		for sufficiently large \(j\) lie in a fixed compact interval
		of \([0,1)\). In the \(w\)-coordinate, local uniform convergence
		of the densities and \(\sigma_j\to\sigma\), together with
		\eqref{uho:moment-limit}, give
		\begin{align*}
			\frac{\int_{E_j}|f_{j;p,a}|^pe^{-a\psi}\,d\nu_\psi}{J_j(a)}
			&\longrightarrow
			\frac{c\int_{|w|<\sigma}(1-|w|^2)^{ca-2}\,dA(w)}{\pi/(a-r)}\\
			&=1-(1-\sigma^2)^{ca-1}
			=\Theta_{a,r}(S).
		\end{align*}
		This proves concentration optimality with exact area, and completes
		the direct construction.
	\end{proof}
	
	\begin{corollary}
		\label{cor:hyperbolic-minorants}
		Suppose \(\kappa>0\). The three bounds in Theorem~\ref{thm:upper}
		are sharp for every admissible choice of parameters if and only if
		the harmonic minorants in \eqref{uho:H} exist for every \(0<\eta<1\).
		If these minorants exist, then every \(A_a^p(\psi)\) with \(p>0\)
		and \(a>r\) contains a zero-free function.
	\end{corollary}
	
	\begin{proof}
		Simultaneous sharpness implies that \(A_a^2(\psi)\) is nontrivial
		for every \(a>r\) by the positive concentration bound and the
		convention for trivial spaces. Propositions~\ref{uho:near-critical-green}
		and~\ref{uho:sufficiency} give the harmonic minorants. Conversely,
		Proposition~\ref{uho:direct-optimality} gives simultaneous sharpness
		from the minorants.
		
		For \(p>0\) and \(a>r\), choose \(0<\eta<1\) with \(a(1-\eta)>r\).
		Let \(H\) be holomorphic on \(\mathbb D\) with
		\(\operatorname{Re}H=h_\eta\). Then
		\[
		|e^{aH/p}|^p e^{-a\psi}\le e^{-a(1-\eta)\psi_\kappa}.
		\]
		Since \(\lambda_\psi\le\lambda_\kappa=c\delta_z^{-2}\) and
		\(ca(1-\eta)>1\), the right-hand side is integrable with respect
		to \(d\nu_\psi\). Thus \(e^{aH/p}\) is a zero-free element of
		\(A_a^p(\psi)\).
	\end{proof}
	
	\begin{corollary}
		\label{cor:hyperbolic-volume}
		Suppose $\kappa>0$. Condition \eqref{eq:Gk} holds if and only if
		\[
		\inf_h\ \limsup_{T\to\infty}
		\frac{\log\bigl(1+\nu_\psi(\{\psi-h<T\})\bigr)}{T}=r,
		\]
		where the infimum is over real harmonic functions \(h\) on
		\(\mathbb D\) for which \(\psi(z)-h(z)\to+\infty\) as
		\(|z|\uparrow1\). The infimum is \(+\infty\) if there are no such \(h\).
	\end{corollary}
	\begin{proof}
		For each such \(h\), put \(U=\psi-h\) and
		\(V_h(T)=\nu_\psi(\{U<T\})\). The function \(U\) is bounded below
		and its sublevel sets are relatively compact. For \(a>0\), Tonelli's
		theorem gives
		\[
		\int_{\mathbb D} e^{-aU}\,d\nu_\psi
		=a\int_{\mathbb R} e^{-aT}V_h(T)\,dT.
		\]
		If the integral on the left is finite, then
		\(V_h(T)\le e^{aT}\int_{\mathbb D}e^{-aU}\,d\nu_\psi\).
		Conversely, if \(a\) is greater than
		\(\limsup_{T\to\infty}T^{-1}\log(1+V_h(T))\), then
		\(V_h(T)\le e^{a'T}\) for all sufficiently large \(T\) and
		some \(a'<a\). The integral on the right is then finite.
		Thus the growth rate of \(V_h\) equals the infimum of the
		positive \(a\) for which \(e^{-aU}\) is integrable.
		
		Since \(\psi-\psi_\kappa\) is superharmonic and \(h\) is harmonic,
		the circular mean of \(U\) at radius \(R\) is at most
		\(\psi_\kappa(R)+U(0)\). Applying Jensen's inequality on each
		circle and using \(\lambda_\psi\ge m\lambda_\kappa\) gives
		\[
		\int_{\mathbb D} e^{-aU}\,d\nu_\psi
		\ge m e^{-aU(0)}
		\int_{\mathbb D} e^{-a\psi_\kappa}\,d\nu_{\psi_\kappa}.
		\]
		The model integral on the right diverges for \(0<a\le r\),
		so every growth rate is at least \(r\).
		If \eqref{eq:Gk} holds, choose \(h_\eta\) from \eqref{uho:H}.
		The lower bound \(\psi-h_\eta\ge(1-\eta)\psi_\kappa\) makes
		\(h_\eta\) admissible for the infimum.
		The inclusion
		\(\{\psi-h_\eta<T\}\subset\{\psi_\kappa<T/(1-\eta)\}\)
		and \(\lambda_\psi\le\lambda_\kappa\) give a growth rate at most
		\(r/(1-\eta)\), since
		\(\nu_{\psi_\kappa}(\{\psi_\kappa<L\})=(\pi/r)(e^{rL}-1)\) for \(L>0\).
		Letting \(\eta\downarrow0\) gives the desired infimum.
		
		Conversely, if the infimum equals \(r\), fix \(p=2\) and take
		\(a_j\downarrow r\) with \(a_j>r\). For each \(j\), choose
		an admissible \(h_j\) with growth rate smaller than \(a_j\), and
		let \(H_j\) be holomorphic with \(\operatorname{Re}H_j=h_j\).
		The integrability criterion just proved shows that
		\(e^{a_jH_j/2}\) is a nonzero element of \(A_{a_j}^2(\psi)\).
		Proposition~\ref{uho:near-critical-green} proves \eqref{eq:Gk}.
	\end{proof}
	
	\begin{corollary}
		\label{cor:uniform}
		Suppose that at least one of the following limits holds uniformly
		as \(|z|\uparrow1\):
		\[
		K_\psi(z)\longrightarrow-\kappa
		\qquad\text{or}\qquad q_\psi(z)\longrightarrow1.
		\]
		Then the three bounds in Theorem~\ref{thm:upper} are sharp for
		every admissible choice of parameters.
	\end{corollary}
	\begin{proof}
		If \(K_\psi\to-\kappa\) uniformly, fix \(\varepsilon>0\)
		and choose \(R<1\) so that \(D_\kappa\le\varepsilon\) on
		\(\{|z|>R\}\). The integral defining \(B_{\kappa,\Omega}\)
		over \(\Omega\cap\{|z|>R\}\) is at most \(\varepsilon W_\Omega\).
		Its contribution over \(\Omega\cap\{|z|\le R\}\) is at most
		\(\int_{|z|\le R}G_{\mathbb D}(0,z)D_\kappa\,d\nu_\psi\),
		by Green function monotonicity. Since
		\(G_{\mathbb D}(0,z)=(2\pi)^{-1}\log(1/|z|)\), this integral
		is finite and independent of \(\Omega\), giving \eqref{eq:Gk}.
		If \(q_\psi\to1\) uniformly, apply the same decomposition to
		\[
		W_\Omega^{\psi_\kappa}-W_\Omega
		=\int_\Omega G_\Omega(1-q_\psi)\lambda_\kappa\,dA
		\]
		to obtain \eqref{uho:density-CG}. In either case,
		Lemma~\ref{uho:green-comparison} and
		Propositions~\ref{uho:sufficiency} and~\ref{uho:direct-optimality}
		give the conclusion.
	\end{proof}

	\section{Gaussian sharpness on the disk and the plane}
	\label{sec:gaussian}
	
	We first prove the Green criterion for Gaussian sharpness when
	\(\kappa=0\) and construct extremizing sequences in affine coordinates.
	We then combine the Gaussian and hyperbolic arguments to prove
	Theorem~\ref{thm:overview} and study the effect of Hessian comparison.
	
	\subsection{The Gaussian Green criterion and extremizing sequences}
	\label{sec:flat-localization}
	Throughout this subsection, \(\kappa=r=0\), and we write
	\(\lambda=\lambda_\psi\), \(\rho=\rho_\psi\), and \(\nu=\nu_\psi\).
	
	\begin{proposition}
		\label{flg:near-critical-green}
		Suppose $0\ne f\in A_a^p(\psi)$ for some $p,a>0$.
		Let \(L>0\) be a Lipschitz bound for \(\rho_\psi\). There exists
		\(C\), depending only on \(a,p,f,\psi,L\), such that every test
		domain \(\Omega\) satisfies
		\begin{equation}
			\label{flg:discounted-green}
			B_{0,\Omega}\le 4L\sqrt a\,W_\Omega+C.
		\end{equation}
		In particular, if \(A_{a_j}^{p_j}(\psi)\ne\{0\}\) for some
		\(a_j\downarrow0\) and \(p_j>0\), then \((G_0)\) holds.
	\end{proposition}
	\begin{proof}
		If \(f\) vanishes at the origin, divide out its zero there.
		The quotient is holomorphic and the dividing factor is bounded
		off any neighborhood of \(0\), so the quotient remains in
		\(A_a^p(\psi)\). We may therefore assume \(f(0)\ne0\).
		Set \(u=|f|^pe^{-a\psi}\), and for \(\beta>0\) define
		\[
		s_w(z)=\sqrt{\rho(w)^2+L^2|z-w|^2},\qquad
		d_w(z)=\rho(w)+s_w(z),\qquad
		H_\beta(z)=\int_X d_w(z)^{-\beta}u(w)\,d\nu(w).
		\]
		The Lipschitz bound gives \(d_w(z)\ge\rho(z)\), so
		\(H_\beta\) is finite and positive. Fix \(b>0\) as in
		Lemma~\ref{loc:estimate}. On \(D(z,b\rho(z))\) we have
		\(d_w(z)\le (2+3Lb)\rho(z)\), by the same Lipschitz bound.
		The pointwise estimate \eqref{loc:evaluation} then gives a
		constant \(C_\beta>0\), independent of \(z\), such that
		\[
		u(z)\lambda(z)^{\beta/2}\le C_\beta H_\beta(z).
		\]
		
		A direct computation in the \(z\) variable gives
		\[
		\Delta_z\log d_w(z)=\frac{L^2\rho(w)}{s_w(z)^3}\ge0,\qquad
		|\nabla_z\log d_w(z)|\le\frac{L}{d_w(z)}.
		\]
		Since \(\|D_z^2s_w\|\le L^2/s_w\), the lower bounds
		\(d_w(z)\ge\rho(z)\) and \(s_w(z)\ge d_w(z)/2\) control the
		kernel and its first two derivatives uniformly in \(w\) on
		each compact subset of \(X\). Thus we may differentiate
		under the integral against \(u\,d\nu\). Using
		\(\Delta(d_w^{-\beta})=d_w^{-\beta}
		(\beta^2|\nabla\log d_w|^2-\beta\Delta\log d_w)\), we obtain
		\[
		\Delta\log H_\beta\le\frac{\Delta H_\beta}{H_\beta}
		\le \beta^2 L^2\lambda .
		\]
		It follows that
		\[
		v_\beta=p\log|f|+\frac{\beta^2 L^2}{4}\psi
		-\log(C_\beta H_\beta)
		\]
		is subharmonic. The pointwise estimate above gives
		\(v_\beta\le M_\beta\), where
		\[
		M_\beta=\left(a+\frac{\beta^2L^2}{4}\right)\psi
		-\frac{\beta}{2}\log\lambda.
		\]
		For any test domain \(\Omega\), the harmonic extension of
		\(M_\beta|_{\partial\Omega}\) majorizes \(v_\beta\).
		Thus \(\int_{\partial\Omega}M_\beta\,d\omega_\Omega^0
		\ge v_\beta(0)\). Since
		\(\Delta\log\lambda=2(-K_\psi)\lambda\), Green's formula gives
		\[
		\beta B_{0,\Omega}
		\le (4a+\beta^2 L^2)W_\Omega+M_\beta(0)-v_\beta(0).
		\]
		Taking \(\beta=2\sqrt a/L\) yields
		\eqref{flg:discounted-green}. Given \(\varepsilon>0\), if
		\(a_j\downarrow0\) along nontrivial spaces, choose \(j\) with
		\(4L\sqrt{a_j}\le\varepsilon\). The bound for that \(j\)
		proves \((G_0)\).
	\end{proof}
	
	For the converse, assume \((G_0)\). Choose positive
	\(\gamma_j\downarrow0\) and let \(v_j=v_{\gamma_j}\) be the
	largest subharmonic minorant of \(\gamma_j\psi-\log\lambda\), as
	in Lemma~\ref{pot:controlled}. Its maximality gives
	\begin{equation}
		\label{flg:P}
		P_j=\gamma_j\psi-\log\lambda-v_j\ge0,
		\qquad\inf_X P_j=0.
	\end{equation}
	Indeed, if the infimum were positive, a small positive constant
	could be added to \(v_j\) while preserving the minorant property.
	Choose \(\xi_j\in X\) with \(P_j(\xi_j)\le j^{-1}\) and set
	$r_j=\rho(\xi_j)$, $\Phi_j(w)=\xi_j+r_jw$,
	\(U_j=(X-\xi_j)/r_j\). If \(X=\mathbb C\) and \(K_\psi\equiv0\),
	then \(\log\lambda\) is harmonic and \(\gamma_j\psi-\log\lambda\)
	is subharmonic. Hence it equals its largest subharmonic minorant
	and \(P_j\equiv0\). In this case choose the centers with
	\(|\xi_j|\to\infty\).
	
	\begin{lemma}
		\label{flg:flat-limit}
		After passing to a subsequence, every compact subset of \(\mathbb C\)
		lies in \(U_j\) for all sufficiently large \(j\). The centers leave
		every compact subset of \(X\), and
		\[
		\sigma_j(w):=\frac{\rho(\Phi_j(w))}{r_j}\to1,
		\qquad\Lambda_j(w):=\lambda(\Phi_j(w))r_j^2\to1
		\]
		locally uniformly on $\mathbb C$.
		
	\end{lemma}
	
	\begin{proof}
		The affine change of variables preserves the Lipschitz bound
		for \(\rho\) in the definition of \(\sigma_j\). If \(X=\mathbb D\),
		the boundary estimate in \eqref{eq:L} makes \(\sigma_j\) tend
		to zero at \(\partial U_j\). Its extension by zero is globally
		Lipschitz with the same bound, by comparing points across the
		boundary along the segment joining them. If \(X=\mathbb C\),
		\(U_j=\mathbb C\) and \(\sigma_j\) is already globally Lipschitz.
		Since \(\sigma_j(0)=1\), Arzel\`a--Ascoli gives a subsequence
		converging locally uniformly on \(\mathbb C\) to
		\(\sigma_\infty\ge0\). Let \(U\) be the component containing \(0\) of
		\(\{\sigma_\infty>0\}\). Each compact subset of \(U\) lies in
		\(U_j\) for large \(j\) because \(\sigma_\infty\) is bounded
		below there by a positive constant. On such subsets,
		$\Lambda_j=\sigma_j^{-2}$ is bounded and converges uniformly
		to $\Lambda_\infty=\sigma_\infty^{-2}$.
		
		Write \(Q_j=P_j\circ\Phi_j\) and set
		\[
		d\mu_j=\bigl(\Delta\log\Lambda_j+
		\Delta(v_j\circ\Phi_j)\bigr)\,dA\ge0.
		\]
		Here the derivatives are in \(w\). The curvature formula gives
		\(\Delta\log\Lambda_j=-2(K_\psi\circ\Phi_j)\Lambda_j\ge0\),
		and \(v_j\circ\Phi_j\) is subharmonic. On \(U_j\) the
		distributional identity is
		\(\Delta Q_j\,dA=4\gamma_j\Lambda_j\,dA-d\mu_j\).
		Fix a smooth connected domain \(V\Subset U\) containing \(0\).
		Its closure lies in \(U_j\) for all large \(j\). For each such
		\(j\), local mollification approximates \(Q_j\) uniformly on
		\(\overline V\) and its Laplacian in \(L^q(V)\) for \(1<q<\infty\).
		As \(G_V(0,\cdot)\in L^{q'}(V)\) for the conjugate exponent \(q'\),
		Green's formula passes to the limit and gives
		\[
		\int_V G_V(0,w)\,d\mu_j(w)
		\le Q_j(0)+4\gamma_j\int_V G_V(0,w)\Lambda_j(w)\,dA(w)
		\longrightarrow0.
		\]
		We used \(Q_j\ge0\) on \(\partial V\), \(Q_j(0)\le j^{-1}\),
		and the uniform bound on \(\Lambda_j\) on \(\overline V\).
		For each compact \(K\subset V\), \(G_V(0,\cdot)\) has a
		positive lower bound on \(K\), including near its pole.
		Consequently,
		\[
		0\le\int_K\Delta\log\Lambda_j\,dA\le\mu_j(K)
		\le C_{K,V}(j^{-1}+\gamma_j).
		\]
		Choosing \(V\) to contain any specified compact subset of \(U\)
		together with \(0\) gives \(\Delta\log\Lambda_j\to0\) locally in
		distributions.
		Local uniform convergence of \(\log\Lambda_j\) now gives
		\(\Delta\log\Lambda_\infty=0\) in distributions. By Weyl's
		lemma, \(\log\Lambda_\infty\) is harmonic. Thus
		\(\Lambda_\infty|dw|^2\) is a smooth flat metric.
		
		To check completeness, consider a piecewise smooth curve in
		\(U\), Lipschitz continuity gives
		\(|d\log\sigma_\infty|\le C\,ds_\infty\), where
		\(ds_\infty=|dw|/\sigma_\infty(w)\). On any curve of finite metric
		length, \(\sigma_\infty\) therefore stays between two positive
		constants and the Euclidean length is finite. Its Euclidean limit
		has positive \(\sigma_\infty\) and belongs to the same component
		\(U\). Thus a curve leaving every compact subset of \(U\) has
		infinite metric length.
		The domain $U$ is also simply connected. For a Jordan curve
		$\Gamma\subset U$, its interior is contained in $U_j$ for
		large $j$, since $U_j$ is a disk containing $\Gamma$ or is the
		whole plane.
		The function $\log\sigma_j$ is superharmonic, since $K_\psi\le0$.
		The minimum principle gives
		$\sigma_j\ge\min_\Gamma\sigma_j>c_\Gamma>0$ in that interior.
		Passing to the limit shows that \(\sigma_\infty\) is
		positive on the interior of \(\Gamma\). Thus the interior
		belongs to the same component \(U\), proving simple connectivity.
		
		A complete simply connected flat surface is isometric to the
		Euclidean plane. Choose an isometry from $\mathbb C$ onto $U$.
		After a reflection it preserves orientation, so it is a holomorphic
		injection into $\mathbb C$, and hence is affine.
		Thus $U=\mathbb C$ and, using
		$\sigma_\infty(0)=1$, $\sigma_\infty\equiv1$.
		It follows that every compact subset of \(\mathbb C\) lies
		in \(U_j\) for large \(j\) and \(\Lambda_j\to1\) locally
		uniformly. If \(X=\mathbb D\), the radii \(1/r_j\) tend to
		infinity, so \(\rho(\xi_j)=r_j\to0\). The positive minimum
		of \(\rho\) on any compact subset forces the centers to leave
		that subset. If \(X=\mathbb C\) and a subsequence of centers
		converged to $\xi\in\mathbb C$, then $r_j\to\rho(\xi)>0$ and
		$\Lambda_j\to1$ would give
		$\rho(\xi)^2\lambda(\xi+\rho(\xi)w)=1$ for every $w\in\mathbb C$.
		This would make the metric flat. For a nonflat plane metric
		the centers must therefore leave every compact subset. For a
		flat plane metric this was part of the choice of \(\xi_j\).
	\end{proof}

	\begin{proposition}
		\label{flg:hilbert}
		At the centers \(\xi_j\) of Lemma~\ref{flg:flat-limit}, for each
		fixed \(a>0\) there are \(F_{j;a}\in A_a^2(\psi)\) for all
		sufficiently large \(j\), with
		\begin{equation}
			\label{flg:hilbert-limits}
			|F_{j;a}(\xi_j)|^2e^{-a\psi(\xi_j)}=1,
			\qquad \|F_{j;a}\|_{A_{a}^{2}(\psi)}^{2}\longrightarrow\frac\pi a.
		\end{equation}
		There are holomorphic functions \(K_j\) on disks exhausting
		\(\mathbb C\) in the \(w\)-coordinate, with \(K_j(0)=0\), for
		which
		\[
		F_{j;a}(\Phi_j(w))e^{-a\psi(\xi_j)/2-aK_j(w)}
		\longrightarrow1
		\]
		locally uniformly. The weighted densities
		\((|F_{j;a}|^2e^{-a\psi})\circ\Phi_j\) converge locally uniformly
		to \(e^{-a|w|^2}\), and the mass outside expanding coordinate
		disks satisfies
		\[
		\lim_{R\to\infty}\limsup_{j\to\infty}
		\int_{X\setminus\Phi_j(D(0,R))}
		|F_{j;a}|^2e^{-a\psi}\,d\nu=0.
		\]
	\end{proposition}
	
	\begin{proof}
		Fix \(a>0\). For \(j\) large enough that \(\gamma_j<a\), put
		\[
		\varphi_{a,j}=(a-\gamma_j)\psi+v_j.
		\]
		This is a global subharmonic weight. Its Hessian satisfies
		the first bounds below almost everywhere, and the weight
		identity holds pointwise:
		\begin{equation}
			\label{flg:weight-comparison}
			(a-\gamma_j)\lambda\le\partial_z\partial_{\bar z}\varphi_{a,j}
			\le a\lambda,
			\qquad e^{-a\psi}\lambda=e^{-\varphi_{a,j}}e^{-P_j}
			\le e^{-\varphi_{a,j}}.
		\end{equation}
		By Lemma~\ref{flg:flat-limit}, we can choose \(R_j\to\infty\)
		with \(\overline{D(0,2R_j)}\subset U_j\) and
		\[
		R_j^2\bigl(\|\Lambda_j-1\|_{L^\infty(D(0,2R_j))}
		+\gamma_j\bigr)\longrightarrow0.
		\]
		Indeed, for each positive integer \(n\), take \(j\) large
		enough that \(\overline{D(0,2n)}\subset U_j\) and
		\(\|\Lambda_j-1\|_{L^\infty(D(0,2n))}+\gamma_j\le n^{-3}\).
		Taking \(R_j=n\) on successive blocks of indices gives
		the required sequence. It depends on \(\Lambda_j,\gamma_j\)
		and \(U_j\), and works for every fixed \(a>0\).
		Pulling back \eqref{flg:weight-comparison} therefore gives
		\(\|\Delta(\varphi_{a,j}\circ\Phi_j)-4a\|_{L^\infty(D(0,2R_j))}
		=o(R_j^{-2})\), with the Laplacian in the \(w\)-coordinate.
		On \(D(0,2R_j)\) let \(E_{a,j}\) solve
		\[
		\Delta E_{a,j}=\Delta(\varphi_{a,j}\circ\Phi_j)-4a,\qquad
		E_{a,j}|_{\partial D(0,2R_j)}=0.
		\]
		The quadratic barrier gives
		\(\|E_{a,j}\|_\infty\le CR_j^2\|\Delta E_{a,j}\|_\infty=o(1)\).
		The function \(\varphi_{a,j}\circ\Phi_j-a|w|^2-E_{a,j}\)
		is harmonic. Subtract its value at \(0\) and write the
		result as \(2\operatorname{Re}H_{a,j}\) with \(H_{a,j}(0)=0\).
		Then
		\begin{equation}
			\label{flg:phi-gauge}
			V_{a,j}:=\varphi_{a,j}\circ\Phi_j-\varphi_{a,j}(\xi_j)
			-2\operatorname{Re}H_{a,j}
			=a|w|^2+E_{a,j}(w)-E_{a,j}(0)
		\end{equation}
		with error \(o(1)\) uniformly on \(D(0,2R_j)\).
		
		Let \(\chi_j(w)=\chi(w/R_j)\), where
		\(\chi\in C_c^\infty(D(0,2))\), \(\chi=1\) on \(D(0,1)\),
		and \(0\le\chi\le1\).
		Define \(S_{a,j}\) on \(\Phi_j(D(0,2R_j))\) by
		\[
		S_{a,j}(\Phi_j(w))
		=e^{a\psi(\xi_j)/2}\chi_j(w)e^{H_{a,j}(w)}.
		\]
		Extend \(S_{a,j}\) by zero to \(X\). The extension is smooth
		and compactly supported because \(\chi_j\) has compact support
		in \(D(0,2R_j)\).
		Since $\varphi_{a,j}(\xi_j)=a\psi(\xi_j)-\log\lambda(\xi_j)-P_j(\xi_j)$,
		change of variables gives
		\begin{equation}
			\label{flg:seed-norm}
			\int_X|S_{a,j}|^2e^{-\varphi_{a,j}}\,dA
			=e^{P_j(\xi_j)}\int_{D(0,2R_j)}\chi_j^2e^{-V_{a,j}}\,dA
			\longrightarrow\frac\pi a.
		\end{equation}
		The limit follows from \(P_j(\xi_j)\le j^{-1}\),
		\(V_{a,j}=a|w|^2+o(1)\) uniformly on \(D(0,2R_j)\), and
		dominated convergence after extending the integrand by zero.
		
		Apply the standard weighted $L^2$ estimate for $\bar\partial$
		with weight $\varphi_{a,j}$~\cite{Hormander}.
		For fixed \(a,j\), first work on a relatively compact disk
		containing the support of \(\bar\partial S_{a,j}\).
		Mollification gives smooth weights with Hessian bounded below
		by \((a-\gamma_j)(\lambda*\eta_\epsilon)\).
		The weights and \(\lambda*\eta_\epsilon\) converge uniformly
		on the closed disk, with positive lower bounds for the latter.
		Weak compactness and lower semicontinuity give the estimate
		on that disk. Exhaust \(X\) by such disks and take a diagonal
		weak limit on compact sets. The data integral is over a fixed
		compact support, so this gives a global solution of
		\(\bar\partial u_{a,j}=\bar\partial S_{a,j}\) with
		\begin{align}
			\label{flg:correction}
			\int_X|u_{a,j}|^2e^{-\varphi_{a,j}}\,dA
			&\le\frac{C}{a-\gamma_j}
			\int_X\frac{|\bar\partial S_{a,j}|^2}{\lambda}
			e^{-\varphi_{a,j}}\,dA\notag\\
			&=\frac{Ce^{P_j(\xi_j)}}{a-\gamma_j}
			\int_{D(0,2R_j)}\frac{|\bar\partial\chi_j|^2}{\Lambda_j}
			e^{-V_{a,j}}\,dA
			\longrightarrow0.
		\end{align}
		In the second line, the factor \(r_j^{-2}\) from
		\(|\bar\partial S_{a,j}|^2\) cancels with the factor \(r_j^2\)
		in \(1/\lambda(\Phi_j(w))\), and the remaining Jacobian
		is included in \(e^{P_j(\xi_j)}\).
		The integrand is supported on \(R_j\le|w|\le2R_j\), where
		\(|\bar\partial\chi_j|\le C/R_j\), \(\Lambda_j\to1\) uniformly,
		and \eqref{flg:phi-gauge} gives Gaussian decay.
		By \eqref{flg:weight-comparison}, the correction
		also tends to zero in \(L^2(X,e^{-a\psi}\,d\nu)\).
		On \(\Phi_j(D(0,R_j))\), the cutoff is constant and
		\(\bar\partial u_{a,j}=0\), so we use the holomorphic
		representative there. Fix \(0<b\le d\) as in
		Lemma~\ref{loc:estimate}. For \(R_j>2b\), that lemma and the
		weighted \(L^2\) bound for \(u_{a,j}\) give
		\[
		|u_{a,j}(\xi_j)|^2e^{-a\psi(\xi_j)}\longrightarrow0.
		\]
		Consequently $S_{a,j}-u_{a,j}$ is globally holomorphic and has
		center density tending to one. Multiply it by a constant so
		that the resulting \(F_{j;a}\) has the positive real center value
		\(F_{j;a}(\xi_j)=e^{a\psi(\xi_j)/2}\).
		Equations \eqref{flg:seed-norm}--\eqref{flg:correction} give
		$\limsup \|F_{j;a}\|_{A_{a}^{2}(\psi)}^{2}\le\pi/a$.
		The pointwise bound \eqref{eq:pointwise} gives the matching lower bound,
		proving \eqref{flg:hilbert-limits}.
		
		To obtain the local limit, solve
		\(\Delta E_j^\psi=4(\Lambda_j-1)\) on \(D(0,2R_j)\) with
		zero boundary values. The same quadratic barrier gives
		\(\|E_j^\psi\|_\infty\le C R_j^2
		\|\Lambda_j-1\|_{L^\infty(D(0,2R_j))}=o(1)\).
		Removing the harmonic part gives a holomorphic \(K_j\) on
		\(D(0,2R_j)\), with \(K_j(0)=0\), such that
		\[
		\psi\circ\Phi_j-\psi(\xi_j)-2\operatorname{Re}K_j
		=|w|^2+E_j^\psi(w)-E_j^\psi(0).
		\]
		Define the holomorphic functions
		\[
		g_{j;a}(w)=F_{j;a}(\Phi_j(w))
		e^{-a\psi(\xi_j)/2-aK_j(w)}
		\]
		They have value \(1\) at zero. Since
		\(\Phi_j^*d\nu=\Lambda_j\,dA\), the preceding potential identity
		and \eqref{flg:hilbert-limits} bound their \(L^2\) norms on each
		fixed compact disk. Montel's theorem and a diagonal subsequence
		give entire limits. By local convergence and
		\eqref{flg:hilbert-limits}, each such limit \(g\) satisfies
		$\int_{\mathbb C}|g|^2e^{-a|w|^2}\,dA\le\pi/a$.
		Circular means of \(|g|^2\) are at least \(|g(0)|^2=1\).
		If \(g\) is nonconstant, its Taylor series gives a strict
		inequality for every positive radius. Thus \(g\equiv1\), and
		the full sequence converges locally uniformly to \(1\).
		The potential identity then gives local uniform convergence
		of the weighted densities to \(e^{-a|w|^2}\).
		Integrating on each fixed disk using \(\Lambda_j\to1\) and
		subtracting from the full mass limit in
		\eqref{flg:hilbert-limits} gives the asserted tail limit.
	\end{proof}
	
	\begin{proposition}
		\label{flg:main}
		If \((G_0)\) holds, there exists a sequence \(\xi_j\in X\)
		leaving every compact subset of \(X\). For each fixed
		\(p,a>0\), there exist \(f_{j;p,a}\in A_a^p(\psi)\) for all
		sufficiently large \(j\) such that
		\[
		|f_{j;p,a}(\xi_j)|^pe^{-a\psi(\xi_j)}=1,\qquad
		\|f_{j;p,a}\|_{A_a^p(\psi)}^p\longrightarrow\frac\pi a.
		\]
		For every fixed finite collection of pairs \((p,a)\), the
		functions for all pairs are defined at the same centers for
		all sufficiently large \(j\).
		In the affine coordinates $z=\xi_j+\rho(\xi_j)w$,
		\begin{equation}
			\label{flg:affine-model}
			\frac{\rho(\xi_j+\rho(\xi_j)w)}{\rho(\xi_j)}\longrightarrow1
		\end{equation}
		locally uniformly on \(\mathbb C\). Every compact subset of
		\(\mathbb C\) lies in the coordinate domains for all sufficiently
		large \(j\). The three Gaussian bounds in
		Theorem~\ref{thm:upper} are sharp for every admissible choice
		of parameters. For each prescribed area \(S>0\), the
		concentration sets can be chosen with \(\nu_\psi(E_j)=S\).
	\end{proposition}
	
	\begin{proof}
		The affine model statement is Lemma~\ref{flg:flat-limit}.
		For each fixed $a>0$, let
		$U_{j;a}=|F_{j;a}|^2e^{-a\psi}$ from Proposition~\ref{flg:hilbert}.
		We have \(U_{j;a}(\xi_j)=1\). The endpoint estimate
		\eqref{eq:pointwise} with \(r=0\) gives
		\[
		\sup_X U_{j;a}
		\le\frac a\pi \|F_{j;a}\|_{A_{a}^{2}(\psi)}^{2}=1+o(1).
		\]
		By Proposition~\ref{flg:hilbert},
		\(U_{j;a}\circ\Phi_j\to e^{-a|w|^2}\) locally uniformly.
		The same proposition bounds the mass outside large
		coordinate disks. Thus for every fixed \(s\ge1\),
		\begin{equation}
			\label{flg:power-moments}
			\int_X U_{j;a}^s\,d\nu\longrightarrow\frac\pi{sa}.
		\end{equation}
		Indeed, the integrals over \(\Phi_j(D(0,R))\) converge to
		\(\int_{D(0,R)}e^{-sa|w|^2}\,dA(w)\), since
		\(\Phi_j^*d\nu=\Lambda_j\,dA\) and \(\Lambda_j\to1\)
		locally uniformly. On the complement,
		\(U_{j;a}^s\le(1+o(1))^{s-1}U_{j;a}\). Letting \(R\to\infty\)
		then gives \eqref{flg:power-moments}.
		
		For a given \((p,a)\), choose a positive integer \(N\) such
		that \(s=Np/2\ge1\)
		and take
		$f_{j;p,a}=F_{j;a/s}^N$. This function has center density one and
		\[
		|f_{j;p,a}|^pe^{-a\psi}=U_{j;a/s}^s,
		\qquad \|f_{j;p,a}\|_{A_{a}^{p}(\psi)}^{p}\to\frac\pi a.
		\]
		Apply this construction to \((q,b)\) at the same centers.
		The product
		\(|f_{j;p,a}|^p|f_{j;q,b}|^qe^{-(a+b)\psi}\), composed
		with \(\Phi_j\), converges locally uniformly to
		\(e^{-(a+b)|w|^2}\). Its integral outside a coordinate disk
		is bounded by the supremum of the first weighted density
		times the integral of the second density there. The uniform
		bound and tail estimate used in \eqref{flg:power-moments}
		therefore give the limit \(\pi/(a+b)\) for the full integral.
		The normalized quotient tends to \(ab/[\pi(a+b)]\).
		For \(t>1\),
		\[
		\|f_{j;p,a}\|_{A_{ta}^{tp}(\psi)}^{tp}
		=\int_X U_{j;a/s}^{ts}\,d\nu
		\longrightarrow\frac{\pi}{ta}
		\]
		by \eqref{flg:power-moments}. Together with the norm
		limit at \((p,a)\), this gives \(1\) as the limit of the
		normalized quotient in \eqref{eq:contractive}.
		
		Fix \(S>0\) and set \(\sigma=\sqrt{S/\pi}\).
		The functions \(R\mapsto\int_{D(0,R)}\Lambda_j(w)\,dA(w)\)
		are continuous and strictly increasing where the disks lie in
		\(U_j\). They converge to \(R\mapsto\pi R^2\) uniformly on
		compact intervals of radii. For sufficiently large \(j\),
		any two fixed radii on opposite sides of \(\sigma\) give
		areas below and above \(S\). Thus there are radii
		\(\sigma_j\to\sigma\) with
		\[
		E_j=\Phi_j(D(0,\sigma_j)),\qquad \nu(E_j)=S
		\]
		Using the local limit of the densities on a fixed disk
		containing all sufficiently large \(\sigma_j\), we obtain
		\[
		\frac{\displaystyle\int_{E_j}|f_{j;p,a}|^pe^{-a\psi}\,d\nu}
		{\|f_{j;p,a}\|_{A_a^p(\psi)}^p}
		\longrightarrow
		\frac{\displaystyle\int_{D(0,\sigma)}e^{-a|w|^2}\,dA(w)}
		{\pi/a}
		=1-e^{-aS/\pi}.
		\]
		These limits equal the three model bounds from
		Theorem~\ref{thm:upper}, proving sharpness.
	\end{proof}

	\subsection{Simultaneous sharpness and Hessian comparison}
	
	We now allow any \(\kappa\ge0\) under the standing assumptions.
	
	\begin{proof}[Proof of Theorem~\ref{thm:overview}]
		Assertion~\ref{opt:all} implies~\ref{opt:one}.
		Assume~\ref{opt:one}, and fix \(p_0>0\) and \(a_j>r\)
		with \(a_j\downarrow r\). If the product family is sharp,
		take \(p=q=p_0\) and \(a=b=a_j\). If the contractivity or
		concentration family is sharp, take \((p,a)=(p_0,a_j)\)
		and fix \(t>1\) or \(S>0\), respectively. In each case the
		model bound is positive, so \(A_{a_j}^{p_0}(\psi)\ne\{0\}\)
		by the convention for trivial spaces. This gives~\ref{opt:nontrivial}.
		
		For $\kappa>0$, Proposition~\ref{uho:near-critical-green} gives
		\ref{opt:green} from~\ref{opt:nontrivial}. For $\kappa=0$,
		Proposition~\ref{flg:near-critical-green} gives the implication.
		In the reverse direction, if $\kappa>0$,
		Propositions~\ref{uho:sufficiency} and \ref{uho:direct-optimality}
		give \ref{opt:all} from \ref{opt:green}. If $\kappa=0$,
		Proposition~\ref{flg:main} gives the same implication.
	\end{proof}
	
	\begin{proposition}
		\label{prop:common-centers}
		Assume \eqref{eq:Gk}. For any fixed finite collection of pairs
		$(p,a)$ with $p>0$ and $a>r$, there exist common centers
		$\xi_j\in X$ and holomorphic functions $f_{j;p,a}$ such that
		\begin{equation}
			\label{eq:shared-center-norms}
			|f_{j;p,a}(\xi_j)|^p e^{-a\psi(\xi_j)}=1,
			\qquad
			\|f_{j;p,a}\|_{A_a^p(\psi)}^p\longrightarrow\frac{\pi}{a-r}.
		\end{equation}
		The sequences give sharpness of the three bounds. The sets in
		the concentration test can be chosen with exactly the prescribed
		Hessian area.
	\end{proposition}
	
	\begin{proof}
		For $\kappa>0$, combine the harmonic minorants from
		Proposition~\ref{uho:sufficiency} with the construction in
		Proposition~\ref{uho:direct-optimality}. For $\kappa=0$, apply
		Proposition~\ref{flg:main}. Both constructions give
		\eqref{eq:shared-center-norms} at common centers, the model
		quotients, and concentration sets of exact area.
	\end{proof}
	
	\begin{remark}
		Propositions~\ref{uho:near-critical-green}
		and~\ref{flg:near-critical-green} allow the exponents to vary
		along the near-critical sequence. For any fixed \(z_0\in X\),
		Lemma~\ref{pot:controlled} applies to test domains containing
		\(z_0\), with harmonic measures and Green functions based there.
		In the proof of Lemma~\ref{flg:global-obstacle}, take an
		exhaustion by disks containing \(z_0\) and use \(z_0\) in the
		harmonic mean lower bound. The resulting criterion is the same
		existence of \(v_\gamma\) in \eqref{pot:minorant}. Hence
		\eqref{eq:Gk} is independent of the fixed Green pole.
	\end{remark}

	For the comparison results below, let $\psi$ and $\phi$ be potentials on
	the same domain $X$ satisfying the standing assumptions for
	$\kappa_1$ and $\kappa_2$, respectively. Suppose that
	\begin{equation}
		\label{hcr:comparison}
		0<m\lambda_\phi\le\lambda_\psi\le M\lambda_\phi
		\qquad\text{on }X.
	\end{equation}
	By positivity and continuity, it is enough to assume this comparison
	outside a compact subset of $X$.
	
	\begin{corollary}
		\label{hcr:Green}
		Suppose that $\kappa_2=0$ and $\kappa_1\ge0$.
		\begin{enumerate}
			\item If $\kappa_1=0$, simultaneous Gaussian sharpness holds
			for $\psi$ if and only if it holds for $\phi$.
			\item If $\kappa_1>0$, then $A_a^p(\phi)=\{0\}$ for every
			$p>0$ and every $0<a\le m\kappa_1/4$. In particular, the
			three Gaussian bounds are not simultaneously sharp for $\phi$.
		\end{enumerate}
	\end{corollary}
	
	\begin{corollary}
		\label{hcr:hyperbolic-comparison}
		Suppose that $\kappa_1,\kappa_2>0$ and that the three bounds are
		simultaneously sharp for at least one potential at its corresponding
		curvature parameter. They are simultaneously sharp for both
		potentials at their respective curvature parameters if and only if
		for every $\varepsilon>0$
		there is a finite constant $C_\varepsilon$ such that
		\[
		\bigl|\kappa_1 W_\Omega^\psi-\kappa_2 W_\Omega^\phi\bigr|
		\le\varepsilon W_\Omega^\phi+C_\varepsilon
		\qquad\text{for every test domain }\Omega.
		\]
		In particular, this condition holds if
		$\kappa_1\lambda_\psi/(\kappa_2\lambda_\phi)\to1$ uniformly
		as $|z|\to1$.
	\end{corollary}
	
	\begin{lemma}
		\label{hcr:ordinary}
		Suppose that $\phi$ is radial and \eqref{hcr:comparison} holds.
		If $A_a^p(\psi)\ne\{0\}$ for some $p,a>0$, then
		\begin{equation}
			\label{hcr:ordinary-transfer}
			\int_Xe^{-Ma\phi}\lambda_\phi\,dA<\infty.
		\end{equation}
	\end{lemma}
	\begin{proof}
		Subtract a constant so that $\phi(0)=0$. Circular averaging
		and radial integration of \eqref{hcr:comparison} yield
		\[
		m\phi(R)\le\overline\psi(R)-\psi(0)\le M\phi(R),
		\qquad
		\overline\psi(R)=\frac1{2\pi}\int_0^{2\pi}\psi(Re^{i\theta})\,d\theta.
		\]
		Given a nonzero input, divide out its zero at the origin if
		necessary to obtain \(f(0)\ne0\) while preserving weighted
		integrability. Jensen's inequality and the submean property
		of \(\log|f|\) on each circle give
		\[
		\frac1{2\pi}\int_0^{2\pi}|f(Re^{i\theta})|^p
		e^{-a\psi(Re^{i\theta})}\,d\theta
		\ge |f(0)|^p e^{-a\overline\psi(R)}.
		\]
		Zeros on a circle may be handled by regularization. Since
		$\lambda_\phi$ is radial and $\lambda_\psi\ge m\lambda_\phi$,
		\[
		\|f\|_{A_{a}^{p}(\psi)}^{p}
		\ge m e^{-a\psi(0)}|f(0)|^p
		\int_Xe^{-Ma\phi}\lambda_\phi\,dA.
		\]
		This proves \eqref{hcr:ordinary-transfer}.
	\end{proof}

	\begin{proof}[Proof of Corollaries~\ref{hcr:Green} and~\ref{hcr:hyperbolic-comparison}]
		Integrating \eqref{hcr:comparison} against \(G_\Omega\) gives
		\(mW_\Omega^\phi\le W_\Omega^\psi\le MW_\Omega^\phi\).
		The curvature formula \eqref{eq:curvature} and Green's formula give
		\begin{align}
			B_{\kappa_1,\Omega}^{\psi}-B_{\kappa_2,\Omega}^{\phi}
			&=\kappa_2W_\Omega^\phi-\kappa_1W_\Omega^\psi \notag\\
			&\quad+\frac12\left(
			\int_{\partial\Omega}\log\frac{\lambda_\psi}{\lambda_\phi}
			\,d\omega_\Omega^0
			-\log\frac{\lambda_\psi(0)}{\lambda_\phi(0)}
			\right).
			\label{hcr:green-difference}
		\end{align}
		The absolute value of the harmonic-measure term is at most
		$\frac12\log(M/m)$.
		
		When \(\kappa_1=\kappa_2=0\), the terms containing \(W_\Omega\)
		in \eqref{hcr:green-difference} vanish. The uniform bound for
		the remaining term and comparability of the \(W_\Omega\)
		integrals transfer \((G_0)\) in both directions.
		If \(\kappa_1>0\) and \(\kappa_2=0\), then \(X=\mathbb D\).
		The Ahlfors--Schwarz bound and \eqref{hcr:comparison} give
		\(\lambda_\phi\le m^{-1}\lambda_{\kappa_1}\), while
		\eqref{eq:L} gives \(\lambda_\phi\ge m_0\lambda_{\kappa_1}\)
		for some \(m_0>0\). Apply Lemma~\ref{hcr:ordinary} with
		\(\phi\) as the input potential and \(\psi_{\kappa_1}\) as
		the radial reference, using \(M=m^{-1}\) in the lemma.
		If $A_a^p(\phi)\ne\{0\}$, then
		\[
		\int_{\mathbb D} e^{-(a/m)\psi_{\kappa_1}}\,d\nu_{\psi_{\kappa_1}}<\infty,
		\]
		which requires \(a/m>\kappa_1/4\). Theorem~\ref{thm:overview}
		then rules out simultaneous Gaussian sharpness for \(\phi\).
		The threshold is attained by taking
		\(\psi=\psi_{\kappa_1}\) and \(\phi=m^{-1}\psi_{\kappa_1}\).
		For this \(\phi\), the constant function belongs to
		\(A_a^p(\phi)\) whenever \(a>m\kappa_1/4\).
		
		If \(\kappa_1,\kappa_2>0\) and both Green conditions hold,
		the absolute difference of the two nonnegative curvature
		integrals is bounded by their sum. Each Green condition
		bounds its integral by an arbitrarily small multiple of
		\(W_\Omega^\phi\) plus a uniform constant, using comparability
		for \(W_\Omega^\psi\). The corresponding bound for
		\(\lvert\kappa_1W_\Omega^\psi-\kappa_2W_\Omega^\phi\rvert\)
		follows from \eqref{hcr:green-difference}.
		Conversely, that bound controls the absolute difference of
		the two curvature integrals in \eqref{hcr:green-difference}.
		Together with either Green condition it gives the other.
		For the boundary ratio hypothesis, split the integral of
		$G_\Omega(\kappa_1\lambda_\psi-\kappa_2\lambda_\phi)$ over a compact
		disk and its complement. The compact part is bounded uniformly
		using $G_\Omega\le G_{\mathbb D}$, while the absolute value of the
		remaining part is bounded by $\varepsilon W_\Omega^\phi$ after choosing
		the disk sufficiently large. Apply Theorem~\ref{thm:overview}.
	\end{proof}
	
	For $\kappa_1,\kappa_2>0$, the local scale condition and
	Ahlfors--Schwarz already give \eqref{hcr:comparison}, since each
	Hessian density is comparable to $(1-|z|^2)^{-2}$. The normalized
	boundary ratio in Corollary~\ref{hcr:hyperbolic-comparison} is
	a sufficient condition for the transfer of sharpness.
	If \(\kappa_1\lambda_\psi\ge\kappa_2\lambda_\phi\), then
	\(\kappa_2W_\Omega^\phi-\kappa_1W_\Omega^\psi\le0\).
	By \eqref{hcr:green-difference},
	\(B_{\kappa_1,\Omega}^\psi\le
	B_{\kappa_2,\Omega}^\phi+\frac12\log(M/m)\).
	Comparability of the \(W_\Omega\) integrals then transfers
	the Green condition from \(\phi\) at \(\kappa_2\) to \(\psi\)
	at \(\kappa_1\), and Theorem~\ref{thm:overview} transfers
	simultaneous sharpness in the same direction.
	
	\section{Radial criteria for simultaneous sharpness}
	\label{sec:radial}
	
	Throughout this section, assume that \(\psi\) is radial and satisfies
	the standing assumptions, except in Corollary~\ref{hcr:radial-characterization},
	where the reference potential is radial. For a radial \(\psi\),
	we normalize \(\psi(0)=0\). Subtracting the original value at \(0\)
	multiplies the integral defining
	\(\|f\|_{A_a^p(\psi)}^p\) by \(e^{a\psi(0)}\), which cancels
	in each of the three comparison quotients.
	We write the radial functions in the Euclidean radius \(R=|z|\).
	The identity \(\Delta\psi=4\lambda_\psi\) gives
	\[
	(R\psi'(R))'=4R\lambda_\psi(R),\qquad
	R\psi'(R)=4\int_0^R u\lambda_\psi(u)\,du.
	\]
	In particular, \(\psi'(R)>0\) for \(R>0\).
	By \eqref{eq:curvature}, \(\log\lambda_\psi\) is subharmonic.
	The circular means of a subharmonic function are nondecreasing
	in the radius. Since \(\lambda_\psi\) is radial, this shows that
	\(\lambda_\psi(R)\) is nondecreasing. The radial integral then
	gives \(\psi(R)\ge\lambda_\psi(0)R^2\), so
	\(\psi(R)\to\infty\) on the plane. On the disk, \eqref{eq:L}
	gives \(\lambda_\psi(R)\gtrsim(1-R)^{-2}\). Integrating over
	\(R/2<u<R\) in the formula for \(R\psi'(R)\) gives
	\(\psi'(R)\gtrsim(1-R)^{-1}\) near \(1\), so \(\psi(R)\to\infty\)
	as \(R\uparrow1\).
	
	For \(T\ge0\), put \(V_\psi(T)=\nu_\psi(\{z\in X:\psi(z)<T\})\).
	For \(T>0\), the sublevel set is \(D(0,R(T))\Subset X\), where
	\(R(T)\) is the unique Euclidean radius satisfying \(\psi(R(T))=T\).
	
	\begin{lemma}
		\label{rad:threshold}
		For \(p,a>0\), the space \(A_a^p(\psi)\) is nontrivial if and
		only if \(\int_Xe^{-a\psi}\,d\nu_\psi<\infty\).
		Consequently, the critical parameter
		\(a_{\rm crit}(\psi)=\inf\{a>0:A_a^p(\psi)\ne\{0\}\}\) is
		independent of \(p\) and is given by
		\begin{equation}
			\label{rad:critical}
			a_{\rm crit}(\psi)=\frac12\limsup_{R\uparrow R_X}
			\frac{\log\lambda_\psi(R)-\log\lambda_\psi(0)}{\psi(R)}.
		\end{equation}
		Equivalently,
		\begin{equation}
			\label{rad:volume-threshold}
			a_{\rm crit}(\psi)=\limsup_{T\to\infty}
			\frac{\log(1+V_\psi(T))}{T}.
		\end{equation}
		The integral of \(e^{-a\psi}\) against \(d\nu_\psi\) is finite
		for \(a>a_{\rm crit}(\psi)\) and diverges for
		\(0<a<a_{\rm crit}(\psi)\). Section~\ref{sec:examples} gives
		examples of convergence and divergence at \(a=a_{\rm crit}(\psi)>0\).
	\end{lemma}
	\begin{proof}
		If \(A_a^p(\psi)\) contains a nonzero function, divide out its
		zero at the origin if necessary. The quotient remains in
		\(A_a^p(\psi)\), since it is holomorphic near \(0\) and the
		dividing factor is bounded outside a neighborhood of \(0\).
		Denote the quotient by \(f\), so \(f(0)\ne0\). The circular
		submean inequality for \(|f|^p\), integrated against the radial
		weight, gives
		\[
		\|f\|_{A_a^p(\psi)}^p
		\ge |f(0)|^p\int_Xe^{-a\psi}\,d\nu_\psi .
		\]
		Thus nontriviality is equivalent to integrability of the constant
		function \(1\).
		
		The identity \(e^{-a\psi(z)}
		=a\int_{\psi(z)}^\infty e^{-aT}\,dT\) and Tonelli's theorem give
		\[
		\int_X e^{-a\psi}\,d\nu_\psi
		=a\int_0^\infty e^{-aT}V_\psi(T)\,dT.
		\]
		If \(\int_X e^{-a\psi}\,d\nu_\psi\) is finite, then
		\(V_\psi(T)\le e^{aT}\int_X e^{-a\psi}\,d\nu_\psi\), so the
		limsup in \eqref{rad:volume-threshold} is at most \(a\).
		Conversely, if \(a\) exceeds that limsup, choose \(b<a\)
		above the limsup. For sufficiently large \(T\), we have
		\(1+V_\psi(T)\le e^{bT}\), which gives integrability.
		This proves \eqref{rad:volume-threshold}.
		
		The radial identity gives
		\(V_\psi(\psi(R))=2\pi\int_0^R u\lambda_\psi(u)\,du
		=(\pi/2)R\psi'(R)\).
		For \(T>0\), differentiating with \(R=R(T)\) gives
		\[
		\frac{d}{dT}V_\psi(T)^2=2\pi^2R(T)^2\lambda_\psi(R(T)).
		\]
		Both \(R(T)\) and \(\lambda_\psi(R(T))\) are nondecreasing,
		and \(V_\psi(0)=0\). Integrating the derivative from \(0\)
		to \(T=\psi(R)\) gives the upper bound in the following estimate.
		For some \(c_0>0\) independent of \(R\) and all \(R\) sufficiently
		close to \(R_X\),
		\begin{equation}
			\label{rad:annulus}
			c_0 R\sqrt{\lambda_\psi(R)}
			\le V_\psi(\psi(R))
			\le \sqrt{2}\,\pi R\sqrt{\psi(R)\lambda_\psi(R)}.
		\end{equation}
		For the lower bound, fix a positive Lipschitz bound \(L\) for
		\(\rho_\psi\), choose \(\tau>0\) with \(L\tau\le1/2\), and set
		\(h_R=\tau\rho_\psi(R)\). On the disk \(\rho_\psi(R)\to0\),
		and on the plane \(\rho_\psi(R)\le\rho_\psi(0)\). Thus
		\(h_R\le R/2\) for \(R\) sufficiently close to \(R_X\).
		For \(u\in[R-h_R,R]\), the Lipschitz bound gives
		\(\frac12\rho_\psi(R)\le\rho_\psi(u)\le\frac32\rho_\psi(R)\).
		Integrating \(2\pi u\lambda_\psi(u)\) over this interval thus
		gives a lower bound by a positive constant times
		\(Rh_R\lambda_\psi(R)=\tau R\sqrt{\lambda_\psi(R)}\).
		
		Near \(R_X\), \(R\) is bounded below. On the disk \(R\le1\),
		and on the plane \(R\lesssim\sqrt{\psi(R)}\). Using these
		bounds and \(\lambda_\psi(R)\ge\lambda_\psi(0)>0\) in
		\eqref{rad:annulus}, we see that
		\((1+V_\psi(\psi(R)))/\sqrt{\lambda_\psi(R)}\) is bounded
		below by a positive constant and above by a constant times
		\(1+\psi(R)\). Taking logarithms and dividing by \(\psi(R)\) gives
		\begin{equation}
			\label{rad:volume-asymptotic}
			\frac{\log(1+V_\psi(\psi(R)))}{\psi(R)}
			=
			\frac{\log\lambda_\psi(R)-\log\lambda_\psi(0)}
			{2\psi(R)}+o(1)
			\quad(R\uparrow R_X).
		\end{equation}
		Taking the limsup and using \eqref{rad:volume-threshold}
		proves \eqref{rad:critical}.
	\end{proof}
	
	\begin{corollary}
		\label{rad:scale-threshold}
		Let \(L_\infty=\limsup_{R\uparrow R_X}|\rho_\psi'(R)|\).
		Then \(a_{\rm crit}(\psi)\le L_\infty^2/4\).
	\end{corollary}
	\begin{proof}
		Fix \(L>L_\infty\) with \(L>0\). Take
		\(h_R=\sqrt{\rho_\psi(R)}\) on the disk and \(h_R=\sqrt R\)
		on the plane. Since \(\rho_\psi(R)\to0\) on the disk and
		\(\rho_\psi(R)\le\rho_\psi(0)\) on the plane, these choices
		give \(h_R/R\to0\), \(h_R/\rho_\psi(R)\to\infty\), and
		\(R-h_R\to R_X\). Hence \(|\rho_\psi'|\le L\) on
		\([R-h_R,R]\) for \(R\) sufficiently close to \(R_X\).
		Using \(\rho_\psi(R-t)\le\rho_\psi(R)+Lt\) for
		\(0\le t\le h_R\) in the radial Hessian identity gives
		\[
		\begin{aligned}
			\psi'(R)
			&\ge 4(1-h_R/R)\int_0^{h_R}(\rho_\psi(R)+Lt)^{-2}\,dt\\
			&=\frac{4(1-h_R/R)}{L\rho_\psi(R)}
			\frac{Lh_R}{\rho_\psi(R)+Lh_R}.
		\end{aligned}
		\]
		Since \((\log\lambda_\psi)'=-2\rho_\psi'/\rho_\psi\),
		the numerator of \((\log\lambda_\psi)'/\psi'\) is at most
		\(2L/\rho_\psi(R)\). The displayed lower bound for \(\psi'\)
		gives \((\log\lambda_\psi)'/\psi'\le L^2/2+o(1)\).
		Given \(\varepsilon>0\), integrate
		\((\log\lambda_\psi)'\le (L^2/2+\varepsilon)\psi'\)
		from a fixed radius sufficiently close to \(R_X\).
		Dividing by \(\psi(R)\to\infty\) and letting
		\(\varepsilon\downarrow0\) gives
		\[
		\limsup_{R\uparrow R_X}\frac{\log\lambda_\psi(R)}{\psi(R)}
		\le \frac{L^2}{2}.
		\]
		Now apply \eqref{rad:critical} and let \(L\downarrow L_\infty\).
	\end{proof}
	
	\begin{theorem}
		\label{rad:main}
		For a radial potential satisfying the standing assumptions,
		the following conditions are equivalent.
		\begin{enumerate}
			\item The three model bounds are sharp for every admissible choice of parameters.
			\item $(G_\kappa)$ holds.
			\item
			\begin{equation}
				\label{rad:ratio}
				\frac{\log\lambda_\psi(R)-\log\lambda_\psi(0)}
				{\psi(R)-\psi(0)}
				\longrightarrow\frac\kappa2
				\qquad(R\uparrow R_X).
			\end{equation}
			\item $a_{\rm crit}(\psi)=r$.
			\item \(\displaystyle\int_Xe^{-a\psi}\,d\nu_\psi<\infty\) for
			every \(a>r\).
		\end{enumerate}
		The Green condition in (2) is also equivalent to
		\(B_{\kappa,D(0,R)}/W_{D(0,R)}\to0\) as \(R\uparrow R_X\).
		When \(\kappa>0\), the conditions are further equivalent to
		\begin{equation}
			\label{rad:hyperbolic}
			\frac{\psi(R)}{r^{-1}\log(1/(1-R^2))}
			\longrightarrow1\qquad(R\uparrow1).
		\end{equation}
	\end{theorem}
	
	\begin{proof}
		Theorem~\ref{thm:overview} gives (1) \(\Leftrightarrow\) (2).
		The identity
		$\Delta(\log\lambda_\psi-(\kappa/2)\psi)
		=2(-K_\psi-\kappa)\lambda_\psi\ge0$
		and radial subharmonicity imply
		\begin{equation}
			\label{rad:lower-ratio}
			\log\lambda_\psi(R)-\log\lambda_\psi(0)
			\ge(\kappa/2)\psi(R).
		\end{equation}
		By Lemma~\ref{rad:threshold}, this implies
		\(a_{\rm crit}(\psi)\ge r\). The same lemma gives
		(3) \(\Rightarrow\) (4). If (4) holds, the limsup of the
		ratio in \eqref{rad:ratio} is \(\kappa/2\), while
		\eqref{rad:lower-ratio} bounds the ratio below by
		\(\kappa/2\). This proves (3). Finally, the integrability
		threshold in Lemma~\ref{rad:threshold} and
		\(a_{\rm crit}(\psi)\ge r\) give (4) \(\Leftrightarrow\) (5).
		
		For \(D_R=D(0,R)\), the harmonic measures at \(0\) are
		normalized arclength on \(\partial D_R\). Applying
		\eqref{eq:green-formula} to \(\psi\) and
		\(\log\lambda_\psi\) gives
		\begin{equation}
			\label{rad:green-disks}
			\begin{aligned}
				W_{D_R}&=\frac{\psi(R)}4,\\
				B_{\kappa,D_R}
				&=\frac{\log\lambda_\psi(R)-\log\lambda_\psi(0)}2
				-\frac\kappa4\psi(R).
			\end{aligned}
		\end{equation}
		In particular,
		\[
		\frac{B_{\kappa,D_R}}{W_{D_R}}
		=2\,\frac{\log\lambda_\psi(R)-\log\lambda_\psi(0)}{\psi(R)}-\kappa.
		\]
		Since \(W_{D_R}\to\infty\), dividing \eqref{eq:Gk} by
		\(W_{D_R}\) shows that \(B_{\kappa,D_R}/W_{D_R}\to0\).
		The displayed identity identifies this limit condition with (3).
		Conversely, if (3) holds, then for every \(\gamma>0\)
		the radial function \(M_\gamma=(\kappa/2+\gamma)\psi
		-\log\lambda_\psi\) tends to \(+\infty\) as \(R\uparrow R_X\).
		In particular, it has a lower bound \(-C_\gamma\) on \(X\).
		For any test domain \(\Omega\), \eqref{eq:green-formula} gives
		\[
		4\gamma W_\Omega-2B_{\kappa,\Omega}
		=\int_{\partial\Omega} M_\gamma\,d\omega_\Omega^0-M_\gamma(0)
		\ge -C_\gamma-M_\gamma(0).
		\]
		This gives \eqref{eq:Gk} with \(\varepsilon=2\gamma\)
		on all test domains, including those with holes.
		
		For \(\kappa>0\), Ahlfors--Schwarz and \eqref{eq:L} give
		\(m\lambda_\kappa\le\lambda_\psi\le\lambda_\kappa\) for some
		\(m>0\). Hence
		\(\log\lambda_\psi(R)=2\log(1/(1-R^2))+O(1)\), which is
		\((\kappa/2)\psi_\kappa(R)+O(1)\). Since \(\psi(R)\to\infty\),
		\eqref{rad:ratio} is equivalent to
		\(\psi(R)/\psi_\kappa(R)\to1\), which is
		\eqref{rad:hyperbolic}.
	\end{proof}
	
	\subsection{Geometric and sublevel-volume criteria}
	The intrinsic distance from \(0\) to a point of Euclidean
	radius \(R\) is \(s(R)=\int_0^R\sqrt{\lambda_\psi(u)}\,du\).
	Indeed, \(ds_\psi\ge\sqrt{\lambda_\psi(R)}\,|dR|\), and a radial
	segment has length \(s(R)\). By completeness, \(s(R)\to\infty\)
	as \(R\uparrow R_X\). Write \(s(z)=s(|z|)\) and let \(R_s\)
	be the Euclidean radius corresponding to the intrinsic radius \(s\).
	Let \(B_s\) be the geodesic disk of radius \(s\) centered at \(0\).
	Then \(B_s=D(0,R_s)\). Set
	\[
	A(s)=\nu_\psi(B_s),\qquad
	L(s)=L_\psi(\partial B_s),\qquad
	E_\kappa(s)=\int_{B_s}(-K_\psi-\kappa)\,d\nu_\psi.
	\]
	\begin{corollary}
		\label{rad:geometry}
		The critical parameter satisfies
		\begin{equation}
			\label{rad:geometric-threshold}
			a_{\rm crit}(\psi)=\frac{\kappa}{4}+\frac14
			\limsup_{S\to\infty}
			\frac{\displaystyle\int_0^S E_\kappa(s)/L(s)\,ds}
			{\displaystyle\int_0^S A(s)/L(s)\,ds}.
		\end{equation}
		The conditions of Theorem~\ref{rad:main} are equivalent to
		\begin{equation}
			\label{rad:geometric-ratio}
			\frac{\displaystyle\int_0^S E_\kappa(s)/L(s)\,ds}
			{\displaystyle\int_0^S A(s)/L(s)\,ds}
			\longrightarrow0\qquad(S\to\infty).
		\end{equation}
		For \(s>0\),
		\begin{equation}
			\label{rad:gauss-bonnet}
			A'(s)=L(s),\qquad
			E_\kappa(s)=L'(s)-2\pi-\kappa A(s).
		\end{equation}
		Thus \(A(s)\), \(L(s)\), and \(L'(s)\) determine the
		criterion in \eqref{rad:geometric-ratio}.
	\end{corollary}
	\begin{proof}
		In geodesic polar coordinates the metric is
		\(ds^2+J(s)^2d\theta^2\), with
		\(J(s)=R_s\sqrt{\lambda_\psi(R_s)}\) and \(L(s)=2\pi J(s)\).
		Integrating the area element \(J(s)\,ds\,d\theta\) gives
		\(A'(s)=L(s)\). The geodesic curvature of the positively
		oriented circle \(\partial B_s\) is \(J'(s)/J(s)\), so its
		total geodesic curvature is \(L'(s)\). Gauss--Bonnet on \(B_s\)
		gives \(\int_{B_s}K_\psi\,d\nu_\psi+L'(s)=2\pi\), which
		yields the second identity in \eqref{rad:gauss-bonnet}.
		
		For \(z\in B_S\setminus\{0\}\), the Green function with pole
		\(0\) is \((2\pi)^{-1}\log(R_S/|z|)\).
		Using \(ds/L(s)=dR/(2\pi R)\), we can write it as
		\[
		G_{B_S}(0,z)=\int_{s(z)}^S\frac{dt}{L(t)}.
		\]
		Tonelli's theorem therefore gives the exact formulas
		\begin{equation}
			\label{rad:intrinsic-green}
			W_{B_S}=\int_0^S\frac{A(s)}{L(s)}\,ds,
			\qquad
			B_{\kappa,B_S}=\int_0^S\frac{E_\kappa(s)}{L(s)}\,ds.
		\end{equation}
		As \(s\downarrow0\), \(J(s)/s\to1\) because
		\(\lambda_\psi\) is continuous and positive at the origin.
		Thus \(L(s)\asymp s\) and \(A(s)=O(s^2)\). Since the curvature
		is bounded near \(0\), also \(E_\kappa(s)=O(s^2)\). Both
		integrands in \eqref{rad:intrinsic-green} are therefore \(O(s)\).
		By \eqref{rad:green-disks}, the denominator in
		\eqref{rad:geometric-threshold} is \(W_{B_S}=\psi(R_S)/4\),
		which tends to infinity as \(S\to\infty\).
		The formulas in \eqref{rad:green-disks}, together with
		\eqref{rad:critical}, give
		\[
		\limsup_{S\to\infty}\frac{B_{\kappa,B_S}}{W_{B_S}}
		=4a_{\rm crit}(\psi)-\kappa.
		\]
		Substituting \eqref{rad:intrinsic-green} gives
		\eqref{rad:geometric-threshold}. By Theorem~\ref{rad:main},
		the conditions of simultaneous sharpness are equivalent to
		\(B_{\kappa,B_S}/W_{B_S}\to0\), which is
		\eqref{rad:geometric-ratio}.
	\end{proof}
	
	\begin{corollary}
		\label{rad:volume}
		Let \(\psi\) be radial and satisfy the standing assumptions.
		All three model bounds are sharp for every admissible choice of
		parameters if and only if
		\begin{equation}
			\label{rad:volume-optimality}
			\lim_{T\to\infty}\frac{\log(1+V_\psi(T))}{T}=\kappa/4.
		\end{equation}
		Equivalently, \(V_\psi(T)=\exp(\kappa T/4+o(T))\). In the Gaussian
		case this means that the sublevel area grows subexponentially.
	\end{corollary}
	\begin{proof}
		As \(R\uparrow R_X\), \(T=\psi(R)\) ranges over all sufficiently
		large values. Hence \eqref{rad:volume-asymptotic} identifies
		\eqref{rad:volume-optimality} with \eqref{rad:ratio}.
		Theorem~\ref{rad:main} gives the equivalence with simultaneous
		sharpness. Since the sublevel sets exhaust \(X\) and
		\(\nu_\psi(X)=\infty\), we have \(V_\psi(T)\to\infty\).
		Thus \(\log(1+V_\psi(T))=\log V_\psi(T)+o(1)\), which gives
		the exponential formulation.
	\end{proof}
	
	\begin{corollary}
		\label{hcr:radial-characterization}
		Let \(\psi\) and \(\phi\) be potentials on the same domain
		\(X\), with \(\phi\) radial. Assume both satisfy the standing
		assumptions with \(\kappa=0\) and the Hessian comparison
		\eqref{hcr:comparison}. Then the Gaussian bounds for \(\psi\)
		are simultaneously sharp if and only if
		\[
		\frac{\log\lambda_\phi(R)-\log\lambda_\phi(0)}
		{\phi(R)-\phi(0)}\longrightarrow0\qquad (R\uparrow R_X).
		\]
		It is also equivalent to
		\[
		\limsup_{T\to\infty}\frac1T\log\left(
		1+\nu_\psi(\{z:\phi(z)-\phi(0)<T\})\right)=0.
		\]
	\end{corollary}
	\begin{proof}
		By Corollary~\ref{hcr:Green}, simultaneous Gaussian sharpness for
		\(\psi\) is equivalent to simultaneous Gaussian sharpness for
		\(\phi\). Theorem~\ref{rad:main} gives the first criterion.
		Let \(E_T=\{z\in X:\phi(z)-\phi(0)<T\}\). By
		\eqref{hcr:comparison}, the two quantities
		\(1+\nu_\psi(E_T)\) and \(1+\nu_\phi(E_T)\) are comparable
		with constants independent of \(T\). Their logarithms
		differ by \(O(1)\). Applying Corollary~\ref{rad:volume} to
		\(\phi-\phi(0)\) gives the second criterion, since the
		logarithmic growth rates divided by \(T\) are nonnegative.
	\end{proof}
	
	\section{Examples and limitations}
	\label{sec:examples}
	
	For the disk examples, write \(t=|z|^2\), \(\delta=1-t\), and
	\(\ell=\log(1/\delta)\).
	
	\subsection{Sharp model bounds on the disk and the plane}
	The last two families in Proposition~\ref{prop:powers} are radial
	variants of the logarithmic-power and double exponential weights
	in Examples~2 and~3 of Arroussi's thesis~\cite[Section~1.2]{ArroussiThesis}.
	Writing the potentials in terms of \(1-|z|^2\) ensures smoothness
	at the origin.
	
	\begin{proposition}
		\label{prop:powers}
		Each of the following potentials satisfies the standing assumptions
		with $\kappa=0$ and has strictly negative curvature:
		\begin{align*}
			& A\delta^{-\sigma} &&(A,\sigma>0),\\
			& A(1+\ell)^\alpha &&(A>0,\ \alpha>1),\\
			& \gamma\exp(\beta\delta^{-\alpha}) &&(\alpha,\beta,\gamma>0).
		\end{align*}
		For each potential, all three Gaussian bounds are sharp for
		every admissible choice of parameters, with strict inequalities
		for nonzero inputs. For any of these potentials \(\psi\) and any
		\(\chi\in C_c^\infty(\mathbb D;\mathbb R)\), the perturbed
		potential \(\psi+\varepsilon\chi\) also satisfies the standing
		assumptions and has strictly negative curvature and sharp
		Gaussian bounds when \(|\varepsilon|\) is sufficiently small.
	\end{proposition}
	\begin{proof}
		For \(\psi(z)=F(|z|^2)\), the Hessian density is
		\(F'(t)+tF''(t)\). If \(\psi=A\delta^{-\sigma}\), then
		\[
		\lambda_\psi=A\sigma(1+\sigma t)\delta^{-\sigma-2}.
		\]
		The term \(-(\sigma+2)\log\delta\) in \(\log\lambda_\psi\)
		is strictly subharmonic, and \(\log(1+\sigma t)\) is
		subharmonic. For \(\psi=A(1+\ell)^\alpha\), put \(s=1+\ell\).
		Then
		\[
		\lambda_\psi=A\alpha\,\delta^{-2}s^{\alpha-2}
		\bigl(s+(\alpha-1)t\bigr).
		\]
		The factor \(s+(\alpha-1)t\) is a power series in \(t\) with
		nonnegative coefficients and a positive constant term. For
		such a series,
		\(\log\sum_n c_n|z|^{2n}\) is subharmonic, as follows from the
		finite sums of squared moduli of holomorphic functions and
		local uniform convergence. Also
		\((\log s)_{z\bar z}=(s-t)/(\delta^2s^2)\), which lies between
		\(0\) and \(\delta^{-2}\). Thus
		$(\log\lambda_\psi)_{z\bar z}\ge\min\{\alpha,2\}\delta^{-2}>0$.
		
		For \(\psi=\gamma\exp(\beta\delta^{-\alpha})\), put
		\(F(t)=\beta\delta^{-\alpha}\). Then
		\[
		\lambda_\psi=\gamma e^F\bigl(F'+tF''+t(F')^2\bigr).
		\]
		The expression in parentheses has a positive constant term
		and nonnegative power series coefficients. Its logarithm is therefore
		subharmonic, and $F$ is strictly subharmonic. This proves
		$K_\psi<0$ in all three cases.
		
		For the power and logarithmic-power potentials, the displayed
		densities give \(|\nabla\log\lambda_\psi|=O(\delta^{-1})\)
		as \(|z|\uparrow1\), with
		\(\lambda_\psi\asymp\delta^{-\sigma-2}\) and
		\(\lambda_\psi\asymp\delta^{-2}s^{\alpha-1}\), respectively.
		For the double exponential weight, \(t(F')^2\) dominates
		\(F'+tF''\) near the boundary, and the logarithmic derivative
		in \(t\) of each summand in \(F'+tF''+t(F')^2\) is
		\(O(\delta^{-1})\) there. Thus
		\[
		\lambda_\psi\asymp e^F\delta^{-2\alpha-2},\qquad
		|\nabla\log\lambda_\psi|=O(\delta^{-\alpha-1})
		\qquad (|z|\to1).
		\]
		These estimates bound \(\rho_\psi/(1-|z|)\) and
		\(|\nabla\rho_\psi|=\frac12\rho_\psi|\nabla\log\lambda_\psi|\)
		near the boundary, since \(\delta/(1-|z|)=1+|z|\).
		Smoothness and \(\lambda_\psi>0\) give the bounds on compact
		subsets, so \eqref{eq:L} holds.
		In all three cases $\log\lambda_\psi=o(\psi)$ as $|z|\to1$.
		Theorem~\ref{rad:main} gives sharpness, and the strictness statement
		in Theorem~\ref{thm:upper} excludes attainment.
		
		On a compact neighborhood of the support of \(\chi\), both
		\(\lambda_\psi\) and \((\log\lambda_\psi)_{z\bar z}\) have positive
		minima, which persist under sufficiently small \(C^4\) perturbations.
		The two Hessian densities are comparable on this compact set
		and coincide outside it. The scale conditions follow from
		smoothness and positivity on the compact set and the original
		estimates outside it. Corollary~\ref{hcr:Green} transfers
		simultaneous Gaussian sharpness to the perturbed potential,
		whose curvature is strictly negative.
	\end{proof}
	
	The Gaussian bounds are also sharp, with strict inequalities for
	nonzero inputs, for any potential of the form
	\(\sum_{j=1}^N A_j\delta^{-\sigma_j}+\eta\ell\), where
	\(N\ge1\), \(A_j,\sigma_j>0\), and \(\eta\ge0\).
	For positive densities with strictly subharmonic logarithms,
	the logarithm of their sum is strictly subharmonic by convexity
	and the positivity of the first derivatives of
	\((u_1,\ldots,u_N)\mapsto\log(\sum_j e^{u_j})\).
	This applies also to the density of \(\eta\ell\) when \(\eta>0\).
	Writing \(\sigma_*=\max_j\sigma_j\), one has
	\(\psi\asymp\delta^{-\sigma_*}\),
	\(\lambda_\psi\asymp\delta^{-\sigma_*-2}\), and
	\(|\nabla\log\lambda_\psi|=O(\delta^{-1})\) near the boundary.
	Thus \eqref{eq:L} and the criterion in Theorem~\ref{rad:main} hold.
	
	A nonradial example with angular variation in the leading boundary
	term is obtained by fixing $\sigma>0$ and $0<|\xi|<1$ and setting
	\[
	\psi(z)=\delta(z)^{-\sigma}+\delta(T_\xi(z))^{-\sigma}
	=\delta(z)^{-\sigma}
	\left(1+\frac{|1+\bar\xi z|^{2\sigma}}{(1-|\xi|^2)^\sigma}\right),
	\qquad T_\xi(z)=\frac{z+\xi}{1+\bar\xi z}.
	\]
	The Hessian density of \(\delta(T_\xi(z))^{-\sigma}\) is the
	pullback by \(T_\xi\) of the radial power density. Its logarithm
	is strictly subharmonic, since composition with \(T_\xi\) preserves
	strict subharmonicity and \(\log|T_\xi'|^2\) is harmonic.
	The logarithm of the sum of the two densities is again strictly
	subharmonic.
	Using \(\delta(T_\xi(z))=|T_\xi'(z)|\delta(z)\), the pullback gives
	\[
	\lambda_\psi(z)=\sigma\delta(z)^{-\sigma-2}
	\left(1+\sigma|z|^2+
	|T_\xi'(z)|^{-\sigma}\bigl(1+\sigma|T_\xi(z)|^2\bigr)\right).
	\]
	The factor in parentheses extends as a positive smooth function
	to the closed disk. Thus \(\lambda_\psi\asymp\delta^{-\sigma-2}\)
	and \(|\nabla\log\lambda_\psi|\lesssim\delta^{-1}\).
	The scale assumptions hold. Comparing the density with that of
	the radial potential \(\delta^{-\sigma}\) and applying
	Corollary~\ref{hcr:radial-characterization} gives simultaneous
	Gaussian sharpness. Strict negativity of curvature excludes attainment.
	The leading coefficient of the Hessian density also varies along
	the boundary. Indeed, for \(\zeta\in\partial\mathbb D\),
	\[
	\lim_{z\to\zeta}\delta(z)^{\sigma+2}\lambda_\psi(z)
	=\sigma(1+\sigma)\bigl(1+|T_\xi'(\zeta)|^{-\sigma}\bigr).
	\]
	The right side is nonconstant in \(\zeta\) since \(\xi\ne0\).
	
	\begin{proposition}
		\label{ex:nonradial-hyperbolic}
		For each $\kappa>0$ and sufficiently small $\varepsilon>0$, the
		potential
		\[
		\psi(z)=\frac4\kappa
		\left[\ell-\varepsilon |z|^2
		\left(1+\frac18\operatorname{Re}z\right)\right]
		\]
		satisfies the standing assumptions with \(K_\psi<-\kappa\) on
		\(\mathbb D\) and has nonradial Hessian density. For the curvature
		parameter \(\kappa\), all three bounds are sharp for every
		admissible choice of parameters, with strict inequalities for
		nonzero inputs.
	\end{proposition}
	\begin{proof}
		Write \(x=\operatorname{Re}z\) and \(P=1+x/4\).
		Since \(\partial_z\partial_{\bar z}(t(1+x/8))=P\),
		\(q_\psi=\lambda_\psi/\lambda_\kappa\) equals
		\(1-\varepsilon\delta^2P\). This ratio is nonradial and,
		for sufficiently small \(\varepsilon\), is bounded below by
		a positive constant on the closed disk. Its smoothness there
		and the formula \(\rho_\psi=\delta\sqrt{\kappa/(4q_\psi)}\)
		give \eqref{eq:L}. Using
		\(\Delta(\delta^2P)=8P-(16+6x)\delta\) and
		\(|\nabla(\delta^2P)|=O(\delta)\), we obtain
		\[
		-2\lambda_\psi(K_\psi+\kappa)
		=\Delta\log q_\psi+8\varepsilon P
		=\varepsilon(16+6x)\delta+O(\varepsilon^2\delta^2).
		\]
		The error estimate follows by differentiating
		\(\log(1-\varepsilon\delta^2P)\), using the lower bound
		for \(q_\psi\), and is uniform on \(\mathbb D\).
		Since \(16+6x\ge10\)
		and \(0<\delta\le1\), the right side is positive for sufficiently
		small \(\varepsilon\). The uniform limit \(q_\psi\to1\)
		at the boundary gives simultaneous sharpness by
		Corollary~\ref{cor:uniform}. The strict curvature bound
		excludes attainment by Theorem~\ref{thm:upper}.
	\end{proof}
	
	\begin{proposition}
		\label{ex:plane-sharp}
		For \(\alpha>0\) and \(\varepsilon>0\), set
		\[
		\psi_{\alpha,\varepsilon}(z)=
		\alpha\int_0^{|z|^2}
		\frac{(\varepsilon+u)^\alpha-\varepsilon^\alpha}{u}\,du.
		\]
		Then \(\psi_{\alpha,\varepsilon}(R)\sim R^{2\alpha}\) as
		\(R\to\infty\). If \(\alpha>1\), this potential satisfies the
		standing assumptions on \(\mathbb C\) with \(\kappa=0\).
		All three Gaussian bounds are sharp for every admissible
		choice of parameters, and all are strict for nonzero inputs.
		If \(\alpha=1\), the potential is \(|z|^2\), and the Gaussian
		bounds are attained as in Theorem~\ref{thm:attainment}.
	\end{proposition}
	\begin{proof}
		The integrand extends smoothly to \(u=0\), and the radial
		Hessian and curvature formulas give
		\[
		\lambda_{\psi_{\alpha,\varepsilon}}(R)
		=\alpha^2(\varepsilon+R^2)^{\alpha-1},
		\qquad
		K_{\psi_{\alpha,\varepsilon}}(R)
		=\frac{2\varepsilon(1-\alpha)}
		{\alpha^2(\varepsilon+R^2)^{\alpha+1}}.
		\]
		For every \(\alpha>0\), the derivative of
		\(\rho(R)=\alpha^{-1}(\varepsilon+R^2)^{(1-\alpha)/2}\) is
		bounded, so \eqref{eq:L} holds. Also,
		\[
		\psi_{\alpha,\varepsilon}'(R)
		=\frac{2\alpha}{R}
		\bigl((\varepsilon+R^2)^\alpha-\varepsilon^\alpha\bigr)
		\sim 2\alpha R^{2\alpha-1}.
		\]
		Integration gives \(\psi_{\alpha,\varepsilon}(R)\sim R^{2\alpha}\).
		For \(\alpha>1\), \(K_{\psi_{\alpha,\varepsilon}}<0\) and
		\(\log\lambda(R)=o(\psi_{\alpha,\varepsilon}(R))\).
		Theorem~\ref{rad:main} gives simultaneous sharpness, and the
		strict curvature inequality excludes nonzero extremizers.
		The case \(\alpha=1\) is the Gaussian model. Taking
		\((\alpha,\varepsilon)=(2,1/4)\) gives \(|z|^2+|z|^4\).
	\end{proof}

	\medskip

	\noindent\textbf{Subquadratic growth.}
	Let \(0<\alpha<1\) and write \(\psi=\psi_{\alpha,\varepsilon}\).
	The scale condition still holds, and \(1\in A_a^p(\psi)\) for
	all \(a,p>0\). However, for \(S(R)=\nu_\psi(D(0,R))\) and
	\(L(R)=L_\psi(\partial D(0,R))\), the strict decrease of
	\(\lambda_\psi\) gives
	\[
	\frac{L(R)^2}{4\pi S(R)}<1\quad(R>0),
	\qquad
	\lim_{R\to\infty}\frac{L(R)^2}{4\pi S(R)}=\alpha.
	\]
	The Gaussian isoperimetric inequality thus fails even for centered
	disks. The limiting ratio is that of the Euclidean cone of angle
	\(2\pi\alpha\) associated with the pure power \(|z|^{2\alpha}\).
	Since \(K_\psi>0\) and
	\(\int_{\mathbb C}K_\psi\,d\nu_\psi=2\pi(1-\alpha)\),
	the total-curvature isoperimetric inequality
	\cite[Theorem~4.3, (4.24)]{Osserman} gives
	\(L_\psi(\partial E)^2\ge 4\pi\alpha\,\nu_\psi(E)\)
	for every bounded Jordan domain \(E\).
	The limit for centered disks shows that the linear coefficient
	\(4\pi\alpha\) is optimal. The full isoperimetric profile provides
	a starting point for determining the sharp holomorphic bounds.

	\medskip
	\noindent\textbf{Positive curvature.}
	The classical model of constant positive curvature is the round
	sphere \(\mathbb{CP}^1\). In the affine chart, its Fubini--Study
	metric has potential \(\log(1+|z|^2)\), curvature \(4\), and total
	area \(\pi\) in our normalization. The corresponding holomorphic
	inequalities concern sections of \(\mathcal O(n)\), represented
	in this chart by polynomials of degree at most \(n\);
	see \cite{KulikovEtAl}.
	Variable positive curvature also occurs on complete noncompact
	surfaces. For example, Hamilton's cigar on \(\mathbb C\) has metric
	\(|dz|^2/(1+|z|^2)\) and Gaussian curvature \(2/(1+|z|^2)\);
	see \cite[Section~2.2]{GiesenTopping2013}.
	Sharpness and attainment for such metrics lie outside the scope
	of the present results.
	
	\subsection{Strict gaps and critical integrability}
	\begin{proposition}
		\label{ex:tight-bound}
		Let $\psi(z)=\ell+|z|^2$.
		Then $\psi$ satisfies the local scale conditions and
		\(\sup_{\mathbb D}K_\psi=-1\) and \(a_{\rm crit}(\psi)=1\).
		For \(\kappa=1\), fix \(p,q>0\), a contractivity multiplier
		\(\tau>1\), and an area \(S>0\). For the product, use equal
		weight parameters \(a=b>1\).
		As \(a\downarrow1\), the optimal product constant, the supremum of
		the normalized contraction quotient in \eqref{eq:contractive},
		and the optimal concentration constant at area \(S\) have
		orders \((a-1)^2\), \((a-1)^{1/p}\), and \(a-1\), respectively.
		In particular, all three optimal values are strictly below their
		model bounds on nontrivial spaces when \(a>1\) is sufficiently
		close to \(1\).
	\end{proposition}
	\begin{proof}
		The density and curvature are
		\[
		\lambda_\psi=1+\delta^{-2},\qquad
		K_\psi=-\frac{4(1+3\delta^2-2\delta^3)}{(1+\delta^2)^3}.
		\]
		The inequality $K_\psi\leq-1$ follows from
		\[
		\begin{split}
			4(1+3\delta^2-2\delta^3)-(1+\delta^2)^3
			&=(1-\delta)(\delta^5+\delta^4+4\delta^3\\
			&\hspace{20mm}+12\delta^2+3\delta+3)\geq0.
		\end{split}
		\]
		Thus \(K_\psi(0)=-1\) and \(\sup_{\mathbb D}K_\psi=-1\).
		The curvature formula gives \(K_\psi\to-4\) at the boundary.
		The scale $\rho_\psi=\delta/\sqrt{1+\delta^2}$ satisfies
		\eqref{eq:L}. The density of \(e^{-a\psi}d\nu_\psi\) with
		respect to \(dA\) is comparable to \(\delta^{a-2}\), so
		Lemma~\ref{rad:threshold} gives nontriviality
		exactly for $a>1$. Since the actual threshold is $1$ and the
		model threshold is $1/4$, Theorem~\ref{rad:main} rules out
		simultaneous sharpness.
		
		For \(a>1\), comparison with the model potential \(\ell\) gives
		\[
		e^{-a}e^{-a\ell}\,d\nu_\ell\le e^{-a\psi}\,d\nu_\psi
		\le2e^{-a\ell}\,d\nu_\ell.
		\]
		Indeed \(d\nu_\psi=(1+\delta^2)d\nu_\ell\) and
		\(e^{-a|z|^2}\in[e^{-a},1]\).
		The potential \(\ell=\psi_4\) has model parameter \(r=1\).
		Apply \eqref{eq:product} for \(\ell\) to the pairs \((p,a)\)
		and \((q,a)\). The numerator for \(\psi\) is at most twice
		the numerator for \(\ell\), and each norm power in the
		denominator for \(\psi\) is at least \(e^{-a}\) times the
		corresponding norm power for \(\ell\). This gives the upper bound
		\[
		\frac{2e^{2a}(a-1)^2}{\pi(2a-1)}\longrightarrow0
		\qquad(a\downarrow1).
		\]
		The model product constant corresponding to \(\kappa=1\) has
		the positive limit
		\[
		\frac{(a-1/4)^2}{\pi(2a-1/4)}\longrightarrow\frac9{28\pi}>0.
		\]
		For contractivity, let
		\(\mathcal R_{\psi,a,\tau}(f)\) denote the left side of
		\eqref{eq:contractive} divided by its right side, with \(t=\tau\)
		and \(r=1/4\). Weight comparison at \(a,\tau a\) and
		contractivity for \(\ell\) give
		\[
		\sup_{0\ne f\in A_a^p(\psi)}
		\mathcal R_{\psi,a,\tau}(f)^{\tau p}
		\le 2e^{\tau a}\frac{\tau a-1/4}{\tau a-1}
		\left(\frac{a-1}{a-1/4}\right)^\tau
		\longrightarrow0\qquad(a\downarrow1).
		\]
		The model bound for this quotient is \(1\).
		
		For concentration, \(\nu_\ell(E)\le S\) whenever
		\(\nu_\psi(E)=S\). The weight comparison, the concentration
		bound for \(\ell\), and the monotonicity of \(\Theta_{a,1}\) give
		\[
		\sup_{\substack{0\ne f\in A_a^p(\psi)\\ \nu_\psi(E)=S}}
		\frac{\int_E |f|^p e^{-a\psi}\,d\nu_\psi}
		{\|f\|_{A_a^p(\psi)}^p}
		\le 2e^a\Theta_{a,1}(S)\longrightarrow0\qquad(a\downarrow1).
		\]
		The model concentration bound \(\Theta_{a,1/4}(S)\) tends to
		\(1-(1+S/(4\pi))^{-3}>0\). The three upper bounds therefore
		give strict gaps for all \(a>1\) sufficiently close to \(1\).
		
		The upper bounds also give the asserted orders. For the
		concentration bound, use
		\[
		\Theta_{a,1}(S)
		=1-e^{-(a-1)\log(1+S/\pi)}
		\asymp a-1
		\qquad(a\downarrow1,\ S>0\text{ fixed}).
		\]
		For the lower bounds, let
		\(I(a)=\int_{\mathbb D}e^{-a\psi}\,d\nu_\psi\) and test with
		the constant function \(1\). The weight comparison gives
		\(I(a)\asymp(a-1)^{-1}\), while \(I(2a)\) and \(I(\tau a)\)
		have finite positive limits by dominated convergence.
		The product quotient \(I(2a)/I(a)^2\) therefore has order
		\((a-1)^2\). The normalized contractivity quotient has order
		\(I(a)^{-1/p}\asymp(a-1)^{1/p}\). For concentration, choose
		the concentric disk of Hessian area \(S\). Its integral tends
		to a finite positive limit, so the concentration quotient
		has order \(a-1\).
	\end{proof}

	For prescribed \(\kappa_1,\kappa_2>0\), take
	\(\psi=\psi_{\kappa_1}\) and \(\phi=(\ell+|z|^2)/\kappa_2\).
	Since \(K_{c\psi}=c^{-1}K_\psi\) for \(c>0\), the curvature
	upper bounds \(-\kappa_1\) and \(-\kappa_2\)
	are both tight, and both Hessian densities are comparable to
	\(\delta^{-2}\). For \(\psi\) the model bounds are sharp.
	For \(\phi\), the constant function is integrable exactly
	when \(a/\kappa_2>1\), so
	\(a_{\rm crit}(\phi)=\kappa_2>\kappa_2/4\) and simultaneous
	sharpness fails. This gives a counterexample to transfer of
	hyperbolic sharpness under Hessian comparison alone.
	
	The following family exhibits both convergence and divergence
	at its common critical parameter \(a_{\rm crit}=1\).
	Take \(\beta\in[1/2,2]\)
	and fix one sufficiently small \(\varepsilon>0\). Set
	\[
	\psi_\beta=\ell+\beta\log(1+\varepsilon\ell).
	\]
	Put \(s=\ell\) and \(w=\varepsilon/(1+\varepsilon s)\). Then
	\(\lambda_{\psi_\beta}=\delta^{-2}g(s)\), where
	\(g(s)=1+\beta w-\beta(1-e^{-s})w^2\).
	Uniformly for \(s\ge0\) and \(\beta\in[1/2,2]\),
	\(g=1+O(\varepsilon)\) and \(g',g''=O(\varepsilon^2)\),
	with derivatives taken in \(s\). Since \(g\) is bounded
	away from \(0\) and \(\delta\nabla s=2(x,y)\) for \(z=x+iy\),
	differentiating \(\rho_{\psi_\beta}=\delta/\sqrt g\) gives
	\eqref{eq:L}. The radial Hessian formula applied to
	\(\log\lambda_{\psi_\beta}=2s+\log g(s)\) gives
	\[
	K_{\psi_\beta}=-\frac2g\bigl(2+(\log g)'+t(\log g)''\bigr)
	=-4+O(\varepsilon).
	\]
	In particular the standing assumptions hold with \(\kappa=2\).
	For every \(a>0\),
	\[
	\int_{\mathbb D}e^{-a\psi_\beta}\,d\nu_{\psi_\beta}
	=\pi\int_0^\infty e^{-(a-1)s}(1+\varepsilon s)^{-\beta a}g(s)\,ds.
	\]
	Since \(g\) is comparable to \(1\), the integral is finite
	for \(a>1\) and diverges for \(0<a<1\).
	At \(a=1\), the integrand is comparable to
	\((1+\varepsilon s)^{-\beta}\), which is integrable exactly
	when \(\beta>1\).
	Lemma~\ref{rad:threshold} therefore gives
	\(a_{\rm crit}(\psi_\beta)=1\) and
	\(A_1^p(\psi_\beta)\ne\{0\}\) if and only if \(\beta>1\).
	
	\begin{proposition}
		\label{ex:plane-positive-threshold}
		There exists a smooth radial potential on $\mathbb C$ with
		$-1\le K_\psi\le0$ and globally Lipschitz $\rho_\psi$ such that
		$a_{\rm crit}(\psi)=1/4$ and \(\sup_{\mathbb C}K_\psi=0\).
		The three Gaussian bounds are therefore not simultaneously sharp
		for all admissible parameters.
	\end{proposition}
	\begin{proof}
		We prescribe the squared perimeter \(P(S)\) of a centered disk
		as a function of its area \(S\). Take \(P(S)=4\pi S\) near \(0\)
		and prescribe \(0\le P''\le2\), with alternating intervals
		on which \(P''=0\) and \(P''=2\), joined by smooth transitions
		of fixed length. In particular,
		\[
		4\pi S\le P(S)\le4\pi S+S^2\qquad(S\ge0).
		\]
		Define the Euclidean radius \(R(S)\) by
		\[
		\frac{R'(S)}{R(S)}=\frac{2\pi}{P(S)},\qquad
		R(S)=\sqrt{S/\pi}\quad\text{near }0,
		\]
		and set \(\Psi(S)=\int_0^S 4u/P(u)\,du\) and
		\(\psi(R(S))=\Psi(S)\).
		The radial Hessian identity gives
		\[
		\lambda_\psi(R(S))=\frac{P(S)}{4\pi^2 R(S)^2}.
		\]
		Consequently \(S=\nu_\psi(D(0,R(S)))\), and \(P(S)\) is indeed
		the squared perimeter. The potential agrees with \(R^2\) near
		\(0\). Differentiating with respect to \(R\) gives
		\[
		K_\psi(R(S))=-\tfrac12 P''(S),\qquad
		\rho_\psi'(R(S))=\frac{4\pi-P'(S)}{2\sqrt{P(S)}}.
		\]
		Since \(0\le P''\le2\) and \(P'(0)=4\pi\), integration gives
		\((P'(S)-4\pi)^2\le4(P(S)-4\pi S)\). Hence
		\(|\rho_\psi'|\le1\) and \(-1\le K_\psi\le0\), with zero
		curvature near \(0\).
		
		We choose the interval lengths inductively. On each interval
		where \(P''=0\), \(P\) is affine with positive slope, so that
		interval can be made long enough to contribute at least \(1\)
		to \(\int dS/P(S)\). It follows that \(R(S)\to\infty\),
		and the potential is defined on all of \(\mathbb C\).
		The upper bound on \(P\) gives
		\(\Psi(S)\ge4\log(1+S/(4\pi))\).
		On an interval where \(P''=2\), extending the interval while
		fixing its left endpoint gives \(P(S)=S^2+O(S)\),
		\(\Psi(S)=4\log S+O(1)\), and \(|\rho_\psi'(R(S))|\to1\).
		Thus the endpoints \(S_j\to\infty\) of these intervals can be
		chosen so that
		\[
		\frac{\log(1+S_j)}{\Psi(S_j)}\ge\frac14-\frac1j,\qquad
		|\rho_\psi'(R(S_j))|\ge1-\frac1j.
		\]
		Using \(V_\psi(\Psi(S))=S\) in \eqref{rad:volume-threshold}
		gives \(a_{\rm crit}(\psi)=1/4\). Theorem~\ref{rad:main}
		then excludes simultaneous Gaussian sharpness for all
		admissible parameters. Finally, \(L_\infty=1\), so the scale
		bound in Corollary~\ref{rad:scale-threshold} is attained.
	\end{proof}
	
	\section*{Acknowledgments}
	Xiaofeng Wang was supported in part by the National Natural Science
	Foundation of China under Grant Nos.~12471119 and 11971125.

\end{document}